\documentclass[12pt]{amsart}
\usepackage[headings]{fullpage}
\usepackage{amssymb,amsmath,amscd,bbm,tikz,mathtools}
\usetikzlibrary{arrows.meta, positioning}
\usetikzlibrary{decorations.markings}
\usepackage[all,cmtip]{xy}
\usepackage{url}
\usepackage{nicematrix}
\usepackage[autostyle, english = american]{csquotes}
\MakeOuterQuote{"}
\usepackage[bookmarks=true,%
    colorlinks=true,%
    linkcolor=blue,%
    citecolor=blue,%
    filecolor=blue,%
    menucolor=blue,%
    urlcolor=blue,%
    breaklinks=true]{hyperref}
\usepackage{slashed}    
\usepackage{adjustbox}
\usepackage{verbatim}
\newtheorem{thm}{Theorem}[section]
\theoremstyle{definition}
\newtheorem{prop}[thm]{Proposition}
\newtheorem{lemma}[thm]{Lemma}
\newtheorem{defn}[thm]{Definition}
\newtheorem{rmk}[thm]{Remark}
\newtheorem{corollary}[thm]{Corollary}

\newtheorem{example}[thm]{Example}

\def\rd{\mathrm{d}}
\def\sign{\text{sign}}
\def\BTZ{\BT \times \BZ}
\def\sA{\mathsf{A}}
\def\BZ{\mathbbm Z}
\def\BT{\mathbbm T}
\def\rank{\operatorname{rank}}
\def\BC{\mathbbm C}
\def\BR{\mathbbm R}

\def\Im{\mathrm{Im}}

\def\ID{I_{\Delta}}
\def\IKD{I^{\Delta}}
\def\Abar{\overline{A}}
\def\Bbar{\overline{B}}
\def\Cbar{\overline{C}}
\newcommand{\im}{\mathsf{i}}

\newcommand{\poc}[2]{\left(#1\right)_{#2}}

\usepackage[
backend=biber,
style=alphabetic,
sorting=nyt,maxbibnames=99
]{biblatex}
\DeclareFieldFormat[misc]{title}{\mkbibquote{#1}}
\DeclareFieldFormat[book]{title}{\mkbibquote{#1}}
\begin{document}
\title[Teichm\"uller TQFT version of the 3D-index]{Teichm\"uller TQFT version of the 3D-index}
\author{Davide Saccardo}
\address{Section de Math\'ematiques, Universit\'e de Gen\`eve \\
Gen\`eve, Switzerland \newline
         }
\email{davide.saccardo@unige.ch}
\thanks{
{\em Keywords and phrases:}
ideal triangulations, 3-manifolds, 3D-index, meromorphic 3D-index,
locally compact abelian groups, quantum dilogarithm, state-integrals
}

\date{} 

\begin{abstract}
The Woronowicz quantum dilogarithm on $\BT\times\BZ$ gives rise to a face-type TQFT and two edge-type TQFTs. 
Garoufalidis and Kashaev constructed the $\BT\times\BT$ edge theory, which recovers their meromorphic 3D-index, while the other two theories remained missing. 
By extending the angle group from $\BR$ to $\BR\times\BZ$, we construct the face theory and the $\BZ\times\BZ$ edge theory. 
The former defines an invariant of ideal triangulations (up to angled 2--3 Pachner moves), which can be expressed as a sum of Dimofte--Gaiotto--Gukov (DGG) 3D-index indexed by the first cohomology group. The latter recovers the DGG 3D-index. 
The two edge theories are related by a Fourier transform.
\end{abstract}

\maketitle

{\footnotesize
\setcounter{tocdepth}{2}
\tableofcontents
}



\section{Introduction}
\label{Sec:intro}
\subsection{3D-index, meromorphic 3D-index and state integrals}
Recently in quantum topology, $q$-series invariants derived from ideal triangulations of 3-manifolds with torus boundaries have become more relevant due to their connections with quantum field theory, hyperbolic geometry, and number theory. 
The protagonist of this story is the \textit{3D-index}, introduced by Dimofte, Gaiotto, and Gukov (DGG) \cite{DGG13}, followed a few years later by the \textit{meromorphic 3D-index} developed by Garoufalidis and Kashaev (GK) \cite{GK18}.

The 3D-index assigns to suitable ideal triangulations of a compact orientable 3-manifold with torus boundary a collection of formal Laurent series in a variable $q$, parametrized by peripheral homology classes. 
Its relevance in the physics and mathematics communities is mainly due to its central role in the 3D–3D correspondence, which connects supersymmetric gauge theories in three dimensions with geometrical and topological properties of 3-manifolds.
In this context, it shares many similarities with the continuous state-integrals of Andersen–Kashaev \cite{AK12,AK13,AK14}.
However, the general topological invariance of the index is only conjectural and so far it is only understood for \emph{1-efficient} triangulations \cite{GHRS15,G16}. 
This limitation suggested the need for a more flexible formalism where this invariant could be found.

In \cite{GK18}, Garoufalidis and Kashaev addressed this by constructing a meromorphic version of the 3D-index via a 
$\BZ$-Weil transform of the Woronowicz quantum dilogarithm associated with the LCA group $\BTZ$. 
Their state-integral assigns to an ideal triangulation a meromorphic function of the peripheral variables, whose Laurent expansion—when a strict angle structure exists—recovers the original 3D-index of DGG.

Yet, the GK construction leaves part of the story incomplete. 
According to the general theory of TQFTs associated with LCA groups \cite{AK14,GK23} and in particular with $\BTZ$, there should be a face-type theory and two edge-type theories. 
GK constructed one of the two edge-type theories and omitted the rest. Precisely, the other edge-type theory should recover the DGG index. 
Our aim is to describe and complete the whole picture. 
To accomplish this, we extend the GK state-integral framework to include all three TQFT types (face-type and both edge-types) by adding an integer component to the angle group (associated to the Woronowicz quantum dilogarithm): this creates a unified setting in which both the DGG and GK indices appear as special cases.
Similar constructions were obtained for the LCA groups $\BR$ in \cite{AK12,AK13}, $\BR\times \BR$ in \cite{KLV12} and for local fields in \cite{GK23}.

\subsection{Outline and results}
\label{sub:org_res}
After recalling the definition of quantum dilogarithms over Gaussian groups, we introduce an angled version of the Woronowicz quantum dilogarithm (Subsection \ref{sub:angle_qdil}). 
It is a function of dotted angles in $\BR$ and double-dotted angles in $\BZ$\footnote{This is a generalization of the angled Woronowicz quantum dilogarithm defined in \cite{GK18}, where they considered only the real sets of angles.}. 
We then construct:
\begin{itemize}
    \item a face-type (FT) TQFT associated to the LCA group $\BTZ$ (Section~\ref{sec:face-type} and Section~\ref{sec:ft-et}).
    \item a pair of edge-type (ET) TQFTs associated to the LCA groups $\BZ\times \BZ$ (Subsection~\ref{sub:edge-type-1}) and $\BT\times \BT$ (Subsection~\ref{sub:edge-type-2}).
\end{itemize}

Let $\overline{M}$ be a compact, connected, oriented $3$-manifold whose boundary is a single torus. Denote by
$M=\operatorname{int}(\overline{M})$, and let $X$ be an ideal
triangulation of $M$.
If $X$ is ordered, carries a strict balanced angle structure and satisfies $H_2(M;\BZ)=0$, the FT partition function can be expressed 
as a sum of $\BZ\times\BZ$ ET partition functions indexed by
$H^1(M;\BZ)$. We illustrate this construction
for the complements of the trefoil, the figure-eight knot, the knot $5_2$ and $S^3$.
On the other hand, the two ET TQFTs are related to the Dimofte--Gaiotto--Gukov 3D-index \cite{DGG13} (up to an explicit peripheral
factor) and Garoufalidis--Kashaev meromorphic 3D-index invariant \cite{GK18}, respectively.
These results are clarified through the following three main theorems. 

Let $\theta$ be a strict balanced $\BR\times\BZ$-valued angle structure on $X$, let $\mu=\operatorname{hol}_\theta(\mathfrak{m})$ be the meridian and $2\lambda=\operatorname{hol}_\theta(\mathfrak{l})$ the half-longitude holonomy such that 
$\mu=(\dot{\mu},\ddot{\mu}), \lambda=(\dot{\lambda},\ddot{\lambda})$.
Set
$\Omega(\mu,\lambda)\coloneqq \dot{\mu}\,\ddot{\lambda}-\dot{\lambda}\,\ddot{\mu}$.
\begin{thm}
\label{thm:1}
    Fix an ideal triangulation $X$ of an oriented 3-manifold $\overline{M}$ with one torus boundary component.
    Assume $H_2(\overline{M},\BZ/2\BZ)=0$ and the image of the longitude $\mathfrak{l}$ in $H_1(\overline{M};\BZ/2\BZ)$ is zero.
    For the ET TQFT $\BZ\times \BZ$, we have 
    \begin{equation}
      \mathcal{F}^{\mathrm{ET1}}_{\overline{M}}(\mu,\lambda;q)=(-q)^{\frac{\Omega(\mu,\lambda)}{\pi}}I_{3D}(\ddot{\mu},\ddot{\lambda};q^2),\\
    \end{equation}
    where $I_{3D}(\ddot{\mu},\ddot{\lambda};q^2)$ is Dimofte--Gaiotto--Gukov 3D-index \cite{DGG13} as a function of the peripheral data and $\Omega(\mu,\lambda)$ is the canonical symplectic pairing of the peripheral data.
\end{thm}

\begin{thm}
\label{thm:2}
Let $e_{\mu} = (-q)^{\dot{\mu}/\pi}$, $e_{\lambda} = (-q)^{\dot{\lambda}/\pi}$.  Fix an ideal triangulation $X$ of an oriented 3-manifold $\overline{M}$ with one torus boundary component.
    For the ET TQFT $\BT\times \BT$, we have
     \begin{equation}
       \mathcal{F}^{\mathrm{ET2}}_{\overline{M}}(\mu,\lambda;q)=\mathcal{F}^{\text{mer}}_{\overline{M}}(e_{\mu},e_{\lambda};q),
    \end{equation}
    where $\mathcal{F}^{\text{mer}}_{\overline{M}}(e_{\mu},e_{\lambda};q)$ is the Garoufalidis--Kashaev meromorphic 3D-index invariant \cite{GK18} as a function of the peripheral data.
\end{thm}

\begin{thm}\label{thm:3}
Fix an ordered ideal triangulation $X$ of an oriented 3-manifold $\overline{M}$ with one torus boundary component.
Let $\theta$ be a strict balanced angle structure and assume
$H_2(M;\BZ)=0$.

There exists a family of strict balanced angle structures
$\theta_h$, indexed by $h\in H^1(M;\BZ)$, differing from
$\theta$ only in their integer components, with $\theta_0=\theta$,
such that
\[
\mathcal{F}^{\mathrm{FT}}_{X,\theta}
=
\sum_{h\in H^1(M;\BZ)}
\mathcal{F}^{\mathrm{ET1}}_{X,\theta_h}.
\]
If additionally $H_2(M;\BZ/2\BZ)=0$ and the chosen full
longitude represents zero in $H_1(M;\BZ/2\BZ)$, then
\[
\mathcal{F}^{\mathrm{FT}}_{X,\theta}
=
\sum_{h\in H^1(M;\BZ)}
(-q)^{\frac{\Omega(\mu_h,\lambda_h)}{\pi}}
I_{3D}(\ddot{\mu}_h,\ddot{\lambda}_h;q^2),
\]
where $\mu_h$ and $\lambda_h$ are the meridian and
half-longitude holonomies of $\theta_h$.
\end{thm}

For more details, see Theorem~\ref{thm:3d}, Theorem~\ref{thm:mer_3d} and Theorem~\ref{thm:ft-et} in the body of the paper.
This completes the story started in \cite{GK18}.
We also note that the tetrahedral weights of the two ET TQFTs are connected by Fourier-type transforms (Proposition \ref{prop:fourier_t}). This expresses the principle that state-integrals can be expressed in terms of $q$-series (like the 3D-index) and vice versa \cite{GK17,GK18}.

To sum up, our results fit in the following scheme:

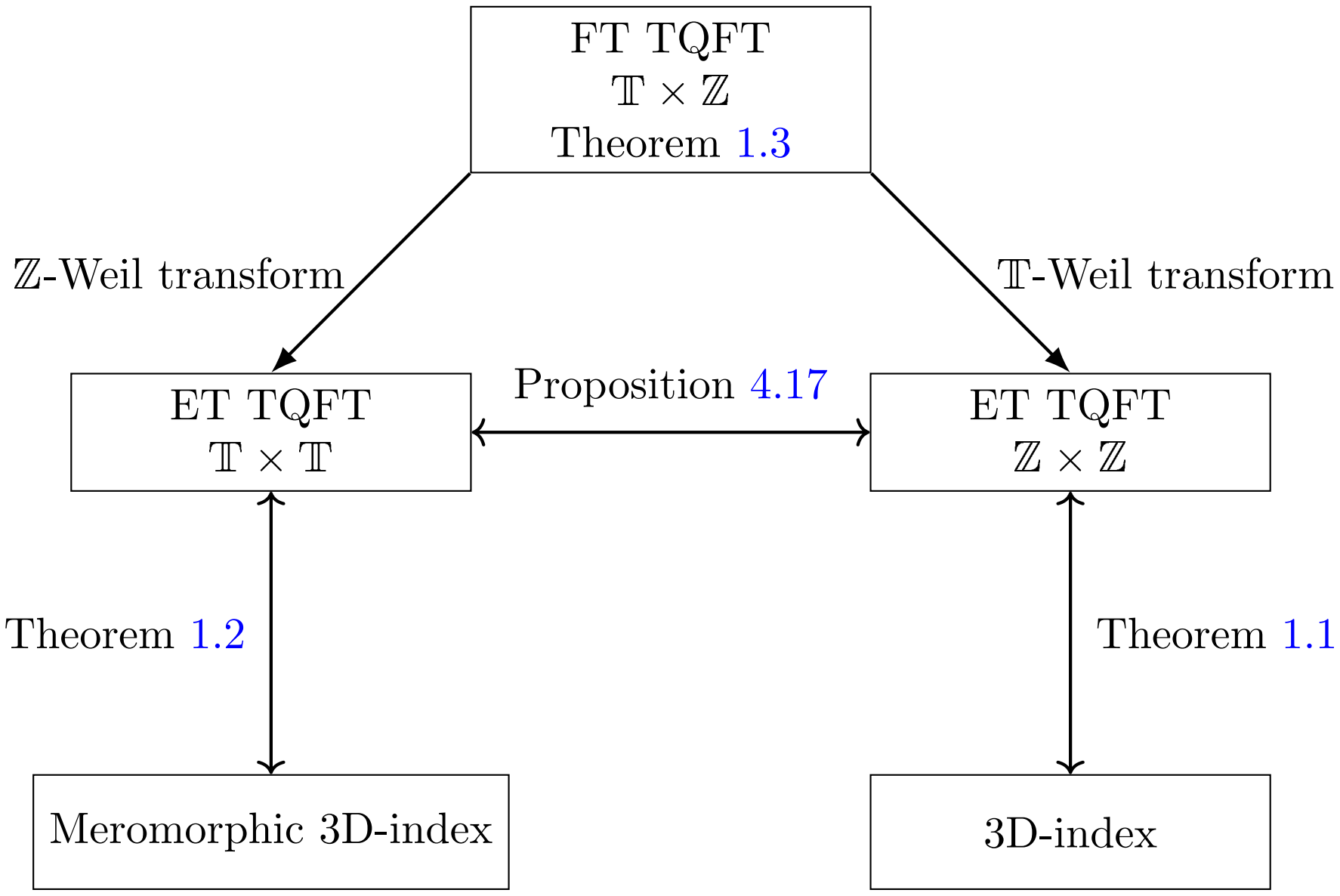
\begin{center}
\begin{tikzpicture}[
    every node/.style={font=\small},
    rect/.style={draw, rectangle, minimum width=3.5cm, minimum height=1cm, align=center},
    arrow/.style={-Latex, thick},
    doublearrow/.style={<->, thick},
    node distance=1cm and 1cm
  ]

  \node[rect] (top) at (0, 3) {FT TQFT\\ $\BTZ$\\ Theorem~\ref{thm:3}};

  \node[rect] (left) at (-3.5, 0) {ET TQFT\\$\BT \times \BT$};
  \node[rect] (right) at (3.5, 0) {ET TQFT\\$\BZ \times \BZ$};

  \node[rect] (leftIndex) at (-3.5, -3.5) {Meromorphic 3D-index};
  \node[rect] (rightIndex) at (3.5, -3.5) {3D-index};

  \draw[arrow] (top.south west) -- (left.north) node[midway, left, xshift=-2pt] {$\BZ$-Weil transform};
  \draw[arrow] (top.south east) -- (right.north) node[midway, right, xshift=2pt] {$\BT$-Weil transform};

  \draw[doublearrow] (left.east) -- (right.west) node[midway, above, yshift=2pt] {Proposition \ref{prop:fourier_t}};

  \draw[doublearrow] (left.south) -- (leftIndex.north) node[midway, left, xshift=-2pt] {Theorem \ref{thm:2}};
  \draw[doublearrow] (right.south) -- (rightIndex.north) node[midway,  right, xshift=2pt] {Theorem \ref{thm:1}};

\end{tikzpicture}
\end{center}

The exposition is organized to be as much as possible self contained.
\subsection{Future directions}
This work leaves many questions open. First, it would be interesting to investigate the properties of the new FT invariant focusing on its relation to the quantum modularity conjecture and the 3D--3D correspondence. 
This can be achieved by considering its asymptotic behavior as $q = e^{2\pi i \tau}$, when $\tau \to 0$, mirroring the works by Hodgson, Kricker, and Siejakowski \cite{HKS25}, as well as Garoufalidis and Wheeler \cite{GW22}. 
Once this is completed, one could study whether the FT invariant admits bilinear factorization in terms of holomorphic blocks (this is not clear from the examples we have computed) and its descendant structure, as was done in \cite{DGG22} for the 3D-index.

Another possible direction is to develop an operator formulation of the 3D-index, analogous to Kashaev's construction in Quantum Teichmüller theory \cite{K98,K99}. 
In this way, we could analyse the spectrum of the Dehn twist operator for the 3D-index, in the same spirit as in \cite{K01}.

Finally, from a more physics-oriented perspective, a better understanding of what these TQFTs compute and what their relevance is for quantum gravity would be valuable. 
An initial step could be to compute the partition function of manifolds with multiple cusps.

\subsection{Conventions and notation}
\label{conventions}
In the paper, we will use the following (convenient) notation and conventions.
\begin{itemize}
\item 
To ensure convergence, we will assume everywhere $\lvert q\rvert<1$.
\item We denote by $\BT$ the multiplicative group of complex numbers of absolute value $1$.
    \item The integrals over $\BTZ$ are denoted by
    \begin{equation*}
    \int_{\BTZ}\rd (z,s)\coloneqq \sum_{s\in\BZ}\int_{\BT} \rd\mu(z),
\end{equation*}
where
$\rd\mu(z)=(2 \pi \im)^{-1} \rd z/z$ is the normalized Haar measure on $\BT$.
\item Let $\sA=\BTZ$, for the delta-functions we use the notation
    \begin{equation*}
        \delta_{\sA}(z/x;s-m)=\delta_{\BT}(z/x)\delta_{\BZ}(s-m),
    \end{equation*}
    where we denote by $\delta_{\BT}(z/x)$ the Dirac delta over $\BT$ and by $\delta_{\BZ}(s-m)$ the Kronecker delta over $\BZ$.
\end{itemize}

\section{Preliminaries}
\subsection{Quantum dilogarithms over Gaussian groups}
\label{sub:qdil_gauss}
In \cite{AK14}, Andersen and Kashaev introduced a general theory for constructing topological invariants of 3-manifolds. The essential ingredient is a quantum dilogarithm (qdil) over a Gaussian group, which is a locally compact abelian group (LCA) equipped with a Gaussian exponential. The qdil is then used to define state integrals which are absolutely convergent and with universal contours of integration, simply represented by copies of the LCA group. This theory was later refined in \cite{K14,GK18,GK23}. 

For completeness, we report the definition of the Gaussian group and qdil from \cite{GK23} and refer to it for examples.

\begin{defn}
  \label{def:gauss-group}
  A \emph{Gaussian group} is an LCA group $\sA$ equipped with a nondegenerate $\BT$-valued quadratic form $\langle\cdot\rangle\colon \sA\to\BT$, i.e., a function that satisfies $\langle x\rangle=\langle -x\rangle$ for any $x\in\sA$ and its polarization
$$
\langle x;y\rangle:=\frac{\langle x+y\rangle}{\langle x\rangle\langle y\rangle},
\quad \forall (x,y)\in\sA^2,
$$
is a non-degenerate bi-character. The form $\langle \cdot\rangle$ is called
a \emph{Gaussian exponential} of $\sA$, and the bi-character
$\langle \cdot;\cdot\rangle$ is called its \emph{Fourier kernel}.
\end{defn}

\begin{defn}
\label{def:qdil} 
A \emph{quantum dilogarithm} (qdil) over a Gaussian group $\sA$ is a tempered distribution
over $\sA$ represented by an almost everywhere defined locally integrable function
$\varphi\colon\sA\to \BC$ that satisfies
\begin{enumerate}
\item
  an \emph{inversion relation}: there exists a non-zero constant
  $c_{\varphi}\in\BC^\times$ such that
\begin{equation}
\label{eq:invrel}
\varphi(x)\varphi(-x)=c_{\varphi}\langle x\rangle
\end{equation}
for almost all $x\in\sA$;
\item
a \emph{pentagon identity}
\begin{equation}
\label{eq:5term-qdl}
\varphi(x)\varphi(y)=\gamma_{\sA} \int_{\sA^3}
\frac{\langle x-u;y-w\rangle}{\langle u-v+w\rangle}\varphi(u)\varphi(v)\varphi(w)
\operatorname{d}(u,v,w)
\end{equation}
for almost all pairs $(x,y)\in\sA^2$, where
$\gamma_{\sA}:=\int_{\sA}\langle x\rangle \operatorname{d}\!x$ with the
integrals defined improperly.
\end{enumerate}
\end{defn}

The pentagon identity \eqref{eq:5term-qdl} can be equivalently written
in the form of a distributional integral identity 
\begin{equation}
\label{eq:pent-dist-form}
  \tilde\varphi(x)\tilde\varphi(u)\langle x;u\rangle
  =\int_{\sA}\tilde\varphi(x-z)\tilde\varphi(z)\tilde\varphi(u-z)
  \langle z\rangle\operatorname{d}\!z
\end{equation}
for the (inverse) Fourier transformation
\begin{equation*}
\tilde\varphi(x):=\int_{\sA}\frac{\varphi(y)}{\langle x;y\rangle} \operatorname{d}\!y \,.
\end{equation*}

In the next subsections, we specialize to the LCA group $\sA=\BTZ$.

\subsection{A quantum dilogarithm over $\BT\times \BZ$}
\label{sub:qdil}
Consider the LCA group $\BT\times \BZ$. The elements of $\BT$ are denoted by $x,y,z,w,\dots$, while the elements of $\BZ$ are denoted by $m,n,s,\dots$. It is a Gaussian group with Gaussian exponential
\begin{equation*}
    \langle \cdot \rangle: \BT\times \BZ\rightarrow \BT,\quad \langle z,m \rangle=z^m,\quad \text{for}\; \text{all}\quad (z,m)\in \BT\times \BZ
\end{equation*}
and Fourier kernel
\begin{equation*}
    \langle z,m;w,n\rangle \coloneqq \frac{\langle zw,m+n\rangle}{\langle z,m\rangle \langle w,n\rangle}=z^nw^m.
\end{equation*}
The factor $\gamma_{\BTZ}=\int_{\BTZ}z^m \operatorname{d}(z,m)=1$, so it does not appear in the pentagon identities below.

On $\BT\times \BZ$, we can define a special function,
    \begin{equation*}
        \psi: \BT\times \BZ\rightarrow \BC,\quad  \psi(z,m)=\frac{(-q^{1-m}z^{-1};q^2)_{\infty}}{(-q^{1-m}z;q^2)_{\infty}},
    \end{equation*}
which serves as a building block to construct the face-type TQFT. We call this function \textit{Woronowicz quantum dilogarithm}, as it first appeared in \cite{W92} in the context of quantum groups. 
Throughout this section, we let $q\in\mathbb{C}$ satisfy $0<|q|<1$.
Moreover, we fix $h\in\mathbb{C}$, with $\operatorname{Re}(h)<0$, such that $q=-e^h$,
and define
\begin{equation*}
    (-q)^\xi\coloneqq e^{\xi h},
    \qquad \xi\in\mathbb{C}.
\end{equation*}
All powers of $(-q)$ appearing below are understood with respect to this fixed determination.

Recall some properties of the Woronowicz qdil. For a proof, see \cite{GK18}.
\begin{lemma}
    \label{lmm:w_qdil}
    The Woronowicz qdil is analytic in the annulus $0 < |z| < |q|^{-1-|m|}$ 
(which always includes the unit circle $|z|=1$) where it has an absolutely 
convergent Laurent series expansion
\begin{equation}
   \label{eq.psiID}
\psi(z,m) = \sum_{e \in \BZ} \IKD(m,e;q) z^e 
\end{equation}
where 
\begin{equation*}
    \IKD(m,e;q) = (-q)^e \ID(m,e; q^2)
\end{equation*}
is related to the tetrahedron index $\ID$ of~\cite{DGG13} given by
\begin{equation}
    \label{eq.ID}
\ID(m,e;q)=\sum_{n=(-e)_+}^\infty (-1)^n \frac{q^{\frac{1}{2}n(n+1)
-\left(n+\frac{1}{2}e\right)m}}{(q)_n(q)_{n+e}} \in \BZ[[q^{\frac{1}{2}}]]
\end{equation}
and $(e)_+:=\max\{0,e\}$ and $(q)_n:=\poc{q;q}{n}=\prod_{i=1}^n (1-q^i)$. 
\end{lemma}

\begin{lemma}
\label{lem.IKD}
For all integers $m$ and $e$ we have the $\BZ/2$ and 
$\BZ/3$-invariance equations:
\begin{subequations}
\begin{align}
\label{eq:IKD2inv}
\IKD(m,e;q) &= (-q)^{e+m} \IKD(-e,-m;q) \\
\label{eq:IKD3inv}
\IKD(m,e;q) &= (-q)^{e} \IKD(-e-m,m;q) = (-q)^{e+m} \IKD(e,-e-m;q) \,. 
\end{align}
\end{subequations}
As a consequence, we have another $\BZ/2$-invariance equation
\begin{equation}
    \label{eq:IKDparity}
\IKD(m,e;q)=\IKD(-m,m+e;q) \,.
\end{equation}

\end{lemma}

For convenience, in the following, we consider $\phi$, which is identified as the inverse of $\psi$, we will call it Woronowicz qdil as well. For a proof that $\phi$ satisfies Definition \ref{def:qdil}, 
refer to \cite{GK18}. See Appendix \ref{app:pent} for an alternative proof of $\phi$ satisfying the pentagon relation, and see Appendix \ref{app:wor_qdil} for a list of hypergeometric identities satisfied by the Woronowicz qdil. For future use, we report the inversion relation property
\begin{equation}
\label{eq:invrel_phi}
    \phi(z,m)  \phi(z^{-1},-m)=z^m,\quad \text{for}\; \text{all}\quad (z,m)\in \BT\times \BZ
\end{equation}
and the sector-reversal identity
\begin{equation}
    \label{eq:invrel_phi2}
    \phi(z,m)=z^m\phi(z,-m),\quad \text{for}\; \text{all}\quad (z,m)\in \BT\times \BZ,
\end{equation}
which follows from Equation~\eqref{eq:IKDparity} and the Laurent expansion.

\subsection{Schwartz--Bruhat space}
We denote by $\mathcal{S}(A)$ the Schwartz--Bruhat space associated with
$A=\BT\times\BZ$. Writing $z=e^{i\theta}$, it consists of the
functions $f\colon A\longrightarrow\mathbb{C}$ such that
$f(\,\cdot\,,m)\in C^\infty(\BT)$ for every $m\in\BZ$ and
\begin{equation*}
p_{N,k}(f)
\coloneqq
\sup_{\substack{m\in\BZ\\ \theta\in\mathbb{R}}}
(1+|m|)^N
\lvert
\partial_\theta^k f(e^{i\theta},m)
\rvert
<\infty
\end{equation*}
for every $N,k\geq 0$. Thus, a function in $\mathcal{S}(A)$, together with
all its derivatives in the torus variable, decays faster than any power of
$|m|$. In particular, every $f\in\mathcal{S}(A)$ is absolutely integrable.

\subsection{The angled quantum dilogarithm}
\label{sub:angle_qdil}
In this subsection, we introduce an angled version of the Woronowicz qdil. We prove it satisfies symmetry relations and an angle-dependent pentagon identity. These properties are essential to ensure that the partition function of the triangulation we are constructing with this qdil is a topological invariant, i.e. invariant under 2--3 Pachner moves. 

In the present work, angles are elements of the abelian group
\begin{equation*}
    C=\BR\times \BZ,
\end{equation*}
where $a=(\Dot{a},\Ddot{a})\in C$ has a real component $\Dot{a}\in\BR$ and an integer component $\Ddot{a}\in\BZ$. In $C$, we define an involution by
\begin{equation*}
    \overline{a}=(\Dot{a},-\Ddot{a}),
\end{equation*}
where we call $\overline{a}$ the conjugate of $a$. When associating three angles $a,b,c$ to a triangle, we assume
\begin{equation*}
a+b+c=\omega\coloneqq(\pi, 0),
\end{equation*}
which means $\Dot{a}+\Dot{b}+\Dot{c}=\dot{\omega}\coloneqq\pi$, $\Ddot{a}+\Ddot{b}+\Ddot{c}=\ddot{\omega}\coloneqq0$. 

In the following, we will require the dotted components to be strictly positive. 
We therefore define the strict real tetrahedral angle domain by
\begin{equation*}
\mathcal{A}_\Delta^+
\coloneqq
\{(\dot{a},\dot{b},\dot{c})\in\BR^3\mid 
\dot{a}+\dot{b}+\dot{c}=\pi,
\quad
\dot{a}>0,\ \dot{b}>0,\ \dot{c}>0
\}.
\end{equation*}

Similarly, for analytic purposes, we also allow the dotted components to take complex values and thus we introduce the complexified angle group:
\begin{equation*}
C_{\BC}\coloneqq\BC\times\BZ.
\end{equation*}
Accordingly, the admissible complex tetrahedral angle domain becomes
\begin{equation*}
\mathcal{A}_{\Delta,\BC}^+
\coloneqq
\{
(\dot{a},\dot{b},\dot{c})\in\BC^3
\mid
\dot{a}+\dot{b}+\dot{c}=\pi,
\quad
\operatorname{Re}(\dot{a})>0,\
\operatorname{Re}(\dot{b})>0,\
\operatorname{Re}(\dot{c})>0
\}.
\end{equation*}

\begin{defn}
    For $a,b,c\in C$, define the function $\psi_{a,c}: \BT\times \BZ\rightarrow \BC$ and its conjugate as
    \begin{equation}
    \label{def:qdil_ang}
\begin{split}
        \psi_{a,c}(z,m)&=(-q)^{-\frac{\Dot{a}}{\pi}m} \frac{(-z^{-1}q^{1-m-\Ddot{a}-\Ddot{c}}(-q)^{\frac{\Dot{a}+\Dot{c}}{\pi}};q^2)_{\infty}}{(-zq^{1-m-\Ddot{a}-\Ddot{c}}(-q)^{-\frac{\Dot{a}+\Dot{c}}{\pi}};q^2)_{\infty}}z^{\Ddot{a}}(-q)^{-\frac{\Dot{a}}{\pi}(\Ddot{a}+\Ddot{c})}\\
        &=(-q)^{-\frac{\Dot{a}}{\pi}m} \phi(z^{-1}(-q)^{\frac{\Dot{a}+\Dot{c}}{\pi}}, m+\Ddot{a}+\Ddot{c})
        z^{\Ddot{a}}(-q)^{-\frac{\Dot{a}}{\pi}(\Ddot{a}+\Ddot{c})}\\
        \overline{\psi}_{a,c}(z,m)&=(-q)^{-\frac{\Dot{a}}{\pi}m} \frac{(-zq^{1-m+\Ddot{a}+\Ddot{c}}(-q)^{\frac{\Dot{a}+\Dot{c}}{\pi}};q^2)_{\infty}}{(-z^{-1}q^{1-m+\Ddot{a}+\Ddot{c}}(-q)^{-\frac{\Dot{a}+\Dot{c}}{\pi}};q^2)_{\infty}}z^{\Ddot{a}}(-q)^{\frac{\Dot{a}}{\pi}(\Ddot{a}+\Ddot{c})}\\
        &=(-q)^{-\frac{\Dot{a}}{\pi}m} \phi(z(-q)^{\frac{\Dot{a}+\Dot{c}}{\pi}}, m-\Ddot{a}-\Ddot{c})
        z^{\Ddot{a}}(-q)^{\frac{\Dot{a}}{\pi}(\Ddot{a}+\Ddot{c})}
\end{split}
\end{equation}
\end{defn}

\begin{rmk}
    For $a=c=0$, we recover the Woronowicz qdil as $\psi_{0,0}(z,m)=\psi(z,m)$.
\end{rmk}

\begin{defn}
    The tetrahedral weight is defined as
\begin{equation*}
    \begin{split}
        \Psi_{a,c}&=\psi_{c,b}\\
        \overline{\Psi}_{a,c}&=\overline{\psi}_{c,b}.
    \end{split}
\end{equation*}
\end{defn}
There could be problems that arise with respect to possible convergence issues for our tetrahedral weights. The next lemma dissipates any doubt.

\begin{lemma}
    \label{lmm:angles_part}
Fix the double-dotted components
$(\ddot{a},\ddot{b},\ddot{c})\in\BZ^3$ satisfying
$\ddot{a}+\ddot{b}+\ddot{c}=0$.
For every
$(\dot{a},\dot{b},\dot{c})\in\mathcal{A}_\Delta^+$,
\[
\Psi_{a,c},\overline{\Psi}_{a,c}
\in
\mathcal{S}(\BT\times\BZ),
\]
and hence both tetrahedral weights are absolutely integrable.

Moreover, for every fixed $(z,m)\in\BT\times\BZ$, the functions
$\Psi_{a,c}(z,m)$ and $\overline{\Psi}_{a,c}(z,m)$ initially defined on $\mathcal{A}_\Delta^+$, admit analytic
continuations to $\mathcal{A}_{\Delta,\BC}^+$ as meromorphic functions.
\end{lemma}

\begin{proof}
Consider the tetrahedral weight $\Psi_{a,c}(z,m)$, with strict positive angles $\Dot{a},\Dot{b},\Dot{c}>0$ satisfying $
\Dot{a}+\Dot{b}+\Dot{c}=\pi$.
We first study its behavior as $m\rightarrow\pm\infty$.

As $m\rightarrow-\infty$, we have
\begin{equation}
        \label{eq:m_-inf}
\bigl|\Psi_{a,c}(z,m)\bigr|=\Bigg|(-q)^{-\frac{\Dot{c}}{\pi}m}z^{\Ddot{c}}
(-q)^{-\frac{\Dot{c}}{\pi}(\Ddot{b}+\Ddot{c})}\frac{
\bigl(-z^{-1}q^{1-m-\Ddot{c}-\Ddot{b}}(-q)^{\frac{\Dot{c}+\Dot{b}}{\pi}};q^2\bigr)_\infty
}{
\bigl(-zq^{1-m-\Ddot{c}-\Ddot{b}}(-q)^{-\frac{\Dot{c}+\Dot{b}}{\pi}};q^2\bigr)_\infty
}\Bigg|.
\end{equation}
Since $|q|<1$ and $|z|=1$, the arguments of the $q$-Pochhammer
symbols tend uniformly to zero on $\BT$. Therefore, the quotient of the
$q$-Pochhammer symbols converges uniformly to $1$. Hence there exist
$C_->0$ and $m_-<0$ such that
\begin{equation*}
\sup_{z\in\BT}
\bigl|\Psi_{a,c}(z,m)\bigr|\leq C_-|q|^{-\frac{\Dot{c}}{\pi}(m+\Ddot{b}+\Ddot{c})},\qquad m\leq m_-.
\end{equation*}
Since $\Dot{c}>0$, the right-hand side decays exponentially as
$m\rightarrow-\infty$.

For $m\rightarrow+\infty$, we use the sector-reversal identity \eqref{eq:invrel_phi2} for the qdil to obtain
\begin{equation}
    \label{eq:m_+inf}
\bigl|\Psi_{a,c}(z,m)\bigr|
=\Bigg|(-q)^{\frac{\Dot{b}}{\pi}m}z^{-m-\Ddot{b}}(-q)^{\frac{\Dot{b}}{\pi}(\Ddot{b}+\Ddot{c})}\frac{
\bigl(-z^{-1}q^{1+m+\Ddot{c}+\Ddot{b}}(-q)^{\frac{\dot{c}+\dot{b}}{\pi}};q^2
\bigr)_\infty
}{
\bigl(-zq^{1+m+\Ddot{c}+\Ddot{b}}(-q)^{-\frac{\Dot{c}+\Dot{b}}{\pi}};q^2
\bigr)_\infty
}
\Bigg|.
\end{equation}
Again, the quotient of the $q$-Pochhammer symbols converges uniformly
to $1$ on $\BT$. Thus there exist $C_+>0$ and $m_+>0$ such that
\begin{equation*}
\sup_{z\in\BT}
\bigl|\Psi_{a,c}(z,m)\bigr|\leq C_+|q|^{\frac{\Dot{b}}{\pi}(m+\Ddot{b}+\Ddot{c})},\qquad m\geq m_+.
\end{equation*}
Since $\Dot{b}>0$, this also decays exponentially.

It remains to justify the behavior on the integration circle. By
Lemma~\ref{lmm:w_qdil}, after replacing $z$ and $m$ by the shifted
variables
\begin{equation*}
w=z(-q)^{-\frac{\Dot{b}+\Dot{c}}{\pi}}=z(-q)^{-1+\frac{\Dot{a}}{\pi}},
\qquad
m+\Ddot{b}+\Ddot{c},
\end{equation*}
the Laurent expansion converges whenever
\begin{equation*}
0<
\lvert z(-q)^{-1+\frac{\Dot{a}}{\pi}}\rvert
<
|q|^{-1-\lvert m+\Ddot{b}+\Ddot{c}\rvert}.
\end{equation*}
Since
\begin{equation*}
|q|^{-1}
\leq
|q|^{-1-\lvert m+\Ddot{b}+\Ddot{c}\rvert},
\end{equation*}
and $z\in\BT$, 
it is enough to require
\begin{equation*}
|q|^{-1+\frac{\Dot{a}}{\pi}}<|q|^{-1},
\end{equation*}
which is true as long as $\Dot{a}>0$. Hence the
integration circle is contained in the annulus of convergence, and
$z\mapsto\Psi_{a,c}(z,m)$ is smooth on $\BT$ for every $m\in\BZ$.

We now prove the Schwartz estimates. Let $z=e^{i\theta}$. 
From Equation~\eqref{eq:m_-inf} and \eqref{eq:m_+inf} the quotients of $q$-Pochhammer symbols are holomorphic for sufficiently large $m$, as they converge to 1 uniformly on an annulus containing $\BT$ for $m\to\pm\infty$.
Hence Cauchy's estimates give uniform bounds for all their $\theta$-derivatives.
Differentiating the remaining factors $z^{\ddot{c}}$ and
$z^{-m-\ddot{b}}$ introduces at most polynomial factors in $m$.
For every $k\geq 0$, we have then
\[
\sup_{\theta\in\mathbb R}
\lvert
\partial_\theta^k\Psi_{a,c}(e^{i\theta},m)
\rvert
\leq C_k(1+|m|)^k e^{-\delta|m|},
\qquad
\delta=
\frac{-\log|q|}{\pi}\min\{\dot{b},\dot{c}\}>0,
\]
for sufficiently large $|m|$, but, as we have just seen above, 
$\Psi_{a,c}(z,m)$ is smooth on $\BT$ for every
fixed $m$, thus we can increase $C_k$ to include all the finitely
many remaining values of $m$, which makes this estimate valid for
all $m\in\BZ$.
As a result, $\Psi_{a,c}\in\mathcal{S}(\BT\times\BZ)$ (analogous for $\overline{\Psi}_{a,c}(z,m)$).

Finally, fix the double-dotted components and allow the dotted angles to vary in the domain
$\mathcal{A}_{\Delta,\BC}^{+}$. For every fixed
$(z,m)\in\BTZ$, the defining expression for
$\Psi_{a,c}(z,m)$ is meromorphic in the dotted angles. Hence,
$\Psi_{a,c}(z,m)$, initially defined for
$(\dot{a},\dot{b},\dot{c})\in\mathcal{A}_\Delta^+$, admits
analytic continuation to $\mathcal{A}_{\Delta,\BC}^{+}$ as a meromorphic function. 
The same argument applies to
$\overline{\Psi}_{a,c}(z,m)$.
\end{proof}

\begin{prop}
\label{Prop:sym_facetqft}
    The functions $ \Psi_{a,c}$ and $\overline{\Psi}_{a,b}$ satisfy the symmetry relations
    \begin{align}
        &\overline{\Psi}_{a,b}(y,n)=\Psi_{a,c}(y^{-1},-n)y^n \label{sym_face_1}\\ 
        &\int_{\BTZ} \Psi_{a,c}(z,m) \langle yz^{-1}, m ; zy^{-1}, n \rangle \rd (z,m)=\overline{\Psi}_{b,c}(y,n)\label{sym_face_2} .
    \end{align}
\end{prop}

\begin{proof}
    Let us verify the first relation
    \begin{equation*}
        \begin{split}
        \Psi_{a,c}(y^{-1},-n)y^n=\psi_{c,b}(y^{-1},-n)y^n&=(-q)^{\frac{\Dot{c}}{\pi}n}\phi(y(-q)^{\frac{\Dot{c}+\Dot{b}}{\pi}},\Ddot{b}+\Ddot{c}-n)y^{-\Ddot{c}+n}(-q)^{-\frac{\Dot{c}}{\pi}(\Ddot{b}+\Ddot{c})}\\
        &=\overline{\psi}_{b,c}(y,n)=\overline{\Psi}_{a,b}(y,n),
        \end{split}
    \end{equation*}
where in the third equality we used Equation~\eqref{eq:invrel_phi2}.

    For the second relation, we have
    \begin{equation*}
        \begin{split}
            &\int_{\BT\times \BZ}  \Psi_{a,c}(z,m) \langle yz^{-1}, m ; zy^{-1}, n \rangle \rd (z,m)=\int_{\BT\times \BZ}  (-q)^{-\frac{\Dot{c}}{\pi}m} \phi(z^{-1}(-q)^{\frac{\Dot{b}+\Dot{c}}{\pi}},m+\Ddot{b}+\Ddot{c})\\
            &\hspace{10cm}\times
            (-q)^{-\frac{\Dot{c}}{\pi}(\Ddot{b}+\Ddot{c})}z^{\Ddot{c}+m-n}y^{n-m}\rd (z,m)\\
            &=\sum_{m\in\BZ}\sum_{e\in\BZ}\int_{\BT}  (-q)^{-\frac{\Dot{c}}{\pi}m} I^{\bigtriangleup}(m+\Ddot{b}+\Ddot{c},e;q)  z^{m-n+\Ddot{c}+e}(-q)^{-\frac{\Dot{b}+\Dot{c}}{\pi}e}y^{n-m} (-q)^{-\frac{\Dot{c}}{\pi}(\Ddot{b}+\Ddot{c})} \rd \mu(z)\\
            &=\sum_{m\in\BZ}\sum_{e\in\BZ} (-q)^{-\frac{\Dot{c}}{\pi}m} I^{\bigtriangleup}(m+\Ddot{b}+\Ddot{c},e;q)(-q)^{-\frac{\Dot{b}+\Dot{c}}{\pi}e}y^{n-m} (-q)^{-\frac{\Dot{c}}{\pi}(\Ddot{b}+\Ddot{c})}\delta_\BZ(m-n+\Ddot{c}+e)\\
            &=\sum_{m\in\BZ} (-q)^{-\frac{\Dot{c}}{\pi}m} I^{\bigtriangleup}(m+\Ddot{b}+\Ddot{c},-m+n-\Ddot{c};q)(-q)^{-\frac{\Dot{b}+\Dot{c}}{\pi}(-m+n-\Ddot{c})}y^{n-m} (-q)^{-\frac{\Dot{c}}{\pi}(\Ddot{b}+\Ddot{c})}\\
            &=\sum_{m\in\BZ} (-q)^{\frac{\Dot{b}}{\pi}m} I^{\bigtriangleup}(-n-\Ddot{b},m+\Ddot{b}+\Ddot{c};q)(-q)^{-m+n-\Ddot{c}}(-q)^{-\frac{\Dot{b}+\Dot{c}}{\pi}n}y^{n-m} (-q)^{\frac{-\Dot{c}\Ddot{b}+\Dot{b}\Ddot{c}}{\pi}}\\           
            &=\sum_{m\in\BZ} (-q)^{-\frac{\Dot{a}+\Dot{c}}{\pi}m} I^{\bigtriangleup}(-n+\Ddot{a}+\Ddot{c},m;q)(-q)^{\frac{\Dot{a}}{\pi}n}y^{n-m-\Ddot{a}} (-q)^{-\frac{\Dot{a}}{\pi}(\Ddot{a}+\Ddot{c})}\\
            &=\phi(y(-q)^{\frac{\Dot{a}+\Dot{c}}{\pi}},-n+\Ddot{a}+\Ddot{c})(-q)^{-\frac{\Dot{a}}{\pi}(\Ddot{a}+\Ddot{c})}(-q)^{\frac{\Dot{a}}{\pi}n}y^{n-\Ddot{a}}\\
            &=\phi(y(-q)^{\frac{\Dot{a}+\Dot{c}}{\pi}},n-\Ddot{a}-\Ddot{c})(-q)^{\frac{\Dot{c}}{\pi}(\Ddot{a}+\Ddot{c})}(-q)^{-\frac{\Dot{c}}{\pi}n}y^{\Ddot{c}}\\
            &=\overline{\psi}_{c,a}(y,n)=\overline{\Psi}_{b,c}(y,n),
        \end{split}
    \end{equation*}
where we used Equation~\eqref{eq:IKD2inv} and \eqref{eq:IKDparity} of the tetrahedral index in 5th equality, in the 6th equality we shifted $m$ by $-\Ddot{b}-\Ddot{c}$ and in the 8th we used the sector-reversal identity (Equation~\eqref{eq:invrel_phi2}).
\end{proof}

\begin{thm}
\label{thm:pent}
    The angle-dependent pentagon relation is satisfied:
\begin{equation*}
  \begin{split}
        \Psi_{a_1,c_1}(x,m)\Psi_{a_3,c_3}(y,s)=&\int_{\BT\times \BZ}\Psi_{a_4,c_4}\Big(\frac{y}{z},s-n\Big)\Psi_{a_2,c_2}(z,n)\Psi_{a_0,c_0}\Big(\frac{x}{z},m-n\Big)\\
    &\hspace{6cm}\times\bigg(\frac{x}{z}\bigg)^s\bigg(\frac{y}{z}\bigg)^m\bigg(\frac{z^2}{xy}\bigg)^n \rd (z,n).
  \end{split}
\end{equation*}
The pre-angle structures $(a_i,b_i,c_i)$ on five tetrahedra $T_i$ for $i\in\{0,\dots,4\}$ are required to be compatible:
\begin{equation}    \label{eq:pentagon_angle}a_1=a_0+a_2\qquad a_3=a_2+a_4\qquad c_1=c_0+a_4\qquad c_3=c_4+a_0\qquad c_2=c_1+c_3.
\end{equation}
A compatible angle structure satisfies the balancing condition $b_0+c_2+b_4=(2\pi,0)$ for the interior edge.
\end{thm}
Since the proof is rather involved, we include it in Appendix \ref{app:proof} to maintain the continuity of the main text.

\begin{prop}
\label{prop:pent_psi}
    The function $\Psi$ satisfies the ordered pentagon identity for all orderings of the vertices of the standard ordered pentagon.
\end{prop}

\begin{proof}
    The proof follows as in \cite[Proposition~4.7]{GK23}.
\end{proof}

\section{Face-type TQFT}
\label{sec:face-type}
In this section we define the partition function of the face-type TQFT as the contraction of a kinematical kernel and a dynamical content. 
The first is technically the ``easy'' part to compute as it is independent of the quantum dilogarithm. However, it involves (products of) delta--functions. To avoid issues (squares of deltas not being tempered distributions), we impose the condition $H_2(M,\BZ)=0$, where $M$ is the underlying 3-manifold. 

\subsection{Definition of the partition function}
\label{sub:part-fun}
\begin{center}
 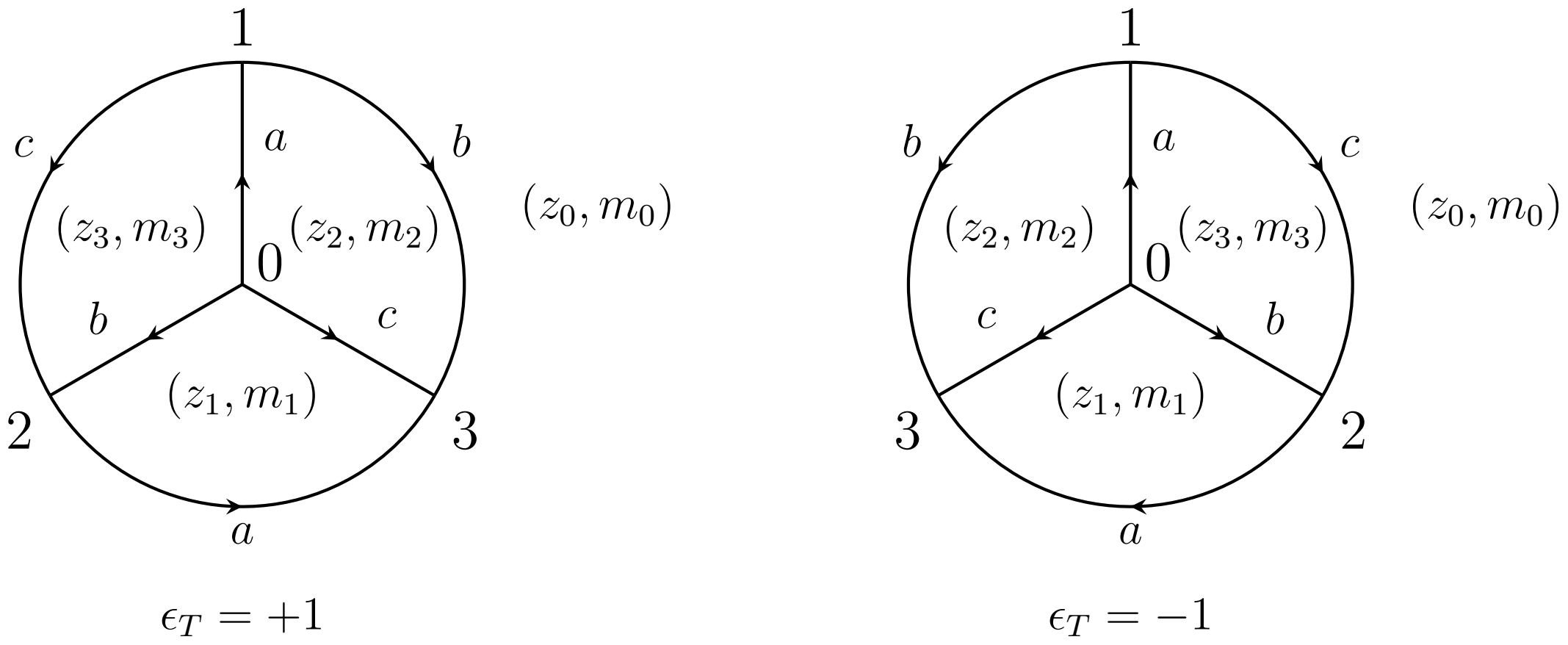
\begin{figure}[ht]
     \centering
        \begin{tikzpicture}[
  thick,
  vertex/.style={circle, draw, inner sep=2pt, fill=white}, 
  >=stealth, 
]
\tikzset{->-/.style={decoration={
  markings,
  mark=at position .5 with {\arrow{>}}},postaction={decorate}}}

  \draw[->-] (0,0) -- (0,2) node[above] {\large 1};
  \draw[->-] (0,0) -- (-1.732,-1) node[below left] {\large 2};
  \draw[->-] (0,0) -- (1.732,-1) node[below right] {\large 3};

  \node at (0,0) {};
  \node at (0.25,0.2) {\large 0};

  \draw[->-] (0,2cm) arc (90:-30:2cm) node[midway, above right] {$b$};
  \draw[->-] (90:2cm) arc (90:210:2cm) node[midway, above left] {$c$};
  \draw[->-] (-150:2cm) arc (-150:-30:2cm) node[midway, below] {$a$};

  \node at (1.1,0.5) {\normalsize
  $(z_2,m_2)$};
  \node at (-1,0.5) {\normalsize$(z_3,m_3)$};
  \node at (0,-1) {\normalsize$(z_1,m_1)$};

  \node at (3.2,0.7) {\normalsize$(z_0,m_0)$};

  \node at (0.3,1.3) {$a$};
  \node at (-1.3,-0.3) {$b$};
  \node at (1.3,-0.3) {$c$};
  \node at (0,-3) {$\epsilon_T=+1$};

  \draw[->-] (8,0) -- (8,2) node[above] {\large 1};
  \draw[->-] (8,0) -- (6.268,-1) node[below left] {\large 3};
  \draw[->-] (8,0) -- (9.732,-1) node[below right] {\large 2};

  \node at (8,0) {};
  \node at (8.25,0.2) {\large 0};

  \draw[->-] (8,0)++(0,2cm) arc (90:-30:2cm) node[midway, above right] {$c$};
  \draw[->-] (8,0)++(90:2cm) arc (90:210:2cm) node[midway, above left] {$b$};
  \draw[->-] (8,0)++(-30:2cm) arc (-30:-150:2cm) node[midway, below] {$a$};

  \node at (9.1,0.5) {\normalsize
  $(z_3,m_3)$};
  \node at (7,0.5) {\normalsize$(z_2,m_2)$};
  \node at (8,-1) {\normalsize$(z_1,m_1)$};

  \node at (11.2,0.7) {\normalsize$(z_0,m_0)$};

  \node at (8.3,1.3) {$a$};
  \node at (6.7,-0.3) {$c$};
  \node at (9.3,-0.3) {$b$};
  \node at (8,-3) {$\epsilon_T=-1$};
\end{tikzpicture}
     \caption{Labellings on a positive tetrahedron (left) and on a negative one (right).}
     \label{fig:tetr}
 \end{figure}
\end{center}

Let $\overline{M}$ be a compact, oriented $3$-manifold with toroidal
boundary, and consider the interior $M$ of $\overline{M}$, which is a non-compact oriented 3-manifold with cusps.
The combinatorial framework of our construction is based on the \textit{ideal triangulation} of $M$. 
Consider the disjoint union of finitely many standard Euclidean 3-simplices, with totally ordered vertices. 
The union is formed by gluing codimension-$1$ faces (triangles) in pairs via vertex order-preserving and orientation-reversing affine homeomorphisms. 
The quotient space, denoted by $X$, is a particular CW complex, called the $\Delta$-complex \cite{H02}, with a boundary $\partial X$, equipped with an ordered $\Delta$-complex structure inherited from $X$. 
We denote by $X_i$ the set of $i$-dimensional cells of $X$, for $i\in\{0,1,2,3\}$, and by $X_{i,j}$ the set of pairs $(a,b)$, where $a\in X_i$ and $b\in(\Delta^i)_j$ is a $j$-dimensional face of the standard $i$-dimensional simplex parametrizing $a$.
Note that $X$ is homeomorphic to a pseudo 3-manifold \cite{ST80}. The reason is that $X$ could fail to be a manifold at quotient vertices: a neighbourhood around these points might not be a 3-ball but, for example, a cone over a torus.    
In order to discard this problem, we take $M=X\setminus X_0$, and we refer to $X$ as the ideal triangulation of $M$. In such triangulations there are two types of tetrahedra, positive ($\epsilon_T=+1$) and negative ($\epsilon_T=-1$), with two types of labellings (see Fig. \ref{fig:tetr}):
\begin{itemize}
    \item a pair $(z,m):X_2\rightarrow\BT\times \BZ$ for each face of each tetrahedron called \textit{quantum state},
    \item a \textit{strict pre-angle structure}\footnote{This is often called \textit{shape structure} in the literature \cite{AK12,AK13,AK14, K16}.} on $X$, that is a map $\theta:X_{3,1}\rightarrow C$, such that for every tetrahedron $T$, we assign to each edge a number called \textit{dihedral angle} $\theta(T,-):(\Delta^3)_1\rightarrow C$, whose dotted component is
positive. The three dihedral angles at the edges of each vertex of each tetrahedron are required to sum to $\omega$. Note that the angles are not required to add up to $(2\pi,0)$ at each edge of the triangulation. If they do, we have a \textit{strict angle structure}, that is all edges are \textit{balanced}.
\end{itemize}

Having defined the angle structure, we can explain the peripheral data associated to a triangulation that we will use below.

It is known that the holonomy associated to the $\theta$ is an element of the cohomology class associated to the boundary of $\overline{M}$, i.e. $\operatorname{hol}_{\theta}
\in
H^1(\partial\overline{M};C)$.
In our case, $\partial\overline{M}$ consists of a single torus, thus we fix an oriented
meridian--longitude basis $(\mathfrak{m},\mathfrak{l})$ and we denote the
meridian holonomy by $\mu$ and half-longitude holonomy by $\lambda$, which means
$\mu=\operatorname{hol}_{\theta}(\mathfrak{m})$, $2\lambda=\operatorname{hol}_{\theta}(\mathfrak{l})$.
In the following we then denote by $(\mu,\lambda)$ our peripheral coordinates.

Recalling our conventions (see Section \ref{conventions}), we can now define the kinematical kernel and dynamical content.
\begin{defn}
    \label{def:kinematical_kernel}
    Consider the LCA group $\sA=\BT \times \BZ$, the \textit{kinematical kernel }associated to $X$ is
    \begin{equation*}
        \begin{split}
            &\hspace{1cm}K_X\in\mathcal{S}'\Big(\sA^{(\partial X)_2}\times \sA^{X_3}\Big)\\ 
            &K_X\Big((x,m),(y,n)\Big)=\int_{(z,s)\in\sA^{X_2}}\delta_{\sA^{(\partial X)_2}}(z|_{{(\partial X)_2}}/x;s|_{{(\partial X)_2}}-m)\prod_{T\in X_3}K_T\Big((z,s),(y,n)\Big)\; \rd(z,s)
        \end{split}
    \end{equation*}
    with 
    \begin{equation*}
        \begin{split}
            K_T\Big((z,s),(y,n)\Big)\coloneqq \langle z_0,s_0;y(T),n(T)\rangle^{\sign(T)}&\delta_{\sA}(z_0z_2/z_1;s_0-s_1+s_2)\\
            &\times\delta_{\sA}(z_2y(T)/z_3;s_2+n(T)-s_3)
        \end{split}
    \end{equation*}
    and $(z_i,s_i)\coloneqq(z(\partial_iT),s(\partial_iT))$. 
\end{defn}
Recall that $\mathcal{S}'(\sA)$ denotes the continuous dual of the Schwartz--Bruhat space $\mathcal{S}(\sA)$. On $\BZ$, the Haar measure is the counting measure. As a result, the Dirac distribution reduces to the Kronecker delta.

\begin{defn}
    Consider a strict (pre-)angle structure $\theta$ on $X$ and a symmetric angle-dependent quantum dilogarithm $\Psi_{a,c}(y,n)$ over $\BTZ$, with $a,c\in C$. 
    Let $\epsilon_T$ be the sign of the vertex order of $T$ relative to the orientation of $M$.
    The \textit{dynamical content} of $X$ is
    \begin{equation*}
        D_{X,\theta}(y,n)\in\mathcal{S}\Big((\BTZ)^{ X_3}\Big),\quad  D_{X,\theta}(y,n)=\prod_{T\in X_3}D_{T,\theta}(y(T),n(T))
    \end{equation*}
    where 
    \begin{equation}
        \label{eq:FT_weights}
        D_{T,\theta}=\begin{cases}
            \Psi_{a,c}, & \epsilon_T=+1,\\
            \overline{\Psi}_{a,c}, & \epsilon_T=-1.\\
        \end{cases}
    \end{equation}
\end{defn}

The partition function is then defined as the contraction of the kinematical kernel with the dynamical content.
\begin{defn}
\label{def:part_func}
    Let $(X,\theta)$ be an ideal triangulation with a strict (pre-)angle structure, the \textit{partition function} associated to this system is the push-forward along the tetrahedral variables of the product of the kinematical kernel with the dynamical content:
    \begin{equation}
\mathcal{F}^{\mathrm{FT}}_{X,\theta}=\int_{(y,n)\in(\BTZ)^{X_3}}K_XD_{X,\theta}\;\rd(y,n).
    \end{equation}
\end{defn}

\begin{rmk}
As $H_2(M;\BZ)=0$, we have $K_X\in\mathcal{S}'(\sA^{X_3})$ as in \cite[Section~5.1, equations~(53)--(55)]{GK23}.
By Lemma~\ref{lmm:angles_part}, the dynamical content $D_{X,\theta}\in\mathcal{S}(\sA^{X_3})$.
Hence the pairing $\langle K_X,D_{X,\theta}\rangle$ is well defined.
\end{rmk}

\subsection{Properties of the partition function}
The partition function in Definition \ref{def:part_func} has three remarkable properties:
\begin{itemize}
    \item[(P1)] It is invariant under ordered, angled, 2--3 Pachner moves: this is a direct consequence of Proposition \ref{prop:pent_psi}.
\item[(P2)] Let
\[
\mathcal{A}_{X,\BZ}
\coloneqq
\prod_{T\in X_3}
\left\{(\ddot{a}_T,\ddot{b}_T,\ddot{c}_T)\in\BZ^3\mid
\ddot a_T+\ddot b_T+\ddot c_T=0
\right\}
\]
be the space of integer pre-angles on $X$. The partition function defines a tempered distribution in $\ddot{\theta}$ that depends holomorphically on $\dot{\theta}$ near the strict real pre-angles, i.e. there exists an open neighbourhood $U$ of $\prod_{T\in X_3}\mathcal{A}_\Delta^+$ in $\prod_{T\in X_3}\mathcal{A}_{\Delta,\BC}^+$ such that, for every $f\in\mathcal{S}(\mathcal{A}_{X,\BZ})$, the function
\[
\dot{\theta}\longmapsto
\sum_{\ddot{\theta}\in\mathcal{A}_{X,\BZ}}
f(\ddot{\theta})\,\mathcal{F}^{\mathrm{FT}}_{X,(\dot{\theta},\ddot{\theta})},
\]
initially defined on $\prod_{T\in X_3}\mathcal{A}_\Delta^+$, extends holomorphically to $U$.
This follows from Definition~\ref{def:part_func} and Lemma~\ref{lmm:angles_part}.
    \item[(P3)] It is angle gauge-invariant: this is the content of Lemma \ref{lem:gauge} below. 
\end{itemize}

Proving that the partition function descends to the invariant of $\overline{M}$ would require a strengthening of (P2) (similarly to what happens in \cite{AK12}). Instead we opt for a detour and we prove it at the end of Section~\ref{sec:ft-et} in Theorem~\ref{thm:ft_descent} from a different perspective.

\subsubsection{Gauge-invariance of angles}
\begin{figure}[!htpb]
\begin{center}
\begin{tikzpicture}[scale=2]
\coordinate (n) at (1,3);
\coordinate (s) at (1,0);
\coordinate (w) at (0,1.5);
\coordinate (e) at (2,1.5);
\coordinate (nw) at (.5,2);
\coordinate (sw) at (.5,1);
\coordinate (ne) at (1.5,2);
\coordinate (se) at (1.5,1);
\draw [dashed] (w)--(nw)--(ne)--(e)(n)--(nw)--(s)--(ne)--(n);
\draw[dotted] (n)--(s);
\draw[thick] (w)--(sw)--(se)--(e)(w)--(s)--(e)--(n)--(w)(n)--(sw)--(s)--(se)--(n);
\node at (1.1,1.5) {$e$};
\node at (1.15,1.09) {$u_1$};
\node at (1.65,1.35) {$u_2$};
\node at (0.3,1.35) {$u_6$};
\node at (1.15,1.9) {$u_4$};
\node at (1.65,1.7) {$u_3$};
\node at (0.35,1.65) {$u_5$};
\end{tikzpicture}
\caption{The bipyramid $SP_6$.}
\label{fig:SP6}
\end{center}
\end{figure}
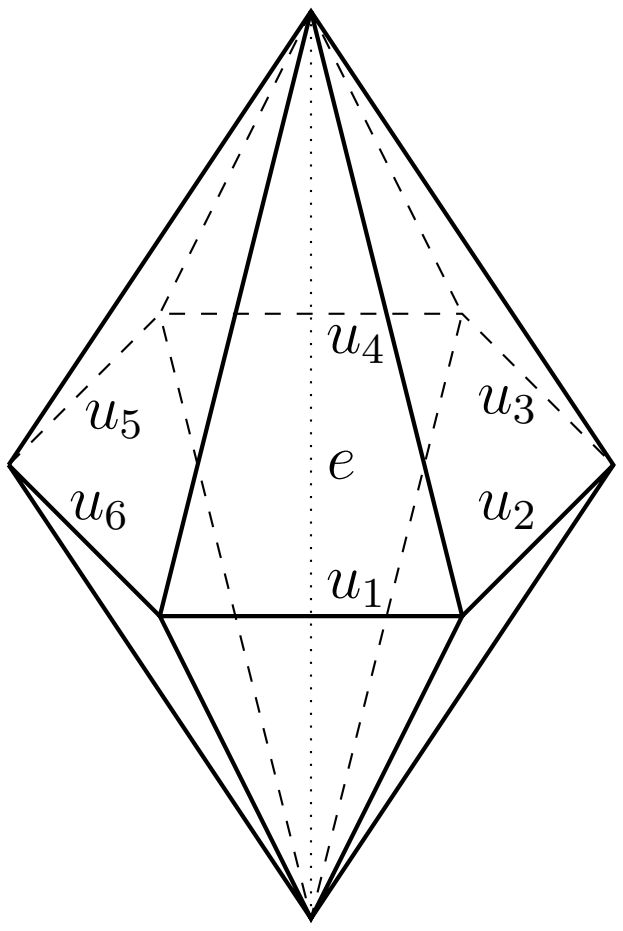

Following \cite{AK12,GK18}, let $SP_n$ be a bipyramid with base a polygon $P_n$ with $n$ sides. The bipyramid can be triangulated into $n$ positively oriented tetrahedra enumerated by $i=1,\dots, n$ in cyclic order around the one common central interior edge $e$. See Fig. \ref{fig:SP6} for an explanation of the notation used in the following steps.

Consider
\begin{equation*}
    \begin{split}
        \Psi_{a,c}(z,m)&=(-q)^{-\frac{\Dot{c}}{\pi}m} \phi(z^{-1}(-q)^{\frac{\Dot{c}+\Dot{b}}{\pi}}, m+\Ddot{c}+\Ddot{b})
        z^{\Ddot{c}}(-q)^{-\frac{\Dot{c}}{\pi}(\Ddot{c}+\Ddot{b})}\\
        &=(-q)^{-\frac{\Dot{c}}{\pi}m} \phi(z^{-1}(-q)^{1-\frac{\Dot{a}}{\pi}}, m-\Ddot{a})
        z^{\Ddot{c}}(-q)^{\frac{\Dot{c}}{\pi}(\Ddot{a})}.
    \end{split}
\end{equation*}
We gauge transform the angle structure $\theta$ by $\eta\in C$ through the shift of the angles $a_i\mapsto a'_i=a_i$, $b_i\mapsto b'_i=b_i-\eta$ and $c_i\mapsto c'_i=c_i+\eta$ such that $a'_i+b'_i+c'_i=\omega$. Consequently, we obtain
\begin{equation*}
    \frac{\Psi_{a,c+\eta}(z,m)}{\Psi_{a,c}(z,m)}=f_{\eta}(z,m)(-q)^{\frac{\Dot{\eta}}{\pi}\Ddot{a}}
\end{equation*}
with
\begin{equation*}
    f_{\eta}(z,m)=z^{\Ddot{\eta}}(-q)^{-\frac{\Dot{\eta}}{\pi}m}.
\end{equation*}
By introducing the notation
\begin{equation*}
    \langle x, m;u,p|T(a,c)|y, n;v,s\rangle\coloneq \langle x,m; v/u, s-p\rangle \delta_{\BTZ}(xu/y,m+p-n)\Psi_{a,c}(v/u,s-p)
\end{equation*}
and identifying $u_1=u_{n+1}$, the gauge transformed partition function is
\begin{equation*}
   \begin{split}
        \mathcal{F}^{\mathrm{FT}}_{SP_n,\theta '}&=\sum_{p_1,\dots,p_n\in \BZ^n}\int_{\BT^n}\prod_{i=1}^n\langle x_i, m_i ; u_i , p_i | T(a_i,c_i+\eta) | y_i, n_i; u_{i+1}, p_{i+1}\rangle \;\rd\mu(u_1,\dots, u_n)\\
        &=(-q)^{\frac{\Dot{\eta}}{\pi}\sum_{i=1}^n \Ddot{a}_i}\sum_{p_1,\dots,p_n\in \BZ^n}\int_{\BT^n}\prod_{i=1}^n\langle x_i, m_i ; u_i , p_i | T(a_i,c_i) | y_i, n_i; u_{i+1}, p_{i+1}\rangle \\
        &\hspace{8cm}\times \frac{f_{\eta}(u_{i+1},p_{i+1})}{f_{\eta}(u_{i},p_{i})}\;\rd\mu(u_1,\dots, u_n)
   \end{split}
\end{equation*}
If the double-dotted component of the total angle around the internal
edge $e$  vanishes, then $\sum_{i=1}^{n}\ddot{a}_i=0$, and the first factor is equal to $1$.

Concerning negatively oriented tetrahedron, the cyclic order of the
angles is reversed. The gauge transformation becomes
$
(a,b,c)\longmapsto(a,b+\eta,c-\eta)$. However, due to the symmetry relation \eqref{sym_face_1}, the resulting quotient is the same as in the positively oriented case:
\begin{equation*}
    \frac{\overline{\Psi}_{a,c-\eta}(z,m)}
     {\overline{\Psi}_{a,c}(z,m)}
=
f_{-\eta}(z,m)
(-q)^{\frac{\dot\eta}{\pi}\ddot{a}}.
\end{equation*}
This means that the previous computation applies to an arbitrary configuration of tetrahedra around the internal edge.

We have effectively proved the following lemma.
\begin{lemma}
\label{lem:gauge}
    The partition function is invariant under any gauge transformation associated with an internal edge, provided that the $\BZ$-component of the total angle around that edge is 0. In the case of balanced edges, this is automatically satisfied. 
\end{lemma}

\subsection{Examples}
\label{sub:examples}
In this section, we are going to provide several examples of computations of the FT partition function. The oriented triangulated pseudo 3-manifold $X$ is represented by a diagram, in which a tetrahedron $T$ is represented by an element:
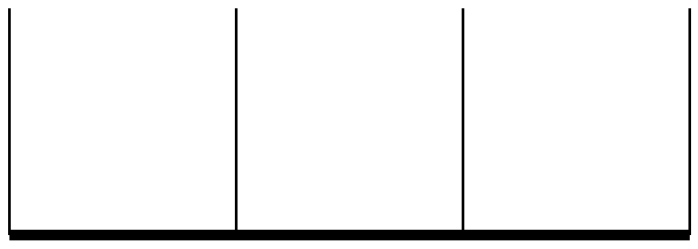
\begin{center}
\vspace{0.25cm}
\begin{tikzpicture}[line width=1pt, scale=1.5]
  \draw[line width=2pt] (0,0) -- (3,0);
  
  \draw[line width=0.5pt]  (0,0) -- (0,1);
  \draw[line width=0.5pt]  (1,0) -- (1,1);
  \draw[line width=0.5pt]  (2,0) -- (2,1);
  \draw[line width=0.5pt]  (3,0) -- (3,1);
\end{tikzpicture}
\vspace{0.25cm}
\end{center}
Vertical segments from left to right correspond to the faces $\partial_0 T,\partial_1 T,\partial_2 T,\partial_3 T$. Gluing tetrahedra is represented by joining the corresponding vertical segments. The approach is similar to \cite{AK12}.

\subsubsection{The complement of the trefoil}
The complement of the trefoil is represented by the diagram:

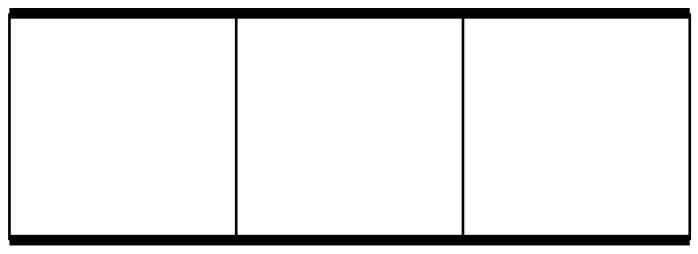
\begin{center}
\begin{tikzpicture}[line width=1pt, scale=1.5]
\vspace{0.25cm}
  \draw[line width=2pt] (0,1) -- (3,1);
  \draw[line width=2pt] (0,0) -- (3,0);
  
  \draw[line width=0.5pt]  (0,0) -- (0,1);
  \draw[line width=0.5pt]  (1,0) -- (1,1);
  \draw[line width=0.5pt]  (2,0) -- (2,1);
  \draw[line width=0.5pt]  (3,0) -- (3,1);
\end{tikzpicture}
\vspace{0.25cm}
\end{center}
We choose an orientation such that we have two positive tetrahedra $T_1$ and $T_2$. In the $\Delta$-complex data we have two edges $e_0,e_1$ with weights:
\begin{equation*}
    \begin{split}
    &\dot{w}_X(e_0)=\dot{c}_1+\dot{c}_2= 2\dot{w},\hspace{1.5cm} \dot{w}_X(e_1)=2(2   \dot{\omega}-\dot{w})\\
        &\ddot{w}_X(e_0)=\ddot{c}_1+\ddot{c}_2=2 \ddot{w},\hspace{1.5cm} \ddot{w}_X(e_1)=-2\ddot{w}.
    \end{split}
\end{equation*}
The trefoil is not hyperbolic. As a result, the completely balanced case $w=(\pi,0)$ cannot be accessed directly. However, we can evaluate the discrete components at $\ddot{c}_i= 0, \ddot{a}_i= 0$, for $i\in\{1,2\}$, and approach the balanced case arbitrarily closely via the continuous limit:
\begin{equation}
    \label{eq:limit_angles}
    \begin{split}
        \dot{c}_i\rightarrow \pi,\quad \dot{a}_i\rightarrow 0,\qquad i\in\{1,2\}.
    \end{split}
\end{equation}

The partition function is
\begin{equation*}
\begin{split}
        \mathcal{F}^{\mathrm{FT}}_{X,\theta}=&\int_{(\BTZ)^4}\rd(x_0,m)\rd(x_1,n)\rd(x_2,v)\rd(x_3,u)\;\delta_{\BTZ}(x_0x_2/x_1,m+v-n)\times\\
        &\hspace{2.5cm}\times \delta_{\BTZ}(x_3x_1/x_2,u+n-v) \langle x_0,m;x_3/x_2,u-v\rangle
    \langle x_3,u;x_0/x_1,m-n\rangle\times \\
    &\hspace{2.5cm}\times\Psi_1(x_3/x_2,u-v)\Psi_2(x_0/x_1,m-n)\\
    &=\int_{(\BTZ)^2}\rd(x_0,m)\rd(x_2,v)\;x_0^{-2m}\Psi_2(x_2x_0,m+v)\Psi_1(x_2,v)\\
&=\int_{(\BTZ)^2}\rd(x_0,m)\rd(x_2,v)\;x_0^{-2m}(-q)^{-\frac{\Dot{c}_2}{\pi}(m+v)} \phi^{-1}(x_2x_0(-q)^{-\frac{\Dot{c}_2+\Dot{b}_2}{\pi}}, m+v+\Ddot{c}_2+\Ddot{b}_2)\\
        &\quad\times(x_2x_0)^{\Ddot{c}_2}(-q)^{-\frac{\Dot{c}_2}{\pi}(\Ddot{c}_2+\Ddot{b}_2)}
(-q)^{-\frac{\Dot{c}_1}{\pi}v} \phi^{-1}(x_2(-q)^{-\frac{\Dot{c}_1+\Dot{b}_1}{\pi}}, v+\Ddot{c}_1+\Ddot{b}_1)
        (x_2)^{\Ddot{c}_1}(-q)^{-\frac{\Dot{c}_1}{\pi}(\Ddot{c}_1+\Ddot{b}_1)} \\
    &=\int_{\BTZ}\rd(x_0,m)\;x_0^{-2m+\ddot{c}_2} (-q)^{\frac{1}{\pi}(\dot{c}_2(\ddot{a}_2-\ddot{a}_1)-\dot{a}_1(\ddot{c}_2+\ddot{c}_1))}(-q)^{-\frac{\dot{c}_2}{\pi}m}\\
    &\qquad \times I_2((1,1,-\infty,-\infty);(x_0(-q)^{\frac{\dot{a}_2-\dot{a}_1}{\pi}},m+\ddot{a}_1-\ddot{a}_2);((-q)^{1-2\frac{\dot{w}}{\pi}},2\ddot{w}))
\end{split}
\end{equation*}
In the last equality, we introduced $y=x_2(-q)^{\dot{a}_1/\pi}$ and $s=v-\ddot{a}_1$. 
The contour in $I_2$ then has $|y|=|q|^{\dot{a}_1/\pi}<1$ and $\bigl|yx_0(-q)^{(\dot{a}_2-\dot{a}_1)/\pi}\bigr|=|q|^{\dot{a}_2/\pi}<1$. 
For angles sufficiently close to \eqref{eq:limit_angles}, we have $\dot{a}_1<\pi/2$, so the fixed circle $|y|=|q|^{1/2}$ lies inside this contour.
Since both moduli decrease as the contour shrinks, by the product formula for the Woronowicz qdil, neither of the two $\phi^{-1}$ has a pole in the annulus $|q|^{1/2}\leq |y|\leq |q|^{\dot{a}_1/\pi}$. 
Hence we can deform the contour to the fixed circle $|y|=|q|^{1/2}$ and we use this contour for the limit below.

In the limit $w\rightarrow(\pi,0)$ (fully balanced), the integrand can be calculated with a particular case of the integral Saalsch\"utz summation formula (see Appendix \ref{app:wor_qdil}, Equation~\eqref{eq:saal_case})
\begin{equation*}
    I_2((1,1,-\infty,-\infty);(x_0,m);(-q^{-1},0))=(-q)^{m}x_0^{-m}.
\end{equation*}
The result is
\begin{equation*}
    \lim_{w\rightarrow(\pi,0)}\mathcal{F}^{\mathrm{FT}}_{X,\theta}=\int_{\BTZ}\rd(x,m)\;x^{-3m}=\sum_{m\in\BZ}\int_{\BT}\frac{\rd x}{2\pi i}x^{-3m-1}=1
\end{equation*}

\subsubsection{The complement of the figure-eight knot}
\label{sub:ft-figure-eight}
The complement of the figure-eight knot is represented by the diagram:
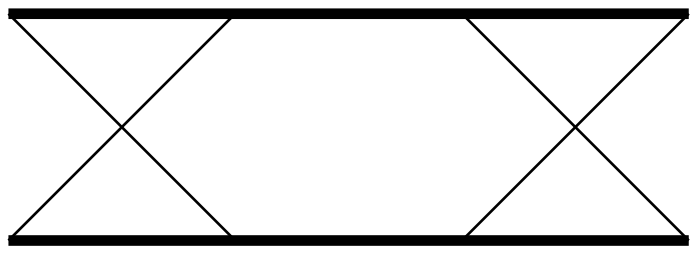
\begin{center}
\vspace{0.25cm}
\begin{tikzpicture}[line width=1pt, scale=1.5]

  \draw[line width=2pt] (0,1) -- (3,1);
  \draw[line width=2pt] (0,0) -- (3,0);
  
  \draw[line width=0.5pt] (0,1) --  (1,0);
  \draw[line width=0.5pt]  (1,1) -- (0,0);
  
  \draw[line width=0.5pt]  (3,1) -- (2,0);
  \draw[line width=0.5pt]  (2,1) -- (3,0);
\end{tikzpicture}
\vspace{0.25cm}
\end{center}
We choose an orientation such that we have a positive tetrahedron $T_+$ and a negative tetrahedron $T_-$. The lower bar is $T_+$ and the upper bar is $T_-$. Reading the upper
bar from right to left, the faces in local order are
$(x_0,x_1,x_2,x_3)$ on $T_+$ and $(x_2,x_3,x_0,x_1)$ on $T_-$.
In the $\Delta$-complex data we have two edges $e_0,e_1$ with weights:
\begin{equation}
    w_X(e_0)=2a_++c_++2b_-+c_-=4 w,\qquad w_X(e_1)=2(2\omega-2w).
\end{equation}
The completely balanced case is obtained when $w=(\pi/2,0)$, in which case we have $2b_++c_+=2b_-+c_-$.

For strict balanced angles, the partition function is
\begin{equation*}
    \begin{split}
        \mathcal{F}^{\mathrm{FT}}_{X,\theta}&=\int_{(\BTZ)^4}\rd(x_0,m)\rd(x_1,s)\rd(x_2,n)\rd(x_3,r)\\
        &\times\delta_{\BTZ}(x_0x_2/x_1,m+n-s)\delta_{\BTZ}(x_2x_0/x_3,m+n-r)\\
        &\times \langle x_0,m;x_3/x_2,r-n\rangle \langle x^{-1}_2,-n;x_1/x_0,s-m\rangle \Psi_{a_+,c_+}(x_3/x_2,r-n)\overline{\Psi}_{a_-,c_-}(x_1/x_0,s-m)\\
        &=\int_{\BTZ} \Psi_{a_+,c_+}(x,m)x^{2m}\;\rd(x,m)\int_{\BTZ} \overline{\Psi}_{a_-,c_-}(y,n)y^{-2n}\;\rd(y,n)
    \end{split}
\end{equation*}
Let us focus on the first integral (we omit the $_+$ on the angles for clarity)
\begin{equation*}
    \begin{split}
        \int_{\BTZ} \Psi_{a,c}(x,m)x^{2m}d(x,m)&=\int_{\BTZ}\phi(x^{-1}(-q)^{\frac{\Dot{b}+\Dot{c}}{\pi}},m+\Ddot{b}+\Ddot{c}) 
        x^{\Ddot{c}+2m}(-q)^{-\frac{\Dot{c}}{\pi}m-\frac{\Dot{c}}{\pi}(\Ddot{c}+\Ddot{b})}\;\rd(x,m)\\
        &=\sum_{m,e\in\BZ}\int_{\BT} I^{\bigtriangleup}(m+\Ddot{b}+\Ddot{c},e;q) (-q)^{-\frac{\Dot{c}}{\pi}m-\frac{\Dot{b}+\Dot{c}}{\pi}e-\frac{\Dot{c}}{\pi}(\Ddot{c}+\Ddot{b})}
        x^{\Ddot{c}+2m+e}\;\rd\mu(x)\\
        &=\sum_{m\in\BZ} I^{\bigtriangleup}(m+\Ddot{b}+\Ddot{c},-\Ddot{c}-2m;q) (-q)^{-\frac{\Dot{c}}{\pi}m+\frac{\Dot{b}+\Dot{c}}{\pi}(\Ddot{c}+2m)}
        (-q)^{-\frac{\Dot{c}}{\pi}(\Ddot{c}+\Ddot{b})}\\
        &=(-q)^{\frac{\Dot{b}\Ddot{c}-\Dot{c}\Ddot{b}}{\pi}}\sum_{m\in\BZ}(-q)^{\frac{2\Dot{b}+\Dot{c}}{\pi}m}I^{\bigtriangleup}(-m-\Ddot{b}-\Ddot{c},\Ddot{b}-m;q)\\
        &=(-q)^{\frac{\Dot{b}\Ddot{c}-\Dot{c}\Ddot{b}}{\pi}}\sum_{m\in\BZ}(-q)^{\left(1+\frac{{\Dot{\lambda}}}{\pi}\right)m}I^{\bigtriangleup}(-\Ddot{b}+m,m+\Ddot{b}+\Ddot{c};q)(-q)^{-2m-\Ddot{c}}\\
        &=(-q)^{\frac{\Dot{a}}{\pi}\Ddot{\lambda}}\sum_{m\in\BZ}(-q)^{\left(\frac{{\Dot{\lambda}}}{\pi}-1\right)m}I^{\bigtriangleup}(m-\Ddot{\lambda},m;q)
    \end{split}
\end{equation*}
where we shifted $m$ by $-\Ddot{b}-\Ddot{c}$.

For the second integral, $y\mapsto y^{-1}$ gives the same calculation
with the integer angles negated, by Equation~\eqref{def:qdil_ang}. The result is then
\begin{equation*}
\begin{split}
\mathcal{F}^{\mathrm{FT}}_{X,\theta}
=&
(-q)^{\frac{\dot{\mu}\,\ddot{\lambda}}{\pi}}
\left(
\sum_{m\in\BZ}
(-q)^{\frac{\dot{\lambda}}{\pi}m}
I_{\bigtriangleup}(m-\ddot{\lambda},m;q^2)
\right)
\left(
\sum_{n\in\BZ}
(-q)^{\frac{\dot{\lambda}}{\pi}n}
I_{\bigtriangleup}(n+\ddot{\lambda},n;q^2)
\right).
\end{split}
\end{equation*}
with $\mu=a_+-a_-=b_+-b_-$, $\lambda=b_--a_-=b_+-a_+$.

Anticipating the result from the Section~\ref{sec:ft-et}, we can rewrite the FT partition function in terms of the first ET partition function. 
Let $k=-m-n$, then
\begin{equation*}
\begin{split}
\mathcal{F}^{\mathrm{FT}}_{X,\theta}
=&
(-q)^{\frac{\dot{\mu}\,\ddot{\lambda}}{\pi}}
\sum_{k\in \BZ}(-q)^{-k\dot{\lambda}/\pi}\sum_{m\in\BZ}I_{\bigtriangleup}(m+k,m+k+\ddot{\lambda};q^2)I_{\bigtriangleup}(m+\ddot{\lambda},m;q^2)\\
=&
(-q)^{\frac{\dot{\mu}\,\ddot{\lambda}}{\pi}}
\sum_{k\in \BZ}(-q)^{-k\dot{\lambda}/\pi}
I^{4_1}_{3D}(k,\ddot{\lambda};q^2).
\end{split}
\end{equation*}
See Subsection~\ref{sub:ft-et-figure-eight} for further comments on this result.

\subsubsection{The complement of the knot $5_2$}
\label{sub:ft-five-two}
The complement of the $5_2$ knot is represented by the diagram:

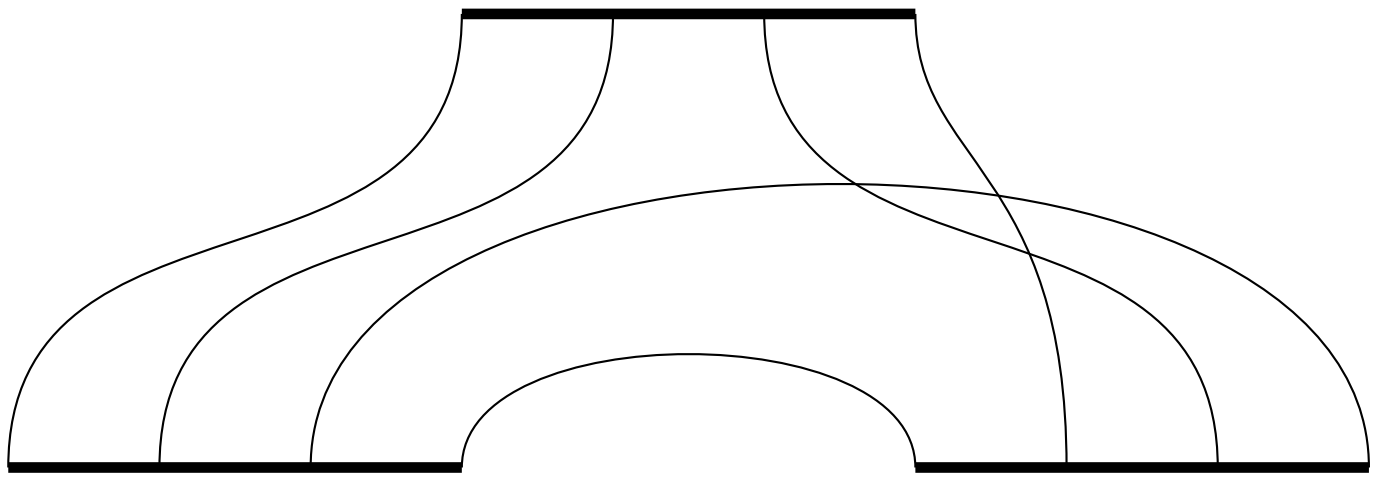
\begin{center}
\vspace{0.25cm}
    \begin{tikzpicture}
 \draw[line width=2pt] (0,0)--(3,0);
 \draw[line width=2pt] (6,0)--(9,0);
 \draw[line width=2pt] (3,3)--(6,3);
 \draw(3,0)..controls (3,1) and (6,1)..(6,0);
 \draw(0,0)..controls (0,2) and (3,1)..(3,3);
 \draw(1,0)..controls (1,2) and (4,1)..(4,3);
 \draw(2,0)..controls (2,2.5) and (9,2.5)..(9,0);
 \draw(5,3)..controls (5,1) and (8,2)..(8,0);
 \draw(6,3)..controls (6,2) and (7,2)..(7,0);
 \end{tikzpicture}
 \vspace{0.25cm}
\end{center}

We choose an orientation such that we have three positive tetrahedra $T_1$, $T_2$ and $T_3$. The lower bars are $T_1,T_2$ from left to right.
Reading the upper bar from right to left, the local face orders are
$(z,u,w,x)$ on $T_1$, $(x,y,v,w)$ on $T_2$ and $(y,v,u,z)$ on $T_3$.
In the $\Delta$-complex data we have three edges $e_0,e_1,e_2$ with weights:
\begin{equation*}
\begin{split}
    &w_X(e_0)=2\omega-a_1-c_2+2a_3\\
     &w_X(e_1)=2\omega-b_1-a_2+2c_3+b_3\\
    &w_X(e_2)=2\omega-c_1-b_2+b_3.\\
\end{split}
\end{equation*}
The completely balanced case is obtained when 
\begin{equation*}
    2a_3=a_1+c_2\qquad b_3=c_1+b_2.
\end{equation*}
The half-longitude holonomy coordinate is $\lambda=a_1-a_3+b_2-c_1$
\cite[Sec.~11.6]{AK12} and the meridian holonomy coordinate is $\mu=a_1-a_3$.

For strict balanced angles, we use the transformation
\begin{equation}
    \label{eq:transf}
    \int_{\BTZ}\Psi_{a,c}(z,m)\langle z^{-1},-m;y,n\rangle\; \rd(z,m)=\Psi_{c,b}(y,n)y^{n}
\end{equation}
which can be obtained similarly to Equation~\eqref{sym_face_1} and by using Equation~\eqref{sym_face_2}. Then the partition function is
\begin{equation}
    \begin{split}
        \mathcal{F}^{\mathrm{FT}}_{X,\theta}&=\int_{(\BTZ)^6}\rd(x,m)\rd(y,s)\rd(z,n)\rd(w,r)\rd(v,g)\rd(u,p)\;
        \delta_{\BTZ}(zw/u,n+r-p)\\
        &\hspace{2cm}\times\delta_{\BTZ}(xv/y,m+g-s) \delta_{\BTZ}(yu/v,s+p-g)\\
        &\hspace{2cm}\times \Psi_{a_1,c_1}(x/w,m-r)\Psi_{a_2,c_2}(w/v,r-g)\Psi_{a_3,c_3}(z/u,n-p)\\
        &\hspace{2cm} \times \langle z,n;x/w,m-r\rangle \langle x,m;w/v,r-g\rangle \langle y,s;z/u,n-p\rangle\\
        =&\int_{(\BTZ)^2}\rd(w,r)\,\rd(x,m)\; w^r x^{-m}\,
    \Psi_{a_1,c_1}(x/w,m-r)\,
    \Psi_{c_2,b_2}((wx)^{-1},-r-m)\\
 &\hspace{2cm}\times\Psi_{a_3,c_3}(w^{-1},-r)\\
        &=(-q)^{\frac{\dot{a}_1-\dot{a}_3}{\pi}\ddot{\lambda}}\int_{\BTZ}\rd(x,m)\,(-q)^{\frac{m'}{\pi}\dot{\lambda}}(x')^{-m'-\ddot{\lambda}}\chi_{5_2}(x',m')
    \end{split}
\end{equation}
where $x'=x(-q)^{\frac{-\dot{a}_3+\dot{a}_1}{\pi}}$, $m'=m-\ddot{a}_1+\ddot{a}_3$
and
\begin{equation*}
    \chi_{5_2}(x,m)=\sum_{n\in\BZ}\int_{|z|=|q|^{-1+\frac{\dot{a}_3}{\pi}}}\frac{\rd z}{2\pi i z}\,\frac{z^n}{\phi(xz,n+m)\,\phi(z/x,n-m)\,\phi(z,n)}.
\end{equation*}
Putting $z=w^{-1}(-q)^{-1+\frac{\dot a_3}{\pi}}$ and $n=-r-\ddot a_3$
gives the three factors in $\chi_{5_2}(x',m')$. By $2a_3=a_1+c_2$,
the radii of $x'z,z/x',z$ are $|q|^{-1+\dot a_1/\pi}$,
$|q|^{-1+\dot c_2/\pi}$ and $|q|^{-1+\dot a_3/\pi}$, respectively.
Thus each Laurent expansion converges on its contour by
Lemma~\ref{lmm:w_qdil}. 

By expanding the inverse of $\phi$ in terms of $I_{\bigtriangleup}$, we can rewrite the invariant as
\begin{equation*}
    \begin{split}
        \mathcal{F}^{\mathrm{FT}}_{X,\theta}&=(-q)^{\frac{\dot{a}_1-\dot{a}_3}{\pi}\ddot{\lambda}}\sum_{e,f,g\in\BZ}(-q)^{\frac{\dot{\lambda}}{\pi}(e-f-\ddot{\lambda})} I_{\bigtriangleup}\bigl(-2f-g-\ddot{\lambda},e;q^2\bigr)I_{\bigtriangleup}\bigl(-2e-g+\ddot{\lambda},f;q^2\bigr)\\
&\hspace{3.5cm}\times I_{\bigtriangleup}\bigl(-e-f-g,g;q^2\bigr)(-q)^{e+f+g}.        
\end{split}
\end{equation*}
With the change of variables $m'=e-f-\ddot{\lambda}$ and $n=-e-f-g$, we get 
\[
\begin{split}
\mathcal{F}^{\mathrm{FT}}_{X,\theta}
 &=\sum_{m'\in\BZ}(-q)^{\frac{\dot{\mu}\,\ddot{\lambda}+\dot{\lambda}m'}{\pi}}
   \sum_{n,e\in\BZ} I_{\bigtriangleup}(n+m',e;q^2)I_{\bigtriangleup}(n-m',e-\ddot{\lambda}-m';q^2)\,
 I_{\bigtriangleup}(2e-\ddot{\lambda}-m',n;q^2)\\
 &=\sum_{m'\in\BZ}(-q)^{\frac{\dot{\mu}\,\ddot{\lambda}+\dot{\lambda}m'}{\pi}}
 I^{5_2}_{3D}(-m',\ddot{\lambda};q^2).
\end{split}
\]
See Subsection~\ref{sub:ft-et-five-two} for further comments on this result.

\subsubsection{Manifold with conical singularities: $S^3$}
The sphere $S^3$ is represented by the diagram:
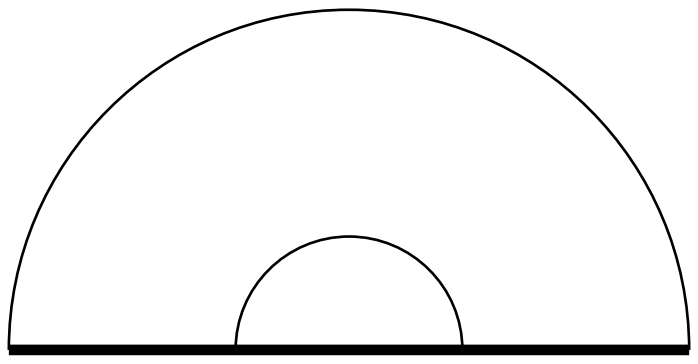
\begin{center}
\vspace{0.25cm}
\begin{tikzpicture}[line width=1pt, scale=1.5]
  \draw[line width=2pt] (0,0) -- (3,0);
  
  \draw[line width=0.5pt]  (1.5,0)++(0:1.5cm) arc (0:180:1.5cm);
  \draw[line width=0.5pt]  (1.5,0)++(0:0.5cm) arc (0:180:0.5cm);
  \vspace{0.25cm}
\end{tikzpicture}

\end{center}
We choose an orientation such that we have one positive tetrahedron $T$. In the $\Delta$-complex data we have two edges $e_0,e_1$ with weights:
\begin{equation*}
    w_X(e_0)=c;\qquad w_X(e_1)=2\omega-c.
\end{equation*}

The partition function is
\begin{equation*}
    \begin{split}
\mathcal{F}^{\mathrm{FT}}_{X,\theta}&=\int_{(\BTZ)^2}\rd(y,n)\rd(x,m)\; \Psi_{a,c}(y/x,n-m)\langle y,n;y/x,n-m\rangle \delta_{\BTZ}(y,n)\\
&=
\int_{\BTZ}\rd(z,m)\;  \Psi_{a,c}(z,m)=\Psi_{c,b}(1,0)=\frac{(-q)^{-\frac{\dot{a}\ddot{c}}{\pi}}}{\phi(-q^{-1}(-q)^{\frac{\Dot{c}}{\pi}},\ddot{c})}
    \end{split}
\end{equation*}
where in the third equality we used Equation~\eqref{eq:transf} for $(y,n)=(1,0)$ and in the last equality we used the Fourier transformation formula in Equation~\eqref{eq:fourier_1}. 
Since $\phi(-q^{-1},0)=0$, the partition function has a simple pole at $c=0$. We therefore fix
$\ddot{c}=0$ and define the renormalized partition function by the limit
\begin{equation*}
\widetilde{\mathcal{F}}^{\mathrm{FT}}_{X,\theta}
\coloneqq
\lim_{\dot{c}\to0^+}
\phi\left(
-q^{-1}(-q)^{\frac{\dot{c}}{\pi}},
0
\right)
\mathcal{F}^{\mathrm{FT}}_{X,\theta}
=1.
\end{equation*}

\section{Edge-type TQFTs}
Having introduced the face-type TQFT in the previous section, we define two more TQFTs by taking the Weil transform of $\psi_{a,c}$: once with respect to $\BT$ and another time with respect to $\BZ$. We show that the invariant found from the first TQFT is identified with the 3D-index of Dimofte, Gaiotto and Gukov \cite{DGG13}, while the other produces the meromorphic 3D-index of Garoufalidis and Kashaev \cite{GK18}.

In the literature, these types of TQFT are also known as Turaev-Viro type \cite{AK13,KLV12,GK18} as the state variables are on the edges of the ideal triangulation, similarly to what happens with the original Turaev-Viro invariants \cite{TV92}.

\subsection{Edge-type TQFT $\BZ\times \BZ$}
\label{sub:edge-type-1}
We compute the $\BT$-Weil transform of the angled qdil $\psi_{a,c}$ and its conjugate, we obtain a function $\psi^{\mathrm{E1}}_{a,c}: \BZ\times \BZ\to \BC$ and its conjugate defined by
\begin{align}
    \label{eq:ET1_weights}
        \psi^{\mathrm{E1}}_{a,c}(m,n)=\psi^{\mathrm{E1}}_{a,c}((x,m),(y,n))&=\int_{\BT} \Psi_{b,a}(z,m)z^n \ \rd \mu(z)\\
        \overline{\psi}^{\mathrm{E1}}_{a,c}(m,n)=\overline{\psi}^{\mathrm{E1}}_{a,c}((x,m),(y,n))&=\int_{\BT} \overline{\Psi}_{b,a}(z,m)z^{-n}\ \rd \mu(z)=\psi^{\mathrm{E1}}_{\overline{a},\overline{c}}(m,n)
\end{align}

\begin{rmk}
    \label{rmk:E1_sum}
    By Lemma~\ref{lmm:angles_part}, $\Psi_{b,a}\in\mathcal{S}(\BTZ)$. 
    The $\BT$-Weil transform gives $\psi^{\mathrm{E1}}_{a,c},\overline{\psi}^{\mathrm{E1}}_{a,c}\in\mathcal{S}(\BZ^2)$, in particular, each local factor is absolutely summable on $\BZ^2$.
\end{rmk}

\begin{prop}
    \label{prop:edge-type}
   We have
\begin{equation}
    \label{eq:edge-type}
       \begin{split}
        \psi^{\mathrm{E1}}_{a,c}(m,n)
        &=(-q)^{-\frac{\Dot{a}}{\pi}m+\frac{\Dot{a}+\Dot{c}}{\pi}n}(-q)^{\frac{-\Dot{a}\Ddot{c}+\Dot{c}\Ddot{a}}{\pi}}I^{\bigtriangleup}(m+\Ddot{a}+\Ddot{c},-n-\Ddot{a};q)\\
        \overline{\psi}^{\mathrm{E1}}_{a,c}(m,n)
        &=(-q)^{-\frac{\Dot{a}}{\pi}m+\frac{\Dot{a}+\Dot{c}}{\pi}n}(-q)^{\frac{\Dot{a}\Ddot{c}-\Dot{c}\Ddot{a}}{\pi}}I^{\bigtriangleup}(m-\Ddot{a}-\Ddot{c},-n+\Ddot{a};q).
\end{split}
\end{equation}
   Moreover, $\psi^{\mathrm{E1}}_{a,c}$ satisfies the symmetry relations
\begin{equation*}
\begin{split}
         &\overline{\psi}^{\mathrm{E1}}_{b,c}(m,n)= \psi^{\mathrm{E1}}_{c,b}(-m,n-m)\\
        &\psi^{\mathrm{E1}}_{c,b}(m-n,-n) = \overline{\psi}^{\mathrm{E1}}_{c,a}(m,n).
\end{split}
\end{equation*}
\end{prop}

\begin{proof}
By using the definition of $\psi_{a,c}$, the result follows from a straightforward computation:
\begin{equation*}
    \begin{split}
        \psi^{\mathrm{E1}}_{a,c}(m,n)
        &=\int_{\BT} \psi_{a,c}(z,m)z^n\ \rd \mu(z)\\
        &=(-q)^{-\frac{\Dot{a}}{\pi}m+\frac{\Dot{a}+\Dot{c}}{\pi}n}(-q)^{\frac{-\Dot{a}\Ddot{c}+\Dot{c}\Ddot{a}}{\pi}}I^{\bigtriangleup}(m+\Ddot{a}+\Ddot{c},-n-\Ddot{a};q).
    \end{split}
\end{equation*}
Similarly, for its conjugate, we have
\begin{equation*}
    \begin{split}
        \overline{\psi}^{\mathrm{E1}}_{a,c}(m,n)
        &=\int_{\BT} \overline{\Psi}_{b,a}(z,m)z^{-n} \ \rd \mu(z)\\
        &=(-q)^{-\frac{\Dot{a}}{\pi}m-\frac{\Dot{b}}{\pi}n}(-q)^{\frac{-\Dot{b}\Ddot{c}+\Dot{c}\Ddot{b}}{\pi}}(-q)^{\Ddot{c}+n}I^{\bigtriangleup}(m+\Ddot{b},-n-\Ddot{b}-\Ddot{c};q)\\
        &=(-q)^{-\frac{\Dot{a}}{\pi}m+\frac{\Dot{a}+\Dot{c}}{\pi}n}(-q)^{\frac{\Dot{a}\Ddot{c}-\Dot{c}\Ddot{a}}{\pi}}I^{\bigtriangleup}(m-\Ddot{a}-\Ddot{c},-n+\Ddot{a};q).
\end{split}
\end{equation*}

For the first symmetry, multiply Equation~\eqref{sym_face_1} by $y^n$
and integrate over $\BT$. This gives
\begin{equation*}
\begin{aligned}
\overline{\psi}^{\mathrm{E1}}_{b,c}(m,-n)
&=
\int_{\BT}\overline{\Psi}_{a,b}(y,m)y^n\,\rd\mu(y)=
\int_{\BT}\Psi_{a,c}(y^{-1},-m)y^{m+n}\,\rd\mu(y)=
\psi^{\mathrm{E1}}_{c,b}(-m,-m-n),
\end{aligned}
\end{equation*}
where the last equality follows from the change of variables
$z=y^{-1}$. Replacing $n$ by $-n$, we obtain the desired equality.

For the second symmetry consider Equation~\eqref{sym_face_2}, integrating both sides to get the edge-type TQFT we obtain
\begin{equation*}
\begin{split}
         \overline{\psi}^{\mathrm{E1}}_{c,a}(m,n)&=\int_{\BT}\overline{\psi}_{c,a}(y,m)y^{-n}\ \rd \mu(y)=\int_{\BT}\overline{\Psi}_{b,c}(y,m)y^{-n}\ \rd \mu(y)\\
         &=\int_{\BT}\bigg(\int_{\BTZ} \Psi_{a,c}(z,s) \langle yz^{-1}, s ; zy^{-1}, m \rangle \rd(z,s)\bigg)y^{-n}\ \rd \mu(y).
\end{split}
\end{equation*}
Exchanging the order of the integrals, we get
\begin{equation*}
\begin{split}
         \overline{\psi}^{\mathrm{E1}}_{c,a}(m,n)&=\int_{\BT} \Psi_{a,c}(z,m-n) z^{-n}\ \rd \mu(z)=(-q)^{-\frac{\dot{c}}{\pi}m-\frac{\dot{b}}{\pi}n-\Ddot{b}\frac{\dot{c}}{\pi}+\Ddot{c}\frac{\dot{b}}{\pi}}I^\bigtriangleup(m-n+\Ddot{b}+\Ddot{c},-\Ddot{c}+n;q)\\
         &=\psi^{\mathrm{E1}}_{c,b}(m-n,-n).
\end{split}
\end{equation*}
\end{proof}

\begin{rmk}
    At the level of the tetrahedral index, for $\ddot{b}=\ddot{c}= 0$, $\dot{b},\dot{c}\rightarrow 0$, the first symmetry is equivalent to
    \begin{equation}
    \label{eq:parity}
        I^\bigtriangleup(m,n;q)=I^\bigtriangleup(-m,n+m;q)
    \end{equation}
    which can be transformed to
    \begin{equation*}
        I_\bigtriangleup(m,n;q^2)=(-q)^{m}I_\bigtriangleup(-m,n+m;q^2).
    \end{equation*}
    This is relation \eqref{eq:IKDparity}. 
    It was already noticed by Dimofte, Gaiotto and Gukov in \cite{DGG13} (Equation~3.9) with the name \textit{parity transformation} and again in \cite{GK18} (Equation~41). 
    On the other hand, for $\ddot{b}=\ddot{c}= 0$, $\dot{b},\dot{c}\rightarrow 0$, and $\ddot{a}=0, \dot{a}\rightarrow \pi$  the second symmetry is equivalent to 
    \begin{equation*}
        I^\bigtriangleup(m-n,n;q)=(-q)^{n}I^\bigtriangleup(m,-n;q).
    \end{equation*}
    Using Equation~\eqref{eq:parity} and sending $n\rightarrow -n$, we get 
    \begin{equation*}
        I^\bigtriangleup(-m-n,m;q)(-q)^{n}=I^\bigtriangleup(m,n;q),
    \end{equation*}
    which is identity \eqref{eq:IKD3inv}, first found in \cite{DGG13} (Equation~3.11). 
\end{rmk}
In the next theorem, we prove the beta pentagon relation for the edge-type TQFT. This Equation~is the counterpart of the pentagon relation for the face-type TQFT and it is needed to ensure that the partition function is invariant under 2--3 Pachner moves. It was first introduced in \cite{KLV12,AK13}. Refer to \cite{K14} for more details.
\begin{thm}
    \label{thm:beta_pent}
    Let $u,v,x,y\in\BZ$. The function $\psi^{\mathrm{E1}}_{a,c}$ satisfies the beta pentagon relation
\begin{equation}
\label{eq:beta_pent}
     \psi^{\mathrm{E1}}_{a_1,c_1}(x,y)\psi^{\mathrm{E1}}_{a_3,c_3}(u,v)=\sum_{z\in\BZ}\psi^{\mathrm{E1}}_{a_4,c_4}(u-y,v-z)\psi^{\mathrm{E1}}_{a_2,c_2}(x+u+z-y-v,z)\psi^{\mathrm{E1}}_{a_0,c_0}(x-v,y-z).
\end{equation}
with
\begin{equation*}    
    a_1=a_0+a_2\qquad a_3=a_2+a_4\qquad c_1=c_0+a_4\qquad c_3=c_4+a_0\qquad c_2=c_1+c_3,
\end{equation*}
which imply the identity $b_0+c_2+b_4=(2\pi,0)$.
\end{thm}

\begin{proof}
We need to prove
\begin{equation*}
\begin{split}
    &\sum_{z\in\BZ}(-q)^{-\frac{\Dot{a}_4}{\pi}(u-y)+\frac{\Dot{a}_4+\Dot{c}_4}{\pi}(v-z)}(-q)^{\frac{-\Dot{a}_4\Ddot{c}_4+\Dot{c}_4\Ddot{a}_4}{\pi}}
    (-q)^{-\frac{\Dot{a}_2}{\pi}(x+u+z-y-v)+\frac{\Dot{a}_2+\Dot{c}_2}{\pi}(z)}(-q)^{\frac{-\Dot{a}_2\Ddot{c}_2+\Dot{c}_2\Ddot{a}_2}{\pi}}\\
    &\hspace{5mm}(-q)^{-\frac{\Dot{a}_0}{\pi}(x-v)+\frac{\Dot{a}_0+\Dot{c}_0}{\pi}(y-z)}(-q)^{\frac{-\Dot{a}_0\Ddot{c}_0+\Dot{c}_0\Ddot{a}_0}{\pi}}\\
    &\hspace{5mm}I^{\bigtriangleup}(u-y+\Ddot{a}_4+\Ddot{c}_4,z-v-\Ddot{a}_4;q)
    I^{\bigtriangleup}(x+u+z-y-v+\Ddot{a}_2+\Ddot{c}_2,-z-\Ddot{a}_2;q)\\
    &\hspace{5mm}I^{\bigtriangleup}(x-v+\Ddot{a}_0+\Ddot{c}_0,z-y-\Ddot{a}_0;q)\\
    &\overset{!}{=}(-q)^{-\frac{\Dot{a}_1}{\pi}x+\frac{\Dot{a}_1+\Dot{c}_1}{\pi}y}(-q)^{\frac{-\Dot{a}_1\Ddot{c}_1+\Dot{c}_1\Ddot{a}_1}{\pi}}
    (-q)^{-\frac{\Dot{a}_3}{\pi}u+\frac{\Dot{a}_3+\Dot{c}_3}{\pi}v}(-q)^{\frac{-\Dot{a}_3\Ddot{c}_3+\Dot{c}_3\Ddot{a}_3}{\pi}}\\
    &\hspace{5mm}I^{\bigtriangleup}(x+\Ddot{a}_1+\Ddot{c}_1,-y-\Ddot{a}_1;q)
    I^{\bigtriangleup}(u+\Ddot{a}_3+\Ddot{c}_3,-v-\Ddot{a}_3;q)
\end{split}
\end{equation*}
Let us shift $z$ by $-\Ddot{a}_2$, we get
\begin{equation*}
\begin{split}
    &\sum_{z\in\BZ}(-q)^{-\frac{\Dot{a}_4}{\pi}(u-y)+\frac{\Dot{a}_4+\Dot{c}_4}{\pi}(v-z+\Ddot{a}_2)}(-q)^{\frac{-\Dot{a}_4\Ddot{c}_4+\Dot{c}_4\Ddot{a}_4}{\pi}}
    (-q)^{-\frac{\Dot{a}_2}{\pi}(x+u+z-y-v-\Ddot{a}_2)+\frac{\Dot{a}_2+\Dot{c}_2}{\pi}(z-\Ddot{a}_2)}(-q)^{\frac{-\Dot{a}_2\Ddot{c}_2+\Dot{c}_2\Ddot{a}_2}{\pi}}\\
    &\hspace{5mm}
    (-q)^{-\frac{\Dot{a}_0}{\pi}(x-v)+\frac{\Dot{a}_0+\Dot{c}_0}{\pi}(y-z+\Ddot{a}_2)}(-q)^{\frac{-\Dot{a}_0\Ddot{c}_0+\Dot{c}_0\Ddot{a}_0}{\pi}}\\
    &\hspace{5mm}I^{\bigtriangleup}(u-y+\Ddot{a}_4+\Ddot{c}_4,z-v-\Ddot{a}_2-\Ddot{a}_4;q)
    I^{\bigtriangleup}(x+u+z-y-v+\Ddot{c}_2,-z;q)\\
    &\hspace{5mm}
    I^{\bigtriangleup}(x-v+\Ddot{a}_0+\Ddot{c}_0,z-y-\Ddot{a}_2-\Ddot{a}_0;q)\\
    &\overset{!}{=}(-q)^{-\frac{\Dot{a}_1}{\pi}x+\frac{\Dot{a}_1+\Dot{c}_1}{\pi}y}(-q)^{\frac{-\Dot{a}_1\Ddot{c}_1+\Dot{c}_1\Ddot{a}_1}{\pi}}
    (-q)^{-\frac{\Dot{a}_3}{\pi}u+\frac{\Dot{a}_3+\Dot{c}_3}{\pi}v}(-q)^{\frac{-\Dot{a}_3\Ddot{c}_3+\Dot{c}_3\Ddot{a}_3}{\pi}}\\
    &\hspace{5mm}
    I^{\bigtriangleup}(x+\Ddot{a}_1+\Ddot{c}_1,-y-\Ddot{a}_1;q)
    I^{\bigtriangleup}(u+\Ddot{a}_3+\Ddot{c}_3,-v-\Ddot{a}_3;q).
\end{split}
\end{equation*}

Let us start proving this identity by grouping all the terms depending on the dotted angles and variables $x,y,z,u,v$ coming from the LHS and the RHS of the expression. Respectively we have (excluding the $\pi$ denominator)
\begin{equation}
    \label{eq:syst}
    \setlength{\arraycolsep}{0pt}
  \renewcommand{\arraystretch}{1.2}
  \left\{\begin{array}{l @{\quad} l r l}
        z   & -\Dot{a}_4-\Dot{c}_4-\Dot{a}_2+\Dot{a}_2+\Dot{c}_2-\Dot{a}_0-\Dot{c}_0=0  &\hspace{2.5mm} \text{as}\hspace{2.5mm} \Dot{b}_4+\Dot{c}_2+\Dot{b}_0=2\quad \text{(excluding $\pi$)} \\
        u   &  -\Dot{a}_4-\Dot{a}_2+\Dot{a}_3=0            & \\
        y   & \Dot{a}_1+\Dot{c}_1=\Dot{a}_4+\Dot{a}_2+\Dot{a}_0+\Dot{c}_0 &\hspace{5mm} \text{as}\hspace{5mm} \Dot{a}_1=\Dot{a}_2+\Dot{a}_0\hspace{2.5mm}\text{and} \hspace{2.5mm} \Dot{c}_1=\Dot{a}_4+\Dot{c}_0\\
        x &\Dot{a}_1=\Dot{a}_2+\Dot{a}_0  &  \\
        v &\Dot{a}_4+\Dot{c}_4+\Dot{a}_2+\Dot{a}_0=\Dot{a}_3+\Dot{c}_3  &  \hspace{5mm} \text{as}\hspace{5mm} \Dot{a}_3=\Dot{a}_4+\Dot{a}_2\hspace{2.5mm}\text{and} \hspace{2.5mm} \Dot{c}_3=\Dot{c}_4+\Dot{a}_0\\
  \end{array}\right.
\end{equation}
For example, the first line denotes $(-q)^{\frac{-\Dot{a}_4-\Dot{c}_4-\Dot{a}_2+\Dot{a}_2+\Dot{c}_2-\Dot{a}_0-\Dot{c}_0}{\pi}z}$. \\
The relations in the system \eqref{eq:syst} mean that these terms disappear. 

Now, let us consider the mixed terms in single and double-dotted angles. We have to prove:
\begin{equation*}
\Dot{a}_4\Ddot{a}_2+\Dot{c}_4\Ddot{a}_2+\Dot{a}_0\Ddot{a}_2+\Dot{c}_0\Ddot{a}_2-\Dot{a}_4\Ddot{c}_4+\Dot{c}_4\Ddot{a}_4-\Dot{a}_2\Ddot{c}_2-\Dot{a}_0\Ddot{c}_0+\Dot{c}_0\Ddot{a}_0\overset{?}{=}-\Dot{a}_1\Ddot{c}_1+\Dot{c}_1\Ddot{a}_1-\Dot{a}_3\Ddot{c}_3+\Dot{c}_3\Ddot{a}_3
\end{equation*}

By applying relations $\Dot{a}_1=\Dot{a}_2+\Dot{a}_0$, $\Dot{a}_3=\Dot{a}_2+\Dot{a}_4$, $\Dot{c}_1=\Dot{c}_0+\Dot{a}_4$, $\Dot{c}_3=\Dot{a}_0+\Dot{c}_4$ on the RHS and cancelling common terms, we obtain
\begin{equation*}
-\Dot{a}_2\Ddot{c}_2\overset{?}{=}-\Dot{a}_2\Ddot{c}_0-\Dot{a}_2\Ddot{a}_4-\Dot{a}_2\Ddot{a}_0-\Dot{a}_2\Ddot{c}_4=\Dot{a}_2\Ddot{b}_0+\Dot{a}_2\Ddot{b}_4
\end{equation*}
the relation is proved as $\Ddot{b}_0+\Ddot{c}_2+\Ddot{b}_4=0$. This means that also all mixed terms disappear, we are left with

\begin{equation*}
\begin{split}
    &\sum_{z\in\BZ}I^{\bigtriangleup}(u-y+\Ddot{a}_4+\Ddot{c}_4,z-v-\Ddot{a}_2-\Ddot{a}_4;q)
    I^{\bigtriangleup}(x+u+z-y-v+\Ddot{c}_2,-z;q)\\
    &\hspace{7mm}I^{\bigtriangleup}(x-v+\Ddot{a}_0+\Ddot{c}_0,z-y-\Ddot{a}_2-\Ddot{a}_0;q)\\
    &\overset{!}{=}
    I^{\bigtriangleup}(x+\Ddot{a}_1+\Ddot{c}_1,-y-\Ddot{a}_1;q)
    I^{\bigtriangleup}(u+\Ddot{a}_3+\Ddot{c}_3,-v-\Ddot{a}_3;q).
\end{split}
\end{equation*}
which is the same as Equation~(44) in \cite{GK18} for $z\rightarrow -z$, $y\rightarrow -y$, $v\rightarrow -v$. Indeed, if we make the following substitutions on the RHS
\begin{equation*}
    \setlength{\arraycolsep}{0pt}
  \renewcommand{\arraystretch}{1.2}
  \left\{\begin{array}{l @{\quad} l r l}
        \Tilde{x}=x+\Ddot{a}_1+\Ddot{c}_1    \\
        \Tilde{u}=u+\Ddot{a}_3+\Ddot{c}_3    \\
        \Tilde{y}=y+\Ddot{a}_1   \\
        \Tilde{v}=v+\Ddot{a}_3   \\
  \end{array}\right.
\end{equation*}
Then on the LHS, we obtain
\begin{equation*}
    \begin{split}
        &\Tilde{u}-\Ddot{a}_3-\Ddot{c}_3-\Tilde{y}+\Ddot{a}_1+\Ddot{a}_4+\Ddot{c}_4\overset{!}{=}  \Tilde{u}-\Tilde{y}\\
       &\Tilde{x}+\Ddot{a}_0+\Ddot{c}_0-\Tilde{v}-\Ddot{a}_1-\Ddot{c}_1+\Ddot{a}_3\overset{!}{=}  \Tilde{x}-\Tilde{v}\\
       &z-\Tilde{v}-\Ddot{a}_2-\Ddot{a}_4+\Ddot{a}_3\overset{!}{=}  z-\Tilde{v}  \\
       &z-\Tilde{y}-\Ddot{a}_2-\Ddot{a}_0+\Ddot{a}_1\overset{!}{=}  z-\Tilde{y}  \\
       &\Tilde{x}+\Tilde{u}+z-\Tilde{v}-\Tilde{y}-\Ddot{c}_1-\Ddot{c}_3+\Ddot{c}_2\overset{!}{=}  \Tilde{x}+\Tilde{u}+z-\Tilde{v}-\Tilde{y}  \\
    \end{split}
\end{equation*}
by using the relations
\begin{equation*}    
    \Ddot{a}_1=\Ddot{a}_0+\Ddot{a}_2\qquad\Ddot{a}_3=\Ddot{a}_2+\Ddot{a}_4\qquad\Ddot{c}_1=\Ddot{c}_0+\Ddot{a}_4\qquad\Ddot{c}_3=\Ddot{a}_0+\Ddot{c}_4\qquad\Ddot{c}_2=\Ddot{c}_1+\Ddot{c}_3.
\end{equation*}
\end{proof}

\subsubsection{The state integral}
Fix an ideal triangulation $X$ of an oriented 3-manifold with $N$ tetrahedra $T_i$, i.e. $X_3=\{T_1,\ldots,T_N\}$.
The invariant is defined as follows:
\begin{itemize}
\item[(a)] 
Assign variables $x_i\in \BZ$ for $i=1,\dots,N-1$ to $N-1$ edges of $X$ (See Remark \ref{rmk:gauge_state}).
\item[(b)] 
Choose a strictly positive pre-angle structure $\theta=(a,b,c)$ 
at each tetrahedron, with $a,b,c\in C$. Here, $a$ is the angle of the $01$ and $23$ 
edges, $b$ is the angle of the $02$ and $13$ edges, and $c$ is 
the angle of the $03$ and $12$ edges. The angles are normalized so that at each tetrahedron, their sum is $\omega$.
\item[(c)]
Let $\epsilon_T$ be the sign of the vertex order of $T$ relative to the orientation of $M$.
The weight of a tetrahedron $T$ is given by
\begin{equation}
    \label{eq:edge1-weights}
        B(T,x,\theta)=\begin{cases}
            \psi^{\mathrm{E1}}_{a,c}(X_{a}-X_{c},X_{b}-X_{c}), & \epsilon_T=+1,\\
            \overline{\psi}^{\mathrm{E1}}_{a,c}(X_{a}-X_{c},X_{b}-X_{c}), & \epsilon_T=-1.\\
        \end{cases} 
\end{equation}
where 
\[
X_a\coloneqq x_{01}+ x_{23}, \quad X_b\coloneqq x_{02} +x_{13}, \quad X_c \coloneqq x_{03}+x_{12},
\]
and $x_{ij}$ is the variable at edge $ij$ of the tetrahedron. 
\item[(d)]
Define
\begin{equation}
\label{eq:ET1-state-integral}
\mathcal{F}^{\mathrm{ET1}}_{X,\theta} = \sum_{x\in\BZ^{N-1}} \prod_{i=1}^N B(T_i,x,\theta)
\end{equation}
\end{itemize}

\begin{rmk}
    \label{rmk:gauge_state}
    The definition of the state integral in \cite{GK18} differs slightly from ours: we are summing over $N-1$ edges instead of $N$. 
    The idea is to remove already the gauge redundancy in the edge variables caused by the redundancy in the edge equations as the state integral depends on the Neumann--Zagier matrices (defined in the next subsection). Note that the sum is independent on which edge is removed, as the sum depends only on the difference of edge variables. We formalize this more precisely in Section~\ref{sec:ft-et} through $\mathcal{Q}_X=\BZ^{X_1}/\BZ\mathbf{1}$.
\end{rmk}

Analogously to \cite{GK18} (and to the face-type TQFT), the state-integral has the following properties.
\begin{itemize}
    \item[(P1)] It is invariant under ordered, angled, 2--3 Pachner moves: this is a direct consequence of Theorem \ref{thm:beta_pent}.
    \item[(P2)] It depends only on the Neumann--Zagier matrices of the gluing equations of the triangulation $X$ and the angle structure $\theta$: this is the content of Proposition \ref{prop:int_nz} below.
    \item[(P3)] When the angles are balanced, it is a function of the peripheral data $\mu, \lambda$: it follows as in \cite{GK18,GK23} assuming $H_2(\overline{M};\BZ/2\BZ)=0$ (see Proposition~\ref{app:prop:ker}).
    \item[(P4)] It is angle gauge-invariant: this follows exactly as in the face-type TQFT and it is always true when the angles are balanced. 
\end{itemize}

\subsubsection{Neumann--Zagier matrices}
\label{sec:neumann-zagier}
Let $\overline{A},\overline{B},\overline{C}$ be the Neumann--Zagier (NZ) matrices. These are $N\times N$ matrices with integer entries 
which count the edges of $T_j$ glued to edge $i$ and carry $z_j$, $z'_j$ and $z''_j$, respectively. Hence they determine the gluing equations of $X$ \cite{Thu80,NZ85,CDW}:
\begin{equation}
\label{eq.NZ}
\prod_{j=1}^N z_j^{\Abar_{i,j}} (z_j')^{\Bbar_{i,j}} 
(z_j'')^{\Cbar_{i,j}} =1, \qquad i=1,\dots,N
\end{equation}
where $z'=1/(1-z)$ and $z''=1-1/z$. One of the variables is redundant as $z z' z'' =-1$. We denote by $E$ and $F$ the matrices $\overline{A}-\overline{B}$ and $\overline{C}-\overline{B}$ with the last row removed. Moreover, consider the extended version of NZ matrices, namely let $\overline{A'},\overline{B'},\overline{C'}$ be the matrices constructed from NZ by replacing the last row with the meridian and half-longitude equations. These are now $N+1\times N$ matrices. Finally define $\mathbb{A}$ and $\mathbb{B}$ by $\mathbb{A}=\overline{A'}-\overline{B'}$ and $\mathbb{B}=\overline{C'}-\overline{B'}$, and denote by $\mathbb{A}_i$ the $i$-th column of a matrix $\mathbb{A}$. The matrices $\mathbb{A}$ and $\mathbb{B}$ can then be written as
\begin{equation*}
    \mathbb{A}=\begin{pmatrix}
        E \\
        G\\
    \end{pmatrix},\qquad \mathbb{B}=\begin{pmatrix}
        F \\
        H\\
    \end{pmatrix},
\end{equation*}
where, essentially, $G$ and $H$ represent the meridian and half-longitude rows of $\mathbb{A}$ and $\mathbb{B}$, once we trace back $E$ and $F$.

\begin{rmk}
    \label{rmk:integer_angles}
    To ensure that the particular solution for the double-dotted
angles below is in $\BZ$ for all
$\ddot{\mu},\ddot{\lambda}\in\BZ$, we need the matrices $G,H$ to have integer
entries. The meridian row is already integral. However, one could worry that the
half-longitude may have half-integer entries.
This can be easily avoided: subtract an integer combination
of the edge rows from the full longitude row such that its
coefficients after eliminating $b$ are even, then divide
by $2$. The existence of this choice is proved in the Appendix \ref{app:neumann}
under the assumptions that $H_2(\overline{M};\BZ/2\BZ)=0$ and
that the full longitude maps to zero in
$H_1(\overline{M};\BZ/2\BZ)$, conditions that are both always satisfied when considering knot complements.
Hence we assume $G,H$ to be integral from now on.
\end{rmk}

\begin{prop}
\label{prop:int_nz}
    For $i=1,\dots, N$, we have 
     \begin{equation}
\label{eq:int_nz}
B(T_i,x,\theta)=
\begin{cases}
\psi^{\mathrm{E1}}_{a_i,c_i}
  \bigl((E-F)_i\cdot x,-F_i\cdot x\bigr),
    & \epsilon_{T_i}=+1,\\[3pt]
\psi^{\mathrm{E1}}_{c_i,a_i}
  \bigl((F-E)_i\cdot x,-E_i\cdot x\bigr),
    & \epsilon_{T_i}=-1.
\end{cases}
\end{equation}
\end{prop}
\begin{proof}
   From Proposition 3.1 in \cite{GK18} it follows that, for positive tetrahedra, we have 
   \begin{equation*}
    B(T_i,x,\theta)= \psi^{\mathrm{E1}}_{a,c}((\overline{A}-\overline{C})_i\cdot x,(\overline{B}-\overline{C})_i\cdot x).
    \end{equation*}
Recall Remark \ref{rmk:gauge_state}. 
Consequently, in our case, the state integral reduces to 
\begin{equation*}
    B(T_i,x,\theta)= \psi^{\mathrm{E1}}_{a,c}((E-F)_i\cdot x,-F_i\cdot x).
\end{equation*}

Similarly, for negative tetrahedra, the first symmetry of Proposition~\ref{prop:edge-type} gives
\[
\overline{\psi}^{\mathrm{E1}}_{a_i,c_i}((\overline{A}-\overline{C})_i\cdot x,(\overline{B}-\overline{C})_i\cdot x)=\psi^{\mathrm{E1}}_{c_i,a_i}((\overline{C}-\overline{A})_i\cdot x,(\overline{B}-\overline{A})_i\cdot x),
\]
which results in   
\begin{equation*}
    B(T_i,x,\theta)= \psi^{\mathrm{E1}}_{c_i,a_i}((F-E)_i\cdot  x,-E_i \cdot x).
\end{equation*} 
    \end{proof}

\begin{rmk}
    \label{rmk:angles_neg}
    The difference between positive and negative tetrahedra lies, essentially, in a different vertex ordering: consider Fig. \ref{fig:tetr}, starting from 0 in the center and from the top spoke, moving counterclockwise we have the ordering $(a,b,c)$ on the left and $(a,c,b)$ on the right, respectively.
    However, we can start the ordering from the left spoke, then we get ordering $(c,b,a)$ for negative tetrahedron. 
    This is the same cycle as before but read from a different starting point.
    Hence, all results proven for positive tetrahedra work also for negative tetrahedra upon exchanging $a\leftrightarrow c$. 
    Finally, note that $a$ carries column $\binom{E_i}{G_i} $ and $c$ carries column $\binom{F_i}{H_i}$, when we swap the angles, we also swap such columns.
    This offers a simpler perspective in how to interpret Proposition~\ref{prop:int_nz}.
\end{rmk}

\begin{prop}\label{prop:et1-convergence}
For every strict angle structure $\theta$, $\mathcal{F}^{\mathrm{ET1}}_{X,\theta}$
converges absolutely.
\end{prop}
\begin{proof}
Recall from Appendix~\ref{app:neumann} that $\operatorname{rank}(E\ F)=N-1$.
Consequently, the map
\[
x\xmapsto{f}\bigl((E-F)^t x,-F^t x\bigr)
\]
is injective: its kernel is
$\ker E^t\cap\ker F^t=\ker(E\ F)^t=\{0\}$.
Due to Proposition~\ref{prop:int_nz} and Remark~\ref{rmk:E1_sum}, we obtain
\[
\begin{split}
\sum_{x\in\BZ^{N-1}}
\left|\prod_{i=1}^{N}B(T_i,x,\theta)\right|&=
\sum_{(m,n)\in f(\BZ^{N-1})}\prod_{i=1}^{N}\left|\psi^{\mathrm{E1}}_{a_i,c_i}(m,n)\right|
\leq \sum_{(m,n)\in\BZ^{N}\times \BZ^N}\prod_{i=1}^{N}\left|\psi^{\mathrm{E1}}_{a_i,c_i}(m,n)\right|\\
{}&\leq 
\prod_{i=1}^{N}\left(\sum_{(m,n)\in\BZ^2}\left|\psi^{\mathrm{E1}}_{a_i,c_i}(m,n)\right|\right)<\infty,
\end{split}
\]
where we used injectivity of $f$ for the first equality.
The proof works identically for negative tetrahedra.
\end{proof}

We conclude this subsection with an example of the notation in the case of the figure-eight knot. We hope this can clarify any possible confusion. 

\begin{example}\label{ex:figure-eight-gluing}
    The gluing equations for the complement of the figure-eight knot in \texttt{SnapPy} \cite{CDW} format with the $(a_+,b_+,c_+,a_-,b_-,c_-)$
ordering of the edges are given by:
\begin{equation*}
\begin{pmatrix}
0 & 2 & 1 & 2 & 0 & 1 \\
2 & 0 & 1 & 0 & 2 & 1 \\
0 & 1 & 0 & 0 & -1 & 0 \\
-1 & -1 & -1 & -1 & 3 & 1
\end{pmatrix} \,.
\end{equation*}
Note that we reversed its longitude, that is we have half-longitude $\lambda=b_--a_-$ and meridian $\mu=b_+-b_-$.
The matrices $\overline{A}, \overline{B},\overline{C}$ are
\begin{equation*}
\overline{A} = \begin{pmatrix}
0& 2 \\
2 & 0 \\
\end{pmatrix}, \qquad
\overline{B} = \begin{pmatrix}
2 & 0 \\
0 & 2 \\
\end{pmatrix}, \qquad
\overline{C} = \begin{pmatrix}
1 & 1 \\
1 & 1 \\
\end{pmatrix} \,.
\end{equation*}
The matrices $E, F$ are
\begin{equation*}
E = \begin{pmatrix}
-2& 2 \\
\end{pmatrix}, \qquad
F = \begin{pmatrix}
-1 & 1 \\
\end{pmatrix}\,.
\end{equation*}
and $\mathbb{A}, \mathbb{B}$ are
\begin{equation*}
\mathbb{A} = \begin{pmatrix}
-2& 2 \\
-1 & 1 \\
0 & -2 \\
\end{pmatrix}, \qquad
\mathbb{B} = \begin{pmatrix}
-1& 1 \\
-1 & 1 \\
0 & -1 \\
\end{pmatrix}\,.
\end{equation*}
Clearly $G,H$ are
\begin{equation*}
G = \begin{pmatrix} 
-1 & 1 \\
0 & -2 \\
\end{pmatrix}, \qquad
H = \begin{pmatrix} 
-1 & 1 \\
0 & -1 \\
\end{pmatrix}\,.
\end{equation*}

\end{example}

\subsubsection{Identification with the 3D-index}
In this subsection, we identify the invariant produced by the state integral of the edge-type TQFT $\BZ\times \BZ$ with the 3D-index of \cite{DGG13}. The setup is similar to \cite{GK18}.

Recall our convention, $a=(\Dot{a},\Ddot{a})$, $\omega=(\pi,0)$. In the following, we will denote by $\mathbf{n}$ (respectively $\underline{n}$ and $\overline{n}$) an $N$-dimensional (respectively $N-1$ and $N+1$-dimensional) vector with all coordinates $n$. Consider a vector $\epsilon=(\epsilon_1,\dots,\epsilon_N)\in C^N$ such that 
\begin{equation}
\label{eq:angles_nzmat}
    \overline{A}a+\overline{B}b+\overline{C}c=\textbf{2}\omega+\epsilon.
\end{equation} 
This equation contains $N$ equations for the dotted angles and $N$ equations for the double-dotted ones. Note also that $\epsilon_1+\dots+\epsilon_N=0$. Denoting by $\nu_\mu,\nu_\lambda$ (and primed), the vectors on the meridian and half-longitude, we also have the equations
\begin{equation*}
    \begin{split}
        \nu_\mu\cdot a+\nu'_\mu\cdot b+\nu''_\mu\cdot c&=\mu\\
        \nu_\lambda\cdot a+\nu'_\lambda\cdot b+\nu''_\lambda\cdot c&=\lambda
    \end{split}
\end{equation*}
where $\mu=(\dot{\mu},\ddot{\mu})$ and $\lambda=(\dot{\lambda},\ddot{\lambda})$ are the sum of the angles along the meridian and half-longitude curves. 

Introducing the matrices $\overline{A'},\overline{B'}$, the $N-1$ dimensional vector $\underline{\epsilon}$ (after removing the redundant edge equation) and eliminating $b$ in Equation~\eqref{eq:angles_nzmat} by $b=\omega-a-c$, we obtain for the dotted angles
\begin{equation}
    \label{eq:dot_angles}
        \mathbb{A}\dot{a}+\mathbb{B}\dot{c}=(\underline{0},\dot{\mu},\dot{\lambda})^t+(\underline{\dot{\epsilon}},0,0)^t+\dot{\nu},
    \end{equation}
where $\dot{\nu}=(\underline{2}\pi,0,0)^t-\pi\overline{B'}\textbf{1}\in \BC^{N+1}$, $^t$ denotes the transpose and for double-dotted variables
\begin{equation}
    \label{eq:double_dot_angles}
        \mathbb{A}\ddot{a}+\mathbb{B}\ddot{c}=(\underline{0},\ddot{\mu},\ddot{\lambda})^t+(\underline{\ddot{\epsilon}},0,0)^t.
    \end{equation}
These equations can be packed as
    \begin{equation}
    \label{eq:final_angles}
        \mathbb{A}a+\mathbb{B}c=(\underline{0},\mu,\lambda)^t+(\underline{\epsilon},0,0)^t+\nu,
    \end{equation}
where $\nu=(((\underline{2}\pi,0,0)^t-\pi\overline{B'}\textbf{1}),\overline{0}^t)$. 
Suppose now that $\epsilon=0$. 
To guarantee that the half-longitude row is integral in the matrices, we proceed as in Proposition~\ref{app:prop:long_row} and define
\[
\widetilde{p}_{\mathfrak{l}/2}
\coloneqq\frac12\bigl(p_{\mathfrak{l}}-s^t(E\ F)\bigr),
\]
where $p_{\mathfrak{l}}$ is the full longitude row after eliminating $b$.
From Equation~\eqref{eq:dot_angles}, the last dotted row becomes
\[
\widetilde{p}_{\mathfrak{l}/2}\begin{pmatrix}\dot{a}\\ \dot{c}\end{pmatrix}=\dot{\lambda}+\dot{\nu}_{N+1}
-\frac12\sum_{j=1}^{N-1}s_j\dot{\nu}_j.
\]
Minding this, for simplicity, we keep the same notation for $\mathbb{A},\mathbb{B}$ and $\nu$. 
The balanced system is 
\begin{equation}
    \label{eq:final_angles_balanced}
        \mathbb{A}a+\mathbb{B}c=\nu',
\end{equation}
where $\nu'=\nu+((\underline{0},\dot{\mu},\dot{\lambda})^t,(\underline{0},\ddot{\mu},\ddot{\lambda})^t)$. 
For convenience, we rewrite $\nu$ as $\nu=\pi \tilde{\nu}$. Notice finally that we will identify $\nu=\dot{\nu}$ in the following as $\ddot{\nu}=0$.

\begin{lemma}
\label{lem:angles}
Assume $H_2(\overline{M},\BZ/2\BZ)=0$ and the image of the longitude $\mathfrak{l}$ in $H_1(\overline{M};\BZ/2\BZ)$ is zero.
Consider the Equation
\begin{equation}
 \label{angle_equation}
        \mathbb{A}\Ddot{a}+\mathbb{B}\Ddot{c}=\begin{pmatrix}
            \underline{0}\\
            \ddot{\mu}\\
            \ddot{\lambda}\\
        \end{pmatrix},
\end{equation}
    where $\mathbb{A},\mathbb{B}$ are $N+1\times N$ matrices and $\underline{0}$ is a $N-1$-dimensional vector. 
    For $\ddot{\mu},\ddot{\lambda}\in\BZ$, the general integral solution is
    \begin{equation}
    \label{angle_solution}
        \Ddot{a}=\Sigma H^t\begin{pmatrix}
             \ddot{\lambda}\\ 
            -\ddot{\mu}
        \end{pmatrix}+\Sigma F^t t\qquad \Ddot{c}=-\Sigma G^t\begin{pmatrix}
             \ddot{\lambda}\\
            -\ddot{\mu}
        \end{pmatrix}-\Sigma E^t t,\qquad t\in\BZ^{N-1}.
    \end{equation}
\end{lemma}

\begin{proof}
    In \cite{NZ85}, Neumann and Zagier proved that the matrix
    \begin{equation*}
        U=\begin{pmatrix}
            \widetilde{G}&\widetilde{H}\\ 
            E& F\\
        \end{pmatrix}
    \end{equation*}
    satisfies the equation
    \begin{equation*}
        U J_{2N} U^t=2 \left(
\begin{array}{cc}
J_{2h} & 0 \\
0 & 0
\end{array}
\right)
\left.
\begin{array}{l}
\} \, h \\
\} \, N +k - h
\end{array}
\right.
    \end{equation*}
    with 
\begin{equation*}
    J_{2n}=\begin{pmatrix}
        0& I_n\\
        -I_n & 0\\
    \end{pmatrix},
\end{equation*}
for every natural number $n$. For negative tetrahedra, we reverse the cyclic order of the edges and thus the sign of Neumann's skew form~\eqref{eq:neu_form} changes. Following \cite{GGZ15}, we introduce
\begin{equation*}
    \Sigma=\operatorname{diag}(\epsilon_{T_1},\dots,\epsilon_{T_N}),\qquad
    J_{\Sigma}=\begin{pmatrix}
        0& \Sigma\\
        -\Sigma & 0\\
    \end{pmatrix}.
\end{equation*}
Translating the matrices into our conventions\footnote{We have $h=1$, $k=0$. The factor of 2 in front of the matrix disappears because we consider the half-longitude. For the minus sign, Neumann and Zagier ordered the peripheral rows as longitude and meridian, we reversed this order.}, we have that
\begin{equation*}
        U'=\begin{pmatrix}
            E& F\\
            G& H\\
        \end{pmatrix}
    \end{equation*}
    satisfies the equation
    \begin{equation}
        \label{eq:Neumann-Zagier}
        U' J_{\Sigma} U'^t=\begin{pmatrix}
            0&0\\
            0&-J_{2}
        \end{pmatrix}.
    \end{equation}
    In particular, this means that
    \begin{equation}
    \label{final_eq_NZ}
        \begin{pmatrix}
            -F\Sigma E^t+E\Sigma F^t & -F\Sigma G^t+E\Sigma H^t \\
            -H\Sigma E^t+G\Sigma F^t & -H\Sigma G^t+G\Sigma H^t
        \end{pmatrix}=\begin{pmatrix}
            0&0\\
            0&-J_{2}
        \end{pmatrix}.
    \end{equation}
    Set 
    \[
    v=\begin{pmatrix}
             \ddot{\lambda}\\ 
            -\ddot{\mu}
        \end{pmatrix},\qquad \ddot{a}_0=\Sigma H^tv,\qquad \ddot{c}_0=-\Sigma G^tv.\]
    Then $(\ddot{a}_0,\ddot{c}_0)$ is a particular solution to Equation~\eqref{angle_equation} due to the equations coming from the second block column of Equation~\eqref{final_eq_NZ}.
    Moreover, $\ddot{a}_0,\ddot{c}_0\in \BZ$ by choosing $G,H$ to be integral (see Proposition \ref{app:prop:long_row}) and $\ddot{\mu},\ddot{\lambda}\in\BZ$.
    Let $(\ddot{a},\ddot{c})$ be any other general integral solution. Then
    \[
    U'\begin{pmatrix}
            \ddot{a}-\ddot{a}_0\\
            \ddot{c}-\ddot{c}_0
        \end{pmatrix}=0.
    \]
    By Proposition \ref{app:prop:ker}, 
    \[
    \ker_\BZ U'=\begin{pmatrix}
            \Sigma F^t\\
            -\Sigma E^t
        \end{pmatrix}\BZ^{N-1}
    \]
    and there exists a unique $t\in \BZ^{N-1}$ such that $\ddot{a}-\ddot{a}_0=\Sigma F^tt$ and $\ddot{c}-\ddot{c}_0=-\Sigma E^tt$
\end{proof}

\begin{thm}
\label{thm:3d}
Assume $H_2(\overline{M},\BZ/2\BZ)=0$ and the image of the longitude $\mathfrak{l}$ in $H_1(\overline{M};\BZ/2\BZ)$ is zero.
Fix an ideal triangulation $X$ for an oriented 3-manifold $\overline{M}$ with one torus boundary component and $N$ tetrahedra $T_i$ and strict positive balanced angle structure $\theta$.
    The topological invariant produced by the state integral is 
    \begin{equation}
       \mathcal{F}^{\mathrm{ET1}}_{X,\theta}(\mu,\lambda;q)=(-q)^{\frac{\Omega(\mu,\lambda)}{\pi}}I_{3D}(\ddot{\mu},\ddot{\lambda};q^2)\\
    \end{equation}
    where $I_{3D}(\ddot{\mu},\ddot{\lambda};q^2)$ is the Dimofte--Gaiotto--Gukov 3D-index \cite{DGG13} as a function of the peripheral data (meridian $\mu$ and half-longitude $\lambda$) and $\Omega(\mu,\lambda)$ is the canonical symplectic pairing of the peripheral data. 
\end{thm}

\begin{proof}
    Consider the products of weights of tetrahedra and express each weight in terms of NZ matrices due to Equation~\eqref{eq:int_nz}
    We obtain
\begin{align*}
\sum_{x\in\BZ^{N-1}}\prod_{i=1}^N B(T_i,x,\theta)
={}&\sum_{x\in\BZ^{N-1}}
\prod_{\epsilon_{T_i}=+1}
\psi^{\mathrm{E1}}_{a_i,c_i}\bigl((E_i-F_i)\cdot x,-F_i\cdot x\bigr)\\
{}&\qquad\times \prod_{\epsilon_{T_i}=-1}
\psi^{\mathrm{E1}}_{c_i,a_i}\bigl((F_i-E_i)\cdot x,-E_i\cdot x\bigr).
\end{align*}
Focus on the positive tetrahedra, we have   
    \begin{equation}
        \begin{split}
         \psi^{\mathrm{E1}}_{a_i,c_i}((E-F)_i\cdot x,-(F)_i\cdot x)&=(-q)^{-\frac{\Dot{a}_i}{\pi}((E-F)_i \cdot x)+\frac{\Dot{a}_i+\Dot{c}_i}{\pi}(-(F)_i \cdot x)}(-q)^{\frac{-\Dot{a}_i\Ddot{c}_i+\Dot{c}_i\Ddot{a}_i}{\pi}}\\
            &\quad\times I^{\bigtriangleup}((E-F)_i\cdot x+\Ddot{a}_i+\Ddot{c}_i,(F)_i \cdot x-\Ddot{a}_i;q)\\
            &= (-q)^{-\frac{\Dot{a}_i}{\pi}((E-F)_i\cdot x)+\frac{\Dot{a}_i+\Dot{c}_i}{\pi}(-(F)_ix)}(-q)^{\frac{-\Dot{a}_i\Ddot{c}_i+\Dot{c}_i\Ddot{a}_i}{\pi}}\\
            &\quad\times I^{\bigtriangleup}(-(F)_i\cdot x+\Ddot{a}_i,-(E-F)_i \cdot x-\Ddot{a}_i-\Ddot{c}_i;q)(-q)^{(E)_i \cdot x+\Ddot{c}_i}\\
            &= (-q)^{-\frac{\Dot{a}_i}{\pi}((E-F)_i\cdot x)+\frac{\Dot{a}_i+\Dot{c}_i}{\pi}(-(F)_i\cdot x)}(-q)^{\frac{-\Dot{a}_i\Ddot{c}_i+\Dot{c}_i\Ddot{a}_i}{\pi}}\\
            &\quad\times I^{\bigtriangleup}((F)_i\cdot x-\Ddot{a}_i,-(E)_ix-\Ddot{c}_i;q)(-q)^{(E)_i\cdot x+\Ddot{c}_i}\\
            &= (-q)^{-\frac{\Dot{a}_i}{\pi}((E-F)_i\cdot x)+\frac{\Dot{a}_i+\Dot{c}_i}{\pi}(-(F)_i\cdot x)}(-q)^{\frac{-\Dot{a}_i\Ddot{c}_i+\Dot{c}_i\Ddot{a}_i}{\pi}}\\
        &\quad\times I_{\bigtriangleup}((F)_i\cdot x-\Ddot{a}_i,-(E)_i \cdot x-\Ddot{c}_i;q^2)\\
            &=(-q)^{-\frac{\Dot{a}_i}{\pi}(E)_i\cdot x-\frac{\Dot{c}_i}{\pi}(F)_i \cdot x}(-q)^{\frac{-\Dot{a}_i\Ddot{c}_i+\Dot{c}_i\Ddot{a}_i}{\pi}}\\
            &\quad\times I_{\bigtriangleup}((F)_i\cdot x-\Ddot{a}_i,-(E)_i\cdot x-\Ddot{c}_i;q^2)\\
        \end{split}
    \end{equation}
    where the third equality comes from Equation~\eqref{eq:IKD2inv} and the fourth equality from Equation~\eqref{eq:parity}.

By Remark~\ref{rmk:angles_neg}, we can immediately compute the contribution of the negative tetrahedra by exchanging $a\leftrightarrow c$, $G\leftrightarrow H$, $E\leftrightarrow F$ obtaining
\begin{equation*}
\label{eq:et1-mixed-weights}
\begin{split}
\sum_{x\in\BZ^{N-1}}\prod_{i=1}^N B(T_i,x,\theta)=&\sum_{x\in\BZ^{N-1}}
\prod_{\epsilon_{T_i}=+1}
\biggl[(-q)^{\frac{-\dot{a}_i(E_i\cdot x)-\dot{c}_i(F_i\cdot x)
                        -\dot{a}_i\ddot{c}_i+\dot{c}_i\ddot{a}_i}{\pi}}
 I_{\bigtriangleup}\bigl(F_i\cdot x-\ddot{a}_i,-E_i\cdot x-\ddot{c}_i;q^2\bigr)\biggr]\\
&\quad\times\prod_{\epsilon_{T_i}=-1}\!
\biggl[(-q)^{\frac{-\dot{a}_i(E_i\cdot x)-\dot{c}_i(F_i\cdot x)
                       -\dot{c}_i\ddot{a}_i+\dot{a}_i\ddot{c}_i}{\pi}}
 I_{\bigtriangleup}\bigl(E_i\cdot x-\ddot{c}_i,-F_i\cdot x-\ddot{a}_i;q^2\bigr)\biggr].
\end{split}
\end{equation*}
By Lemma~\ref{lem:angles}, there exists $t\in \BZ^{N-1}$ such that
\[
\begin{array}{lll}
\epsilon_{T}=+1:
 &\ddot{a}=\ddot{a}_0+F^tt,
 &\ddot{c}=\ddot{c}_0-E^tt,\\[2pt]
\epsilon_{T }=-1:
 &\ddot{c}=\ddot{c}_0+E^tt,
 &\ddot{a}=\ddot{a}_0-F^tt,
\end{array}
\]
where the particular solution is
\begin{equation*}
\begin{array}{lll}
\epsilon_{T}=+1:
 &\Ddot{a}_0=H^tv,
 &\Ddot{c}_0=-G^tv,\\[2pt]
\epsilon_{T}=-1:
 &\Ddot{c}_0=+G^tv,
 &\Ddot{a}_0=-H^tv,
\end{array}
\end{equation*}
with $v=(\ddot{\lambda},-\ddot{\mu})^t$.
By shifting variables $y=x-t$, we can reabsorb the extra gauge degree of freedom expressed by $t$. Hence the sum is unchanged when we replace the general solution $(\ddot{a},\ddot{c})$ with the particular one $(\ddot{a}_0,\ddot{c}_0)$ everywhere.
To avoid notational cluttering, relabelling $y$ as $x$ we continue to denote this particular solution by $(\ddot{a},\ddot{c})$.

Then we can repack the variables of the tetrahedral weight.
With $k'=(-x,\ddot{\lambda},-\ddot{\mu})^t$, we obtain
\begin{equation*}
\begin{alignedat}{2}
\epsilon_{T_i}=+1:\quad &
 F_i\cdot x-\ddot{a}_i=F_i\cdot x-H_i\cdot v
     &&=-\mathbb B_i\cdot k',\\
&-E_i\cdot x-\ddot{c}_i=-E_i\cdot x+G_i\cdot v
     &&=\mathbb A_i\cdot k',\\[2pt]
\epsilon_{T_i}=-1:\quad &
 E_i\cdot x-\ddot{c}_i=E_i\cdot x-G_i\cdot v
     &&=-\mathbb A_i\cdot k',\\
&-F_i\cdot x-\ddot{a}_i=-F_i\cdot x+H_i\cdot v
     &&=\mathbb B_i\cdot k'.
\end{alignedat}
\end{equation*}
Similarly, for the angle-only part of the exponent, excluding the
$\pi$ denominator, we have
\begin{equation*}
\begin{aligned}
\epsilon_{T_i}=+1:\quad -\dot{a}_i\ddot{c}_i+\dot{c}_i\ddot{a}_i
   &=\dot{a}_i(G_i\cdot v)+\dot{c}_i(H_i\cdot v),\\
\epsilon_{T_i}=-1:\quad -\dot{c}_i\ddot{a}_i+\dot{a}_i\ddot{c}_i
   &=\dot{c}_i(H_i\cdot v)+\dot{a}_i(G_i\cdot v).
\end{aligned}
\end{equation*}
The numerator of the exponent of $(-q)$ can then be repacked as
\begin{equation*}
\begin{split}
 \sum_{i=1}^N[-\dot{a}_i(E_i\cdot x)-\dot{c}_i(F_i\cdot x)]&+\sum_{\epsilon_{T_i}=+1}(-\dot{a}_i\ddot{c}_i+\dot{c}_i\ddot{a}_i)+\sum_{\epsilon_{T_i}=-1}(-\dot{c}_i\ddot{a}_i+\dot{a}_i\ddot{c}_i)\\
 &=\sum_{i=1}^N(\dot{a}_i\mathbb A_i+\dot{c}_i\mathbb B_i)\cdot k'=\nu^t k'+\dot{\mu}\ddot{\lambda}-\dot{\lambda}\ddot{\mu},
\end{split}
\end{equation*}
where the last equality follows by pairing the dotted component of Equation~\eqref{eq:final_angles_balanced} with $k'$.

Finally, we obtain
\begin{equation}
\label{eq:et1-mixed-sum}
\begin{split}
\mathcal F^{\mathrm{ET1}}_{X,\theta}(\mu,\lambda;q)&=\sum_{x\in\BZ^{N-1}}(-q)^{\frac{\nu^t k'+\dot{\mu}\ddot{\lambda}-\dot{\lambda}\ddot{\mu}}{\pi}}
 \prod_{\epsilon_{T_i}=+1} I_{\bigtriangleup}(-\mathbb B_i\cdot k',\mathbb A_i\cdot k';q^2)\prod_{\epsilon_{T_i}=-1}
 I_{\bigtriangleup}(-\mathbb A_i\cdot k',\mathbb B_i\cdot k';q^2)\\
&=(-q)^{\frac{\Omega(\mu,\lambda)}{\pi}}
 \sum_{x\in\BZ^{N-1}}(-q)^{\tilde\nu^t k''}
 \prod_{i=1}^N I_{\bigtriangleup}(-\mathbb B_i\cdot k'',\mathbb A_i\cdot k'';q^2)\\
&=(-q)^{\frac{\Omega(\mu,\lambda)}{\pi}}
 I_{3D}(\ddot{\mu},\ddot{\lambda};q^2),
\end{split}
\end{equation}
with $k''=(x,\ddot{\lambda},-\ddot{\mu})^t$, $\Omega(\mu,\lambda)=\dot{\mu}\ddot{\lambda}-\dot{\lambda}\ddot{\mu}$, $\tilde\nu=\nu/\pi$ and $I_{3D}(\ddot{\mu},\ddot{\lambda};q^2)$ is the 3D-index \cite{DGG13, GHRS15, G16} (we are here following the peripheral conventions in \cite[Remark~8.4]{GHHR16}).
Note that in the second equality of \eqref{eq:et1-mixed-sum}, we replaced $x$ by $-x$ and in the third equality, for the negative tetrahedra, we used Equation~\eqref{eq:IKD2inv}, which implies
\begin{align*}
 (-q)^e I_{\bigtriangleup}(m,e;q^2)
 &=I^{\bigtriangleup}(m,e;q)
 =(-q)^{m+e}I^{\bigtriangleup}(-e,-m;q)\\
 &=(-q)^e I_{\bigtriangleup}(-e,-m;q^2).
\end{align*}
\end{proof}

\begin{rmk}
\label{rmk:Omega}
    The discrepancy between the edge-type invariant and the DGG 3D-index is completely determined by $\Omega(\mu,\lambda)=\dot{\mu}\ddot{\lambda}-\dot{\lambda}\ddot{\mu}$, which is a symplectic pairing between the continuous and discrete components of the peripheral holonomies.
This factor is not accidental, but it comes from the two peripheral rows of the extended Neumann--Zagier equations.
It is invariant under orientation-preserving changes of the meridian--longitude basis and under angle gauge transformations, since these preserve the peripheral holonomies. 

Introducing $e_\mu=(-q)^{\dot{\mu}/\pi}, e_\lambda=(-q)^{\dot{\lambda}/\pi}$, notice that one can write the term $(-q)^{\Omega(\mu,\lambda)/\pi}$ as the boundary character $(-q)^{\Omega(\mu,\lambda)/\pi} = e_\mu^{\ddot{\lambda}}e_\lambda^{-\ddot{\mu}}$, similar to the term in \cite{GK18}.
\end{rmk}

\begin{thm}
\label{thm:et1_tqft}
   Assume $H_2(\overline{M};\BZ/2\BZ)=0$ and that the image of the longitude $\mathfrak{l}$ in $H_1(\overline{M};\BZ/2\BZ)$ is zero. Let $S_M$ be the set of ideal triangulations of $M$ admitting a strict balanced angle structure. Then for any $X\in S_M$ and any strict balanced angle structure $\theta$ on $X$ with meridian and half-longitude holonomies $\mu,\lambda$, the state integral $\mathcal{F}^{\mathrm{ET1}}_{X,\theta}$ depends only on $(\mu,\lambda)$, $q$, and the connected component of $X$ in $S_M$ under angled 2--3 Pachner moves (in particular, it is independent of the vertex ordering of $X$).
\end{thm}
\begin{proof}
    By Theorem~\ref{thm:3d}, for any $X\in S_M$ and any strict balanced angle structure $\theta$ on $X$ with peripheral holonomies $(\mu,\lambda)$, we have
    \begin{equation}
       \mathcal{F}^{\mathrm{ET1}}_{X,\theta}=(-q)^{\frac{\Omega(\mu,\lambda)}{\pi}}I_{3D}(\ddot{\mu},\ddot{\lambda};q^2).
    \end{equation}
    The DGG 3D-index $I_{3D}(\ddot{\mu},\ddot{\lambda};q^2)$ depends only on the unordered triangulation $X$ and the integer peripheral data $(\ddot{\mu},\ddot{\lambda})$, and is invariant under angled 2--3 Pachner moves \cite{GHRS15,G16} (see also (P1)--(P4) above). Since the peripheral factor $(-q)^{\frac{\Omega(\mu,\lambda)}{\pi}}$ depends only on $(\mu,\lambda)$ (see Remark~\ref{rmk:Omega}), it follows that $\mathcal{F}^{\mathrm{ET1}}_{X,\theta}$ is independent of the vertex ordering of $X$, of the choice of strict balanced angle structure $\theta$ inducing $(\mu,\lambda)$, and of angled 2--3 Pachner moves.
\end{proof}

\subsection{Edge-type TQFT $\BT\times \BT$}
\label{sub:edge-type-2}
We compute the $\BZ-$Weil transform of the angled qdil $\psi_{a,c}$ and its conjugate obtaining a function $\psi^{\mathrm{E2}}_{a,c}: \BT\times \BT\rightarrow \BC$
\begin{align*}
        \psi^{\mathrm{E2}}_{a,c}(z,\xi)&=\psi^{\mathrm{E2}}_{a,c}((z,m),(\xi,n)) \coloneqq \xi^m \sum_s \psi_{a,c}(z,s+m)\langle 1,s; \xi, n\rangle= \sum_{s\in\BZ} \psi_{a,c}(z,s)\xi^s,\\
        \overline{\psi}^{\mathrm{E2}}_{a,c}(z,\xi)&= \overline{\psi}^{\mathrm{E2}}_{a,c}((z,m),(\xi,n)) \coloneqq \xi^{-m} \sum_s  \overline{\psi}_{a,c}(z,s+m)\langle 1,s; \xi^{-1}, n\rangle= \sum_{s\in\BZ}  \overline{\psi}_{a,c}(z,s)\xi^{-s}.
\end{align*}

\begin{rmk}
    \label{rmk:psi_conj_et2}
    The conjugate of the angled qdil $\overline{\psi}_{a,c}$ is related to the angled qdil $\psi_{a,c}$ by $\overline{\psi}^{\mathrm{E2}}_{a,c}(z,\xi)=\psi^{\mathrm{E2}}_{c,a}(z^{-1},\xi z^{-1})$.
\end{rmk}

\begin{lemma}
    \label{lmm:psi_E2_gk}
We have
    \begin{equation*}
       \begin{split}
            \psi^{\mathrm{E2}}_{a,c}(z,\xi)&= \sum_{s\in\BZ} \psi_{a,c}(z,s)\xi^s=\psi^{0}(z(-q)^{-\frac{\Dot{a} +\Dot{c}}{\pi}}, \xi (-q)^{-\frac{\Dot{a}}{\pi}})\xi^{-\Ddot{a}-\Ddot{c}}z^{\Ddot{a}}=\psi^{0}_{\dot{a},\dot{c}}(z,\xi)\xi^{-\Ddot{a}-\Ddot{c}}z^{\Ddot{a}},
       \end{split}
    \end{equation*}
    where $\psi^{0}_{\dot{a},\dot{c}}(z, \xi)$ is the Garoufalidis--Kashaev tetrahedral weight \cite{GK18}.
\end{lemma}
\begin{proof}
We use the expansion of the Woronowicz qdil in tetrahedral index Equation~\eqref{eq.psiID} obtaining
     \begin{equation*}
       \begin{split}
            \psi^{\mathrm{E2}}_{a,c}(z,\xi)&= \sum_{s\in\BZ} \psi_{a,c}(z,s)\xi^s\\
        &=\sum_{s\in\BZ}\sum_{e\in\BZ}(-q)^{-\frac{\dot{a}}{\pi}s}\IKD(s+\ddot{a}+\ddot{c},e;q)z^{e+\ddot{a}}\xi^s(-q)^{-\frac{\dot{a}}{\pi}(\ddot{a}+\ddot{c})}(-q)^{-\frac{\dot{a}+\dot{c}}{\pi}e}.
       \end{split}
    \end{equation*}
    Shifting $s\rightarrow s-\ddot{a}-\ddot{c}$, and using Equation~37 in \cite{GK18}, we obtain
    \begin{equation*}
        \psi^{0}_{a,c}(z,\xi)=\psi^{0}(z(-q)^{-\frac{\Dot{a} +\Dot{c}}{\pi}}, \xi (-q)^{-\frac{\Dot{a}}{\pi}})=\sum_{e,s\in\BZ}\IKD(s,e;q)z^e\xi^s (-q)^{-\frac{\Dot{a} +\Dot{c}}{\pi}e}(-q)^{-\frac{\Dot{a}}{\pi}s},
    \end{equation*}
which means
    \begin{equation*}
         \psi^{\mathrm{E2}}_{a,c}(z,\xi)=\psi^{0}(z(-q)^{-\frac{\Dot{a} +\Dot{c}}{\pi}}, \xi (-q)^{-\frac{\Dot{a}}{\pi}})\xi^{-\Ddot{a}-\Ddot{c}}z^{\Ddot{a}}.
    \end{equation*}
\end{proof}
\begin{prop}
\label{prop:fourier_t}
    The two edge theories are related to each other by a Fourier-type transformation
    \begin{equation}
        \psi^{\mathrm{E2}}_{a,c}(z,\xi)=\sum_{m\in\BZ}\sum_{n\in\BZ}\psi^{\mathrm{E1}}_{a,c}(m,n)\xi^m z^{-n}
    \end{equation}
\end{prop}
\begin{proof}
The proof is similar to the previous one, namely shift $m\rightarrow m-\ddot{a}-\ddot{c}$ and $n\rightarrow n-\ddot{a}$ and use Equation~37 in \cite{GK18}. The result follows.  
\end{proof}

\begin{prop}\label{prop:et2-convergence}
For every strict angle structure $\theta$, $\mathcal{F}^{\mathrm{ET2}}_{X,\theta}$
converges absolutely.
\end{prop}
\begin{proof}
By Proposition~\ref{prop:fourier_t} and Remark~\ref{rmk:E1_sum}, we have
\[
\left|\psi^{\mathrm{E2}}_{a,c}(z,\xi)\right|
\leq
\sum_{(m,n)\in\BZ^2}
\left|\psi^{\mathrm{E1}}_{a,c}(m,n)\right|
<\infty.
\]
It follows that
\[
\begin{split}
    \int_{\BT^{N-1}}
\left|\prod_{i=1}^{N}B(T_i,x,\theta)\right|\,\rd\mu(x)
&\leq
\int_{\BT^{N-1}}
\prod_{i=1}^{N}\sum_{(m_i,n_i)\in\BZ^2}
\left|\psi^{\mathrm{E1}}_{a_i,c_i}(m_i,n_i)\right|\,\rd\mu(x)\\
{}&=\prod_{i=1}^{N}\sum_{(m_i,n_i)\in\BZ^2}\left|\psi^{\mathrm{E1}}_{a_i,c_i}(m_i,n_i)\right|
<\infty.
\end{split}
\]
\end{proof}

\subsubsection{Identification with meromorphic 3D-index}
\begin{thm}
\label{thm:mer_3d}
Fix an ideal triangulation $X$ for an oriented 3-manifold $\overline{M}$ with one torus boundary component and $N$ tetrahedra $T_i$, with variables $x\in\BT^{N-1}$ at each edge and strict positive balanced angle structure $\theta$. 
Let $e_{\mu} = (-q)^{\dot{\mu}/\pi}$, $e_{\lambda} = (-q)^{\dot{\lambda}/\pi}$.
    The topological invariant produced by the state integral is 
    \begin{equation*}
       \mathcal{F}^{\mathrm{ET2}}_{\overline{M}}(\mu,\lambda;q)=\mathcal{F}^{\text{mer}}_{\overline{M}}(e_{\mu}, e_{\lambda};q)\\
    \end{equation*}
    where $\mathcal{F}^{\text{mer}}_{\overline{M}}(e_{\mu}, e_{\lambda};q)$ is Garoufalidis--Kashaev meromorphic 3D-index \cite{GK18} as a function of the peripheral data (meridian $\mu$ and half-longitude $\lambda$).
\end{thm}
\begin{proof}
   Consider an ideal triangulation $X$ for a compact oriented 3-manifold $\overline{M}$ with $N$ positive tetrahedra $T_i$.
Recall the definition for the tetrahedral weight in \cite{GK18}
\begin{equation}
\label{eq.tetra_weight_gk}
B^{\text{GK}}(T_i,x,\dot{\theta})= \psi^{0}_{\dot{a}_i,\dot{c}_i}(x^{(E-F)_i},x^{-(F)_i}).
\end{equation}

We construct the state integral in the $\BT\times \BT$ edge-type TQFT as explained at the beginning of Subsection \ref{sub:edge-type-1}.
The state integral is defined by
\begin{equation}
\label{eq:ET1-state-integral2}
\mathcal{F}^{\mathrm{ET2}}_{X,\theta} = \int_{\BT^{N-1}} \prod_{i=1}^N B(T_i, x,\theta) \rd \mu(x),
\end{equation}
where the weight of a tetrahedron $T_i$ is given by
\begin{equation*}
        \begin{split}
            B(T_i,x,\theta)&= \psi^{\mathrm{E2}}_{a,c}(X_{a}X^{-1}_{c},X_{b}X^{-1}_{c}),
        \end{split}
    \end{equation*}
with 
$$
X_a := x_{01}x_{23}, \quad X_b:=x_{02}x_{13}, \quad X_c:=x_{03}x_{12},
$$
and $x_{ij}$ is the variable at edge $ij$ of the tetrahedron.
Proceeding similarly to the Proposition \ref{prop:int_nz}, using Lemma \ref{lmm:psi_E2_gk} and Equation~\eqref{eq.tetra_weight_gk}, the tetrahedral weight can be expressed in terms of the Neumann--Zagier matrices as
\begin{equation*}
            \prod_{i=1}^N B(T_i,x,\theta)=\bigg(\prod_{i=1}^N B^{\text{GK}}(T_i,x,\dot{\theta})\bigg)x^{E\Ddot{a}+F\ddot{c}}
\end{equation*}
By using that the double-dotted angles have to satisfy Equation~\eqref{eq:final_angles_balanced} for the first $N-1$ rows, i.e. $E\Ddot{a}+F\Ddot{c}=0$,
the global factor cancels.
The invariant reduces to the meromorphic 3D-index \cite{GK18}. 

It remains to show that the argument is independent of the signs of the
tetrahedra. For a negatively oriented tetrahedron $T_i$, the local
$\mathrm{ET2}$ weight is
$\overline{\psi}^{\mathrm{E2}}_{a_i,c_i}(z_i,\xi_i)$. By Remark \ref{rmk:psi_conj_et2}, we have  
\begin{equation}
\label{eq:E2-orientation-reversal}
\overline{\psi}^{\mathrm{E2}}_{a_i,c_i}(z_i,\xi_i)
=
\psi^{\mathrm{E2}}_{c_i,a_i}
\left(z_i^{-1},\xi_i z_i^{-1}\right).
\end{equation}
Further note that an orientation-reversing relabelling of $T_i$ exchanges the angle labels
$a_i$ and $c_i$ and, correspondingly, the matrices $E_i$ and
$F_i$ (see Remark~\ref{rmk:angles_neg}). Thus, setting
\begin{equation*}
a_i'=c_i,
\qquad
c_i'=a_i,
\qquad
E_i'=F_i,
\qquad
F_i'=E_i,
\end{equation*}
Equation~\eqref{eq:E2-orientation-reversal} becomes
\begin{equation*}
\overline{\psi}^{\mathrm{E2}}_{a_i,c_i}(z_i,\xi_i)
=
\psi^{\mathrm{E2}}_{a_i',c_i'}
\left(x^{E_i'-F_i'},x^{-F_i'}\right).
\end{equation*}
Moreover,
\begin{equation*}
E_i'\ddot{a}_i'+F_i'\ddot{c}_i'
=
F_i\ddot{c}_i+E_i\ddot{a}_i
=
E_i\ddot{a}_i+F_i\ddot{c}_i,
\end{equation*}
so the balanced cancellation
$E\ddot{a}+F\ddot{c}=0$ is preserved. The peripheral holonomy is also
unchanged, since this is only a relabelling of the local edge data.

Finally, invariance on connected components of $S_M$ under angled 2--3 Pachner moves follows directly from \cite{GK18}.

\end{proof}

\section{Face-type invariant in terms of the 3D-index}
\label{sec:ft-et}
In this section, we identify the FT partition function as a sum of ET1 partition functions indexed by $H^1(M;\BZ)$.
This identification is not new: Andersen and Kashaev in \cite[Theorem 3]{AK13} have a similar statement for the LCA group $\mathbb{R}$.
The main idea is to lift locally face variables to edge variables with Fourier transforms for each tetrahedron.
Then discrepancies between local lifts on paired faces define the cohomology class, which indexes each summand. 

Recall the FT partition function from Definition \ref{def:part_func}. 
Each global face $f\in X_2$ carries a pair of variables $(z_f, s_f)\in\mathsf{A}=\BTZ$. 
For an ordered tetrahedron of sign $\epsilon=\epsilon_T$, $T=[0123]$, write $(z_i,s_i)=(z_{\partial_i T}, s_{\partial_i T})$, for $i=0,1,2,3$. 
Define $D^\epsilon_{a,c}\coloneqq D_{T,\theta}$ as in Equation~\eqref{eq:FT_weights}, $f^+_{a,c}\coloneqq \psi^{\mathrm{E1}}_{a,c}$ and $f^-_{a,c}\coloneqq \overline{\psi}^{\mathrm{E1}}_{a,c}$.
Note $f^-_{a,c}\coloneqq \psi^{\mathrm{E1}}_{ \overline{a},\overline{c}}$ by Equation~\eqref{eq:ET1_weights}.
The partition function for $T$ is
\begin{equation*}
    \mathcal{F}^{\mathrm{FT}}_{T,\theta}(z,s)=\delta_{\BTZ}(z_0z_2/z_1;s_0-s_1+s_2)
   z_0^{\epsilon(s_3-s_2)}(z_3/z_2)^{\epsilon s_0}D^\epsilon_{a,c}(z_3/z_2,s_3-s_2)
\end{equation*}
contracting delta functions whenever possible, we can write the FT partition function as 
\begin{equation*}
\begin{split}
        \mathcal{F}^{\mathrm{FT}}_{X,\theta}=\sum_{s\in\BZ^{X_2}}\int_{\BT^{X_2}}
   \prod_{T\in X_3} \mathcal{F}^{\mathrm{FT}}_{T,\theta}(z|_T,s|_T)\,
   \prod_{f\in X_2}\rd\mu(z_f),
\end{split}
\end{equation*}
with $z|_T=(z_{\partial_0 T}, \dots, z_{\partial_3 T})$ (same for $s|_T$). 
If two tetrahedra have a face $f$ in common, then $(z_f,s_f)$ must appear in both factors.

\begin{lemma}
\label{lemma:localfourier}
For every $s,p\in\BZ^4$ and a tetrahedron $T$, the Fourier transform of $\mathcal{F}^{\mathrm{FT}}_{T,\theta}$ is
\begin{equation}
\label{eq:deltas_fourier}
 \widehat{\mathcal{F}}^{\mathrm{FT}}_{T,\theta}(p,s)
 =\delta_{\BZ}(s_0-s_1+s_2)
\delta_{\BZ}(p_0+p_1-\epsilon(s_3-s_2))\delta_{\BZ}(p_1+p_2+p_3)\,
f^{\epsilon}_{c,b}(s_3-s_2,s_0-\epsilon p_3).
\end{equation}
\end{lemma}
\begin{proof}
    Direct computation using
    \begin{equation*}
        \widehat{\mathcal{F}}^{\mathrm{FT}}_{T,\theta}(p,s)\coloneqq\int_{\BT^4}\mathcal{F}^{\mathrm{FT}}_{T,\theta}(z,s)\prod_{i=0}^3z_i^{-p_i}\rd\mu(z_i).
    \end{equation*} 
\end{proof}

To apply the local Fourier calculation to the full partition
function, expand each tetrahedral factor as
\[
    \mathcal{F}^{\mathrm{FT}}_{T,\theta}(z,s)
    =
    \sum_{p\in\BZ^4}
    \widehat{\mathcal{F}}^{\mathrm{FT}}_{T,\theta}(p,s)
    \prod_{i=0}^3 z_i^{p_i}.
\]

Note that when considering the gluing of a tetrahedron $T$ with another $T'$ on a face $f=\partial_iT=\partial_jT'\in X_2$, we have $s_i=s'_j$, while $p_i=-p'_j$ due to
\[
\int_\BT z_f^{p_i+p'_j}\rd\mu(z_f)=\delta_{\BZ}(p_i+p'_j)
\] 
To avoid this sign mismatch, introduce $t\in\BZ^{4}$ such that $p_{i}=\epsilon_T(-1)^{i+1}t_i$.
Since the face pairing preserves the vertex order and the two tetrahedra induce opposite orientations on $f$, we have $\epsilon_T(-1)^i=-\epsilon_{T'}(-1)^j$. As a consequence,
\[
p_i+p'_j=\epsilon_T(-1)^{i+1}(t_i-t'_j),
\]
which means $t_i=t'_j$ for every paired face.
As $s_0-\epsilon p_3=s_0-t_3$, to reformulate the arguments of the delta functions above, we can now introduce the tetrahedral lattice
\begin{equation*}
    \mathcal{L}_T=\left\{(s,t)\in \BZ^4\times \BZ^4\ \middle|\   s_0-s_1+s_2=0,\quad t_1-t_2+t_3=0,\quad t_1-t_0-s_3+s_2=0\right\}
\end{equation*}
and the global lattice
\begin{equation*}
    \mathcal{L}_X=\left\{(s,t)\in\BZ^{X_2}\times\BZ^{X_2}\ \middle|\ (s,t)|_T\in\mathcal{L}_T\ \text{for every }T\in X_3\right\}.
\end{equation*}
These allow us to define the following homomorphism for a tetrahedron
\[
W_T:\mathcal{L}_T\to\BZ^2,\quad 
(s,t)\mapsto
\bigl(s_0+s_2-s_3-t_3,\ s_2-s_3\bigr),
\]
and globally for the triangulation $X$
\[
W:\mathcal{L}_X\to\prod_{T\in X_3}\BZ^2,\quad (s,t)\mapsto
\bigl(W_T(s|_T,t|_T)\bigr)_{T\in X_3}.
\]

\begin{rmk}
The maps $W_T$ record the two arguments of $\psi^{\mathrm{E1}}_{c,b}$ in Equation~\eqref{eq:deltas_fourier}. Indeed, the symmetries of
$\psi^{\mathrm{E1}}$ give
\[
    \psi^{\mathrm{E1}}_{c,b}(s_3-s_2,s_0-t_3)
    =
    \psi^{\mathrm{E1}}_{a,c}
    (s_0+s_2-s_3-t_3,s_2-s_3)
    =
    \psi^{\mathrm{E1}}_{a,c}(W_T(s,t)).
\]
By Equation~\eqref{eq:ET1_weights} and \eqref{eq:edge-type}, we get the same identity for $\overline{\psi}^{\mathrm{E1}}$ by reversing the integer components of all three angles. 
Then, we have 
\[
    f^{\epsilon_T}_{c_T,b_T}(s_3-s_2,s_0-t_3)
    =
    f^{\epsilon_T}_{a_T,c_T}
    (s_0+s_2-s_3-t_3,s_2-s_3)
    =
    f^{\epsilon_T}_{a_T,c_T}(W_T(s,t)).
\]
After inserting the local Fourier expansions and integrating
the shared circle variables, the three deltas
require $(s,t)|_T\in\mathcal{L}_T$ for every tetrahedron.
Consequently, the FT partition function takes the form
\begin{equation*}
\mathcal{F}^{\mathrm{FT}}_{X,\theta}=
\sum_{s\in\BZ^{X_2}}
\sum_{\substack{t\in\BZ^{X_2}\\(s,t)\in\mathcal{L}_X}}
\prod_{T\in X_3}
f^{\epsilon_T}_{a_T,c_T}
    \bigl(W_T(s|_T,t|_T)\bigr)=
\sum_{\ell\in\mathcal{L}_X}
\prod_{T\in X_3}
f^{\epsilon_T}_{a_T,c_T}
    \bigl(W_T(\ell|_T)\bigr).
\end{equation*}
\end{rmk}

In order to relate $\mathcal{L}_T$ and $\mathcal{L}_X$ to the edge variables of the $\BZ\times \BZ$ ET TQFT in Section \ref{sub:edge-type-1} (see Equation~\eqref{eq:ET1-state-integral}), let $Y=T$ for a tetrahedron or $Y=X$ for the full triangulation.
Introduce $\mathcal{Q}_Y=\BZ^{Y_1}/\BZ\mathbf{1}$, where we are taking the quotient by one common integer translation on each edge,  
and the homomorphism
$\iota_Y: \mathcal{Q}_Y\to \mathcal{L}_Y$ such that on ordered faces $[ijk]$, we have
\begin{equation*}
    \iota_Y([x])_{ijk}=(s_{ijk},t_{ijk})\coloneqq (x_{jk}-x_{ik},x_{ik}-x_{ij}).
\end{equation*}
One can check that $\iota_Y$ is well-defined and $(\iota_X([x]))|_T=\iota_T([x|_T])$ by construction.

\begin{prop}
    \label{prop:iota}
    The homomorphism $\iota_X$ is injective while $\iota_T$ is an isomorphism.
\end{prop}

\begin{proof}
    Let us start with $T$. 
    For surjectivity, let $(s,t)\in\mathcal{L}_T$ and set $x_{01}=0$. 
    From the definition of $\iota_T$, we have $8$ edge differences coming from the 4 faces, we use these to construct a valid preimage.
    From faces $[012]$ and $[013]$, we get 
    \[
    x_{02}=t_3,\quad x_{12}=t_3+s_3,\quad x_{03}=t_2,\quad x_{13}=t_2+s_2.
    \]
    From $[023]$, we obtain $x_{23}=t_2+s_1$. 
    Hence the edges are fixed. 
    By construction, their face differences reproduce the five labels $t_3,s_3,t_2,s_2,s_1$.
    We must check that they also reproduce $t_1,s_0,t_0$.
    Since $(s,t)\in\mathcal{L}_T$, we have 
    \[
    \begin{split}
        x_{03}-x_{02}
        &=t_2-t_3=t_1,\\
        x_{23}-x_{13}
        &=s_1-s_2=s_0,\\
        x_{13}-x_{12}
        &=s_2+t_1-s_3=t_0.
    \end{split}
    \]
    Hence $\iota_T([x])=(s,t)$.

    For injectivity, suppose $\iota_T([x])=0$.
    On each face $[ijk]$, this means $x_{jk}=x_{ik}=x_{ij}$.
    Since the faces of $T$ share edges, all six edge labels equal
    one integer. Hence $x$ is constant and $[x]=0\in \mathcal{Q}_T$. 
    This proves that $\iota_T$ is an isomorphism.

    Finally, suppose $\iota_X([x])=0$.
    We can restrict the face differences to any tetrahedron $T$ and obtain $\iota_T([x|_T])=0$.
    By local injectivity (just proved), $x$ is constant on the edges of $T$. Assume $x=a_T$.
    If $T$ and $T'$ share a face, the corresponding edges have
    the same global labels, so $a_T=a_{T'}$. 
    Connectedness through the face pairings implies that these
    constants must agree on all tetrahedra.
    Thus $x$ is a constant on global edge of $X$, and
    $[x]=0\in \mathcal{Q}_X$ . Therefore $\iota_X$ is injective.
\end{proof}

\begin{rmk}
    Recall $X_a=x_{01}+x_{23}$, $X_b=x_{02}+x_{13}$ and $X_c=x_{03}+x_{12}$. 
    By a quick calculation, we have
    \[
W_T(\iota_T([x_T]))=(X_a-X_c,X_b-X_c),
\]
and hence
\[
f^{\epsilon_T}_{a_T,c_T}
\bigl(W_T(\iota_T([x_T]))\bigr)
=B(T,x_T,\theta),
\]
see the identification in Equation~\eqref{eq:edge1-weights}.
\end{rmk}

Recall $\overline{M}$ is the compact manifold obtained by truncating ideal vertices, construct its dual spine $P$ by placing a vertex $v_T$ for each tetrahedron $T$, an edge $f^*$ for each paired face $f$ and a dual 2-cell $D_e$ for each global edge $e$.
The spine $P$ is a deformation retract of $\overline{M}$, so
\[
H^i(P;\BZ)\cong H^i(\overline{M};\BZ)\cong H^i(M;\BZ).
\]
See \cite[Section~6]{BB05} for the dual-spine construction.
    
    Choose an orientation $f^*:v_{T_-}\to v_{T_+}$ for each dual edge. We can form the chain complex
    \begin{equation*}
        C_2(P)\xlongrightarrow{\partial_2}C_1(P)\xlongrightarrow{\partial_1}C_0(P).
    \end{equation*}
    The boundary of a dual edge $f^*$ is $\partial_1(f^*)=v_{T_+}-v_{T_-}$.
    Choose an orientation for each dual disk $D_e$ and let $f_1^*,\ldots,f_r^*$ be boundary edges (counted with repetitions), then $\partial_2(D_e)=\sum_{i=1}^r\epsilon_i f^*_i$, where $\epsilon_i=1$ if the orientation of $f^*_i$ agrees with the orientation of $\partial D_e$ and $\epsilon_i=-1$ otherwise.
    Clearly $\partial_1\partial_2=0$, because the vertices telescope.

    Now, we can construct cochains $C^i(P)=\hom(C_i(P),\BZ)$ and assign $a_T\in\BZ$ for each tetrahedron $T$, $c_f\in\BZ$ to each oriented face as dual edge and $b_e\in\BZ$ to each disk.
    We have the following cochain complex:
    \begin{equation*}
  \underbrace{\BZ^{X_3}}_{C^0(P;\BZ)}
   \xlongrightarrow{\delta^0}
  \underbrace{\BZ^{X_2}}_{C^1(P;\BZ)}
   \xlongrightarrow{\delta^1}
  \underbrace{\BZ^{X_1}}_{C^2(P;\BZ)} .
\end{equation*}
    The coboundary maps are defined by $\delta^0(a)(f^*)=a_{T_+}-a_{T_-}$ and $\delta^1(c)(D_e)=\sum_{i=1}^r\epsilon_i c_{f_i}$.
    Clearly $\delta^1\delta^0=0$.

\begin{lemma}
\label{lmm:seq}
The sequence
\begin{equation*}
    0\rightarrow \mathcal{Q}_X\xrightarrow[]{\iota_X} \mathcal{L}_X\xrightarrow[]{\kappa}H^1(M;\BZ)\rightarrow 0
\end{equation*}
is split exact.
\end{lemma}

\begin{proof}
    Let us start by defining $\kappa$. 
    Let $\ell=(s,t)\in\mathcal{L}_X$. By Proposition \ref{prop:iota},
for each tetrahedron $T$ there is a unique local edge class
\[
    [x_T]=\iota_T^{-1}(\ell|_T).
\]
Choose a representative $x_T$ of each class, i.e. choose six integer edge labels realizing $\ell|_T$.
We make a choice separately for each tetrahedron, so we get a global edge assignment when these local edges agree when identified by a common face.
We turn now to measure the possible discrepancy. 

Consider an oriented dual edge $f^*:v_{T_1}\to v_{T_2}$,
and let $\eta_1\subset T_1$ and $\eta_2\subset T_2$ be local edges
identified by the pairing of the face $f$.
Since both local lifts reproduce the same pair $(s_f,t_f)$,
the discrepancy is independent on which edge pair one chooses, thus we can define
\[
    c_x(f^*)=x_{T_2,\eta_2}-x_{T_1,\eta_1}.
\]
This quantity measures how much two local lifts disagree across the face $f$.
Note that $c_x$ is independent of the chosen edge, it changes sign when
$f^*$ is reversed and it defines a $1$-cochain on $P$.

For a global edge $e$, follow the boundary of its dual disk $D_e$ and 
let $(T_1,\eta_1),\ldots,(T_r,\eta_r)$ be the successive
tetrahedra and local edge occurrences of $e$, with cyclic indices.
The total discrepancy around $e$ is
\begin{equation*}
        (\delta^1c_x)(D_e)=\sum_{j=1}^r \epsilon_j c_x(f_j^*)=\sum_{j=1}^r
      \bigl(x_{T_{j+1},\eta_{j+1}}-x_{T_j,\eta_j}\bigr)
    =0.
\end{equation*}
Hence $c_x$ is a cocycle. 
Next, we can check what happens when we change local lifts. 
Let $x_{T,\eta}$ and $\tilde{x}_{T,\eta}$ be two families of local lifts for some $\ell$.
Then $\tilde{x}_{T,\eta}=x_{T,\eta}+a_T$, where $a_T\in \BZ$ common to all six edges of $T$.
The corresponding discrepancy changes as
\[
    c_{\tilde{x}}(f^*)=c_x(f^*)+(a_{T_2}-a_{T_1})
    =c_x(f^*)+(\delta^0a)(f^*).
\]
Hence the cohomology class $[c_x]$ is independent of the chosen
representatives. Using the identification
$H^1(P;\BZ)\cong H^1(M;\BZ)$, define the homomorphism\footnote{If $x_T$ and $x'_T$ are local lifts of $\ell$ and $\ell'$,
then $x_T+x'_T$ are local lifts of $\ell+\ell'$ and their discrepancy is the cocycle $c_x+c_{x'}$.}
\[
    \kappa:\mathcal{L}_X\to H^1(M;\BZ),\quad
    \ell\mapsto[c_x].
\]

Finally, suppose $\kappa(\ell)=0$, let $\ell=(s,t)\in\ker\kappa$ and choose local edges representative $x_T$ as above.
Since $[c_x]=0$, there exists $\left(a_T\right)_T\in C^0(P;\BZ)$ such that $c_x=\delta^0a$.
We must construct a global edge assignment $\tilde{x}$
such that $\iota_X([\tilde{x}])=\ell$.
Choose local representatives $x_T$ such that $ \iota_T([x_T])=\ell|_T$, their discrepancy upon gluing is $c_x$.
We can remove such discrepancy by defining the following shifted local edges
\[
\tilde{x}_{T,\eta}=x_{T,\eta}-a_T,
\]
indeed, across an oriented dual edge $f^*:v_{T_-}\to v_{T_+}$, we have
\[
\tilde x_{T_2,\eta_2}-\tilde x_{T_1,\eta_1}=x_{T_2,\eta_2}-x_{T_1,\eta_1}
  -(a_{T_+}-a_{T_-})=c_x(f^*)-(\delta^0a)(f^*)=0.
\]
This means that these shifted local edges are the restriction on each $T$ of a global edge assignment $\tilde{x}$.
To construct $\tilde{x}$, for each $T$, we subtracted $a_T$ from all six labels of $x$, but this operation preserves the face differences in $T$, so
we obtain the desired result $\iota_X([\widetilde x])=\ell$.
Conversely, if $\ell=\iota_X([x])$, the local edges agree under gluing, that is choosing $x_T=x|_T$ gives zero discrepancy across every paired face. 
Hence $\kappa(\ell)=0$. The sequence is exact.

The homomorphism $\kappa$ is surjective. To prove it, choose a cocycle $c$ representing any
class in $H^1(P;\BZ)$ for each global edge $e$. We want to construct local edges $x_{T,\eta}$ with discrepancies $c$.
Proceed as follows: for each $e$, construct the local edges recursively with the rule
\[
x_{T_{j+1},\eta_{j+1}}
=x_{T_j,\eta_j}+\epsilon_jc(f_j^*),
\]
with $x_{T_1,\eta_1}=0$.
To make this consistent, we must return to 0 after one turn, which is equivalent to require $\sum_j\epsilon_jc(f_j^*)=(\delta^1c)(D_e)=0$, trivially true as $c$ is a cocycle.
By repeating this construction for every global edge, we get local
edge assignments $x_T$ such that $x_{T_2,\eta_2}-x_{T_1,\eta_1}=c(f^*)$,
for every corresponding edge pair across every paired face.
Thus, across $f$, all three
edge labels change by the same integer $c(f^*)$. This common
shift cancels in the differences defining $s_f$ and $t_f$,
so $\iota_{T_1}([x_{T_1}])$ and
$\iota_{T_2}([x_{T_2}])$ assign the same pair to $f$.
Hence we can define a single pair $(s_f,t_f)$ on each global face, i.e. we assign $\ell=\bigl((s_f,t_f)\bigr)_{f\in X_2}$. 
By construction $\ell$ satisfies $\ell|_T=\iota_T([x_T])\in\mathcal{L}_T$ for all $T$ and hence $\ell\in \mathcal{L}_X$.
Finally, using the constructed $x_T$ as local lifts of $\ell$, their discrepancy cocycle is $c$. 
Therefore $\kappa(\ell)=[c]$, for all classes $[c]$, which proves the desired result.

Finally,  by the universal coefficient theorem, $H^1(M;\BZ)$ is a finitely generated free abelian
group. Then, choose a basis
$h_1,\ldots,h_r$ and, by surjectivity of $\kappa$, choose
$\ell_1,\ldots,\ell_r\in\mathcal{L}_X$ such that
$\kappa(\ell_i)=h_i$. Define
\[
    \sigma:H^1(M;\BZ)\to\mathcal{L}_X,\quad
    \sigma\left(\sum_i n_i h_i\right)=\sum_i n_i\ell_i.
\]
Then $\sigma$ is a homomorphism and
$\kappa\circ\sigma=\operatorname{id}$, the
sequence splits.
\end{proof}

Let us define the splitting in the previous Lemma more explicitly. 
For every $\ell\in\mathcal{L}_X$, set $h=\kappa(\ell)$, every face assignment has a unique splitting
\begin{equation}\label{eq:face-splitting}
    \ell=\iota_X([x])+\sigma(h),
    \qquad
    ([x],h)\in\mathcal{Q}_X\times H^1(M;\BZ).
\end{equation}
We can exploit this global splitting of face labels to get a local splitting of local labels in the following way.
For each $h\in H^1(M;\BZ)$ and each tetrahedron $T$, by surjectivity of $\iota_T$ there exists
local edges $\tau_T^h$ such that 
\[
    \iota_T([\tau_T^h])=\sigma(h)|_T,
\]
with $\tau_T^0=0$.
By linearity and compatibility with restriction,
\begin{equation*}
    \ell|_T=\iota_T([x|_T])+\iota_T([\tau_T^h])=\iota_T([x|_T+\tau_T^h]).
\end{equation*}
Thus $x|_T+\tau_T^h$ is a local edge lift of $\ell|_T$.

\begin{rmk}
    \label{rmk:FT_rewrite}
The local splitting is instrumental to rewrite the FT partition function.
We have
\begin{equation}\label{eq:face-fourier-sum}
\begin{split}
\mathcal{F}^{\mathrm{FT}}_{X,\theta}
={}&
\sum_{\ell\in\mathcal{L}_X}
\prod_{\epsilon_T=+1}
\psi^{\mathrm{E1}}_{a_T,c_T}
    \bigl(W_T(\ell|_T)\bigr)
    \prod_{\epsilon_T=-1}
\overline{\psi}^{\mathrm{E1}}_{a_T,c_T}
    \bigl(W_T(\ell|_T)\bigr)\\
 ={}&
\sum_{h\in H^1(M;\BZ)}
\sum_{[x]\in\mathcal{Q}_X}
\prod_{\epsilon_T=+1}
\psi^{\mathrm{E1}}_{a_T,c_T}
    \bigl(W_T(\iota_T([x|_T+\tau_T^h]))\bigr)
\prod_{\epsilon_T=-1}
\overline{\psi}^{\mathrm{E1}}_{a_T,c_T}
    \bigl(W_T(\iota_T([x|_T+\tau_T^h]))\bigr)\\
    ={}&\sum_{h\in H^1(M;\BZ)}
\sum_{[x]\in\mathcal{Q}_X}\prod_{T\in X_3}
B(T,x|_T+\tau_T^h,\theta).
\end{split}
\end{equation}
The regrouping in the formula is justified by Lemma \ref{lmm:convergence} below.
\end{rmk}

By using any local lift $\tau_T^h$, we can define
\[
\begin{split}
U_T^h
 &\coloneqq\tau_{T,01}^h+\tau_{T,23}^h
   -\tau_{T,03}^h-\tau_{T,12}^h=s_0+s_2-s_3-t_3,\\
V_T^h
 &\coloneqq\tau_{T,02}^h+\tau_{T,13}^h
   -\tau_{T,03}^h-\tau_{T,12}^h=s_2-s_3,
\end{split}
\]
such that $W_T(\sigma(h)\mid_T)=(U^h_T,V^h_T)$ and they are integers independent of the representative $\tau_T^h$ chosen.

\begin{prop}
    \label{prop:angle-shift}
For $h\in H^1(M;\BZ)$, define $\theta_h$ by the local angles
\[
    a_T^h=a_T+(0,\epsilon_TV_T^h),\qquad
    b_T^h=b_T-(0,\epsilon_TU_T^h),\qquad
    c_T^h=c_T+(0,\epsilon_T(U_T^h-V_T^h)).
\]
Then $\theta_h$ is a strict balanced angle structure, and
\[
    B(T,x|_T+\tau_T^h,\theta)
    =B(T,x|_T,\theta_h).
\]
\end{prop}
\begin{proof}
    For each $h\in H^1(M;\BZ)$, a quick calculation shows that 
\[
\psi^{\mathrm{E1}}_{a_T,c_T}(m+U_T^h,n+V_T^h)
=
\psi^{\mathrm{E1}}_{a+(0,V_T^h),c+(0,U_T^h-V_T^h)}(m,n).
\]
For a negative tetrahedron, use again Proposition~\ref{prop:edge-type}:
\[
\begin{split}
\overline{\psi}^{\mathrm{E1}}_{a,c}(m+U_T^h,n+V_T^h)
&= \psi^{\mathrm{E1}}_{c,a}(-m-U_T^h,n-m+V_T^h-U_T^h)= \psi^{\mathrm{E1}}_{c+(0,V_T^h-U_T^h),a-(0,V_T^h)}(-m,n-m) \\
&= \overline{\psi}^{\mathrm{E1}}_{a-(0,V_T^h),c+(0,V_T^h-U_T^h)}(m,n).
\end{split}
\]
Hence the tetrahedral weights agree.

As there is no shift in the real component, strict positivity is preserved. 
Regarding balancing, by construction the three integer angle shifts sum to zero, so the sum of the angles in each tetrahedron is preserved.
It remains to check that the total angle around each global edge is preserved.

Fix a global edge $e$ and recall the bipyramid construction of
Lemma~\ref{lem:gauge}. Let $(T_1,\eta_1),\dots,(T_n,\eta_n)$ the local edge occurrences in cyclic order around $e$.
Let
$f_{i+1}$ be the face shared by the consecutive occurrences
$T_i,T_{i+1}$ around $e$. For a local occurrence $e=[01]$,
the integer-angle shift is
\[
\ddot{a}_i^h-\ddot{a}_i
=\epsilon_{T_i}V_{T_i}^h
=\epsilon_{T_i}
 \bigl(s^h(T_i,[013])-s^h(T_i,[012])\bigr),
\]
For example, suppose that $T_i$ is positive, $T_{i+1}$ is
negative, and the shared face is $[012]$ on both sides, with
$e=[01]$. The contribution from this face is
$-s^h(T_i,f_{i+1})$ in $T_i$ and $+s^h(T_{i+1},f_{i+1})$
in $T_{i+1}$. Since $\iota_T([\tau_T^h])=\sigma(h)|_T$
and $\sigma(h)\in\mathcal L_X$, the two face labels agree.
Hence these contributions cancel.

The same cancellation holds in every local position of $e$ and for every configuration of positive and negative tetrahedra.
To see this explicitly, write $s_r^h=s^h(T,\partial_rT)$ and
$t_r^h=t^h(T,\partial_rT)$. Substituting the definitions of the
face labels gives
\[
\begin{aligned}
\ddot{a}_T^h-\ddot{a}_T&=\epsilon_T V_T^h
 =\epsilon_T[\underbrace{s_2^h-s_3^h}_{[01]}]
  =\epsilon_T[\underbrace{t_0^h-t_1^h}_{[23]}],\\
\ddot{b}_T^h-\ddot{b}_T&=-\epsilon_TU_T^h
 =\epsilon_T[\underbrace{-s_1^h+(s_3^h+t_3^h)}_{[02]}]
  =\epsilon_T[\underbrace{-(s_0^h+t_0^h)+t_2^h}_{[13]}],\\
\ddot{c}_T^h-\ddot{c}_T&=\epsilon_T\left( U_T^h-V_T^h\right)
 =\epsilon_T[\underbrace{(s_1^h+t_1^h)-(s_2^h+t_2^h)}_{[03]}]
  =\epsilon_T[\underbrace{s_0^h-t_3^h}_{[12]}],
\end{aligned}
\]
under the brace we specify the edge shared by the two faces, that is the edge where the shift is computed.

For the ordered face $f=\partial_rT=[ijk]$, with $i<j<k$,
the contributions of $f$ to the integer-angle shifts at its
three edges are
\[
\epsilon_T(-1)^r
\left(
  s_r^h,\,
  -(s_r^h+t_r^h),\,
  t_r^h
\right),
\]
where the factors come from the edges $[ij]$, $[ik]$ and $[jk]$, respectively.
The factor $\epsilon_T(-1)^r$ is the sign of the ordered face
$f$ in the oriented boundary of $T$. 
Now suppose that $f=\partial_rT$ is paired with
$f'=\partial_{r'}T'$. 
The pairing preserves the vertex order,
so the shared edge occupies the same position in $f$ and $f'$.
Moreover, the face labels agree on the two sides. 
Hence the same expression in $s_f^h,t_f^h$ occurs twice, with factors
$\epsilon_T(-1)^r$ and $\epsilon_{T'}(-1)^{r'}$. 
Since $T$ and $T'$ induce opposite orientations on the shared
face, while the pairing preserves its vertex order, we have
\[
\epsilon_T(-1)^r=-\epsilon_{T'}(-1)^{r'}.
\]
Thus $r$ and $r'$ have opposite parity when the tetrahedra have
the same sign, and the same parity when the tetrahedra have
opposite signs. In either case the two face contributions cancel.

Writing $e_i$ for the local occurrence of $e$ in $T_i$, the
contributions on $f_{i+1}$ therefore cancel between $T_i$ and
$T_{i+1}$, including the last and first occurrences. Hence
\[
\sum_{i=1}^n
\bigl(\ddot\theta_h(T_i,\eta_i)-\ddot\theta(T_i,\eta_i)\bigr)=0.
\]
Thus the $h$ shift does not change the total angle around $e$.
Since $e$ was arbitrary, all the total angles around global edges are
preserved and $\theta_h$ is a strict balanced angle structure.
\end{proof}

In the previous proposition, we computed how the angles change in a single tetrahedron due to $h$, summing these changes along a peripheral curve allows to understand what happens to the meridian and half-longitude.

\begin{corollary}
    \label{cor:peripheral_shift}
    Let $i:\partial\overline{M} \hookrightarrow\overline{M}$, $h\in H^1(\overline{M};\BZ)$ and $\theta_h$ the angle structure in Proposition~\ref{prop:angle-shift}. For every oriented closed peripheral normal curve $\gamma$, we have
    \begin{equation*}
        \operatorname{hol}_{\theta_h}(\gamma)-\operatorname{hol}_{\theta}(\gamma)=(0,-\langle h,i_*[\gamma]\rangle).
    \end{equation*}
    In particular, for the meridian $\mathfrak{m}$ and longitude $\mathfrak{l}$ with $\mu=\operatorname{hol}_\theta(\mathfrak{m})$ and $2\lambda=\operatorname{hol}_\theta(\mathfrak{l})$, we have
    \begin{equation*}
        \mu_h=(\dot{\mu},\ddot{\mu}-\langle h,i_*[\mathfrak{m}]\rangle),\qquad 2\lambda_h=(2\dot{\lambda},2\ddot{\lambda}-\langle h,i_*[\mathfrak{l}]\rangle).
    \end{equation*}
    If, in addition, $i_*[\mathfrak{l}]=0$ in $H_1(\overline{M};\BZ/2\BZ)$ then $\langle h,i_*[\mathfrak{l}]\rangle$ is even and  $\lambda_h=(\dot{\lambda},\ddot{\lambda}-\tfrac12\langle h,i_*[\mathfrak{l}]\rangle)\in C.$
\end{corollary}

\begin{proof}
 First, the discrepancy for dotted angles is immediately zero because Proposition~\ref{prop:angle-shift} changes only integer angles. To understand the second component, we take a closed oriented curve $\gamma$ and follow it through one cusp triangle and then across one face. The orientation on $\partial M$ is such that angles in the corner of an oriented normal arc are counted positively.

\begin{figure}[h]
     \begin{center}
\begin{tikzpicture}[x=1cm,y=1cm,>=stealth]
  \foreach \offset/\orientation/\signlabel in {0/1/{+1},7.4/-1/{-1}} {
    \begin{scope}[xshift=\offset cm]
      \coordinate (J) at (0,1.65);
      \coordinate (K) at ({ 1.8*\orientation},0);
      \coordinate (L) at ({-1.8*\orientation},0);

      \path (J) -- (K) coordinate[midway] (entry);
      \path (J) -- (L) coordinate[midway] (exit);

      \fill[gray!15] (J) -- (entry) -- (exit) -- cycle;
      \draw[thick] (J) -- (K) -- (L) -- cycle;
      \draw[very thick,->] (entry) -- node[midway,below] {$\alpha$} (exit);

      \node[above] at (J) {$p_j$};
      \node[below] at (K) {$p_k$};
      \node[below] at (L) {$p_l$};

      \node at ({ 1.88*\orientation},1.02) {$[vjk]$};
      \node at ({-1.88*\orientation},1.02) {$[vjl]$};
      \node[below] at (0,0) {$[vkl]$};

      \node at (0,-0.84) {$\epsilon_T=\signlabel$};
    \end{scope}
  }
\end{tikzpicture}
\caption{We show the orientation of the arc $\alpha$ in the cusp triangle $\Delta_v$ for positive and negative tetrahedra.}
\label{fig:cusp_arc}
\end{center}
\end{figure}
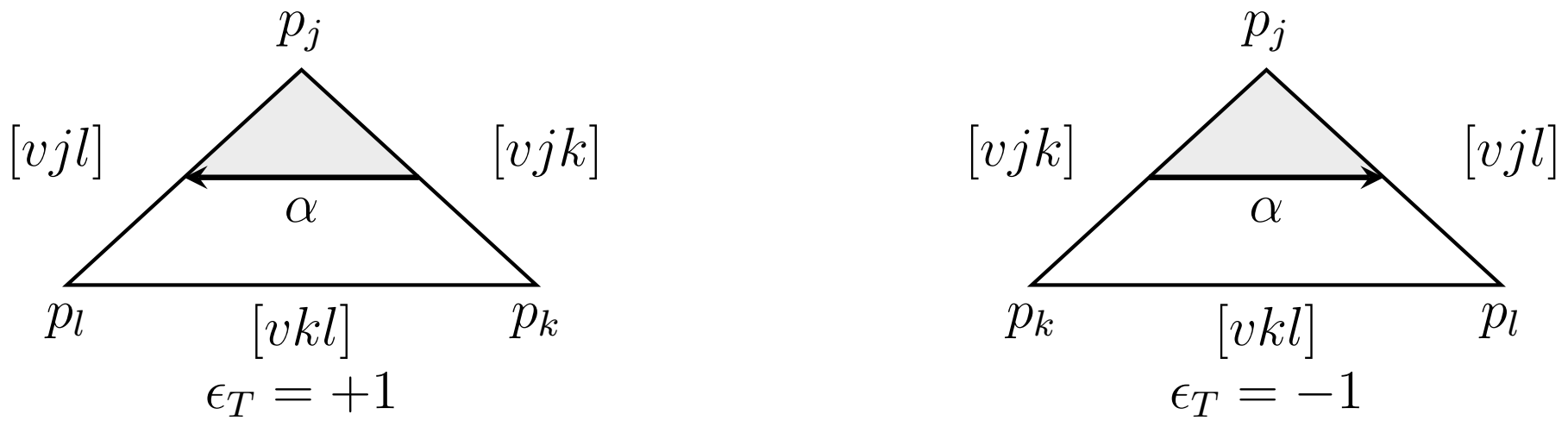

 By Lemma~\ref{lmm:seq}, for each tetrahedron $T$, choose local edge labels $\tau_T^h$ such that $\iota_T([\tau_T^h])=\sigma(h)|_T$. Consider $T=[vjkl]$ and truncate $v$ obtaining a cusp triangle $\Delta_v$. 
 Let $\alpha$ be an oriented normal arc of $\gamma$ entering in $[vjk]$ and exiting in $[vjl]$. Then $\alpha$ carries the angle of the edge $[vj]$. By Proposition~\ref{prop:angle-shift},
the change of the angle at $[vj]$ is
$\epsilon_T(\tau_{vk}^h+\tau_{jl}^h-\tau_{vl}^h-\tau_{jk}^h)$.
The corner sign in Fig.~\ref{fig:cusp_arc} is $-\epsilon_T$, so the
signed contribution of $\alpha$ to the change in holonomy is
\begin{equation}
    \Delta_\alpha
    =-(\tau_{vk}^h+\tau_{jl}^h-\tau_{vl}^h-\tau_{jk}^h).
\end{equation}
 Indeed, taking $v=0$, we have three possibilities for $(j,k,l)=(1,2,3),(2,3,1),(3,1,2)$, which give $\Delta_\alpha=-V^h_T,U^h_T,V^h_T-U^h_T$, respectively. 
 By defining for $[vjk]$, the integer
\[
P^T_{v,vjk}
=\tau_{T,vj}^h+\tau_{T,vk}^h-\tau_{T,jk}^h,
\]
we can rewrite 
\begin{equation*}
    \Delta_\alpha=P^T_{v,vjl}-P^T_{v,vjk}.
\end{equation*}
Now suppose $\gamma$ leaves $T$ and enters $T'$ across the face $f$. Orient the dual edge $f^*$ as before from $T$ to $T'$, then by Lemma~\ref{lmm:seq}, we have $c(f^*)=\tau_{T',e'}^h-\tau_{T,e}^h$ for any pair of edges $e,e'$ in $f$. Then, we have
     \[
P^{T'}_{v,vjk}
=P^{T}_{v,vjk}+c(f^*).
\]
Let $\alpha_1,\dots,\alpha_r$ successive normal arcs of $\gamma$, then
\begin{equation*}
    \sum_{i=1}^r\Delta{\alpha_i}=\sum_{i=1}^r \left(\left(P^{T}_{v,vjk}\right)_i-\left(P^{T'}_{v,vjk}\right)_{i+1}\right)=\sum_{i=1}^r \left(\left(P^{T}_{v,vjk}\right)_i-\left(P^{T'}_{v,vjk}\right)_i\right)=-\sum_{i=1}^r c(f^*_i),
\end{equation*}
where in the second equality we move from computing the change of the angle along one arc to the difference across one face.
Note $f^*_1,\dots,f^*_r$ represents the loop $i_*[\gamma]$ in homology. Moreover, as we chose $\iota([\tau^h])=\sigma(h)$, we have $[c]=\kappa(\sigma(h))=h$, where the last equality follows because $\sigma$ is a section of $\kappa$. Hence
\begin{equation*}
    \sum_{i=1}^r\Delta{\alpha_i}=-\sum_{i=1}^r c(f^*_i)=-\langle h,i_*[\gamma]\rangle.
\end{equation*}
By applying this last formula $\gamma = \mathfrak{m}$ and $\gamma = \mathfrak{l}$, we get immediately
\[
\mu_h = \mathrm{hol}_{\theta_h}(\mathfrak{m}) = \bigl(\dot{\mu},\, \ddot{\mu} - \langle h, i_*[\mathfrak{m}]\rangle\bigr)
\]
and
\[
2\lambda_h = \mathrm{hol}_{\theta_h}(\mathfrak{l}) = \bigl(2\dot{\lambda},\, 2\ddot{\lambda} - \langle h, i_*[\mathfrak{l}]\rangle\bigr).
\]

Assume now that the image of $i_*[\mathfrak{l}]$ in $H_1(\overline{M};\BZ/2\BZ)$ is zero. The short exact sequence of coefficients
\[
0 \longrightarrow \BZ \xrightarrow{\;\times 2\;} \BZ \xrightarrow{\;q_2\;} \BZ/2\BZ \longrightarrow 0
\]
induces a long exact sequence in homology containing
\[
H_1(\overline{M};\BZ) \xrightarrow{\;\times 2\;} H_1(\overline{M};\BZ) \xrightarrow{\;(q_2)_*\;} H_1(\overline{M};\BZ/2\BZ).
\]
Since $(q_2)_*(i_*[\mathfrak{l}]) = 0$, exactness gives $i_*[\mathfrak{l}] \in \operatorname{im}(\times 2)$, so there exists $\alpha \in H_1(\overline{M};\BZ)$ such that $i_*[\mathfrak{l}] = 2\alpha$. By linearity of the Kronecker pairing,
\[
\langle h, i_*[\mathfrak{l}]\rangle = \langle h, 2\alpha\rangle = 2\langle h, \alpha\rangle \in 2\BZ,
\]
so $\langle h, i_*[\mathfrak{l}]\rangle$ is even and $\frac{1}{2}\langle h, i_*[\mathfrak{l}]\rangle \in \BZ$.

If in addition $\lambda = (\dot{\lambda}, \ddot{\lambda}) \in C$ (automatically true under the hypotheses of Proposition~\ref{app:prop:long_row}), then 
$\lambda_h = \Bigl(\dot{\lambda},\, \ddot{\lambda} - \tfrac{1}{2}\langle h, i_*[\mathfrak{l}]\rangle\Bigr) \in C$.

\end{proof}
We are now ready to clarify the regrouping done in Remark~\ref{rmk:FT_rewrite} and possible convergence issues.
\begin{lemma}
 \label{lmm:convergence}
We have
\[
\ker W\cong H_2(M;\BZ).
\]
When $H_2(M;\BZ)=0$, the map $W$ is injective and
\[
\sum_{\ell\in\mathcal{L}_X}\left|\prod_{T\in X_3}f^{\epsilon_T}_{a_T,c_T}\bigl(W_T(\ell|_T)\bigr)\right|<\infty.
\]
\end{lemma}
\begin{proof}
Define the map
\begin{equation*}
    \Phi:\ker(W)\to Z^1(X,\BZ),\qquad \Phi(\ell)=z,
\end{equation*}
such that for every face $f=[ijk]$, we assign
\begin{equation*}
    z_f([ij])=s_f,\qquad z_f([jk])=t_f,\qquad z_f([ik])=s_f+t_f
\end{equation*}
such that $\delta(z_f)([ijk])=z_f(\partial[ijk])=0$.
Let us check that $\Phi$ is well-defined: 
this amounts to check that these assignments give the same value to an edge when computed from different faces sharing that edge.
For a tetrahedron $T=[0123]$, equation
$W_T(\ell|_T)=0$ gives $s_2=s_3$ and $s_0=t_3$. 
One can check by quick inspection that these equations together with the relations of $\mathcal{L}_T$ imply agreements on all six local edges (from different incident faces).
Moreover, across a paired face, since we are using the same pair $(s_f,t_f)$, 
we have the same values for the three corresponding edges.
Therefore $z_f\in Z^1(X,\BZ)$.

Conversely, define the candidate inverse
\begin{equation*}
    \Phi^{-1}:Z^1(X;\BZ)\to\ker W,\qquad
    \Phi^{-1}(z)=\ell=(s,t),
\end{equation*}
by setting, for every face $f=[ijk]$,
\begin{equation*}
    s_f=z([ij]),\qquad t_f=z([jk]).
\end{equation*}
Let us check that this map is well-defined, namely that $\ell\in\mathcal{L}_X$ and $W(\ell)=0$.
On $T=[0123]$, the first two defining relations of $\mathcal{L}_T$ become
\[
\begin{aligned}
s_0-s_1+s_2&=z([12])-z([02])+z([01])=(\delta z)([012])=0,\\
t_1-t_2+t_3&=z([23])-z([13])+z([12])=(\delta z)([123])=0.
\end{aligned}
\]
The third relation holds because
\[
t_1-t_0-s_3+s_2
=
z([23])-z([23])-z([01])+z([01])=0.
\]
Hence $\ell=(s_f,t_f)\in\mathcal{L}_X$.
Moreover, note that $s_2=s_3=z([01])$ and $s_0=t_3=z([12])$, which imply $W_T(\ell|_T)=0$ for every $T$.
These two maps are inverse homomorphisms, proving $\ker W\cong Z^1(X;\BZ)$.

Finally,
\[
\ker W\cong Z^1(X;\BZ)\cong \widetilde{H}^1(X;\BZ)\cong H^1(\overline{M},\partial\overline{M};\BZ)\cong H_2(\overline{M};\BZ)\cong H_2(M;\BZ),
\]
where the second equality follows as $X$ has a single ideal vertex.

Suppose now that $H_2(M;\BZ)=0$. Then $W$ is injective.
Let $y\in\prod_{T\in X_3}\BZ^2$, and denote its component at the tetrahedron $T$ by $y_T=(m_T,n_T)$, we have
\begin{equation*}
\begin{split}
\sum_{\ell\in\mathcal{L}_X}
\left|\prod_T f^{\epsilon_T}_{a_T,c_T}\bigl(W_T(\ell|_T)\bigr)\right|&=\sum_{y\in W(\mathcal{L}_X)}\prod_T\left|f^{\epsilon_T}_{a_T,c_T}(y_T)\right|
\leq\sum_{y\in\prod_T\BZ^2}
\prod_T\left|f^{\epsilon_T}_{a_T,c_T}(y_T)\right|\\
&=\prod_T\sum_{(m_T,n_T)\in\BZ^2}\left|f^{\epsilon_T}_{a_T,c_T}(m_T,n_T)\right|<\infty,
\end{split}
\end{equation*}
where the first equality uses injectivity of $W$ and the result follows from Remark \ref{rmk:E1_sum} as $\psi^{\mathrm{E1}}$ is absolutely summable on $\BZ^2$.
\end{proof}

The following theorem essentially summarizes the results of this Section.

\begin{thm}\label{thm:ft-et}
Let $X$ be an ordered ideal triangulation of a connected oriented
$3$-manifold $M$ with one torus cusp.
Let $\theta$ be a strict balanced angle structure and assume
$H_2(M;\BZ)=0$.

Fix a section $\sigma$ of the split exact sequence in
Lemma~\ref{lmm:seq}, and let $\theta_h$ be the angle
structures defined in Proposition~\ref{prop:angle-shift}.
Then
\begin{equation}
    \label{eq:ft-et}
\mathcal{F}^{\mathrm{FT}}_{X,\theta}
=
\sum_{h\in H^1(M;\BZ)}
\mathcal{F}^{\mathrm{ET1}}_{X,\theta_h}
\end{equation}
and 
\[
\sum_{h\in H^1(M;\BZ)}
\left|\mathcal{F}^{\mathrm{ET1}}_{X,\theta_h}\right|<\infty.
\]

Suppose additionally that $H_2(M;\BZ/2\BZ)=0$ and that the
chosen longitude represents zero in $H_1(M;\BZ/2\BZ)$.
Let $\mu_h$ and $\lambda_h$ be the meridian and half-longitude
holonomies of $\theta_h$. Then
\begin{equation}
\label{eq:ft-3d}
\mathcal{F}^{\mathrm{FT}}_{X,\theta}
=
\sum_{h\in H^1(M;\BZ)}
(-q)^{\Omega(\mu_h,\lambda_h)/\pi}
I_{3D}(\ddot{\mu}_h,\ddot{\lambda}_h;q^2).
\end{equation}
\end{thm}

\begin{proof}
By Lemma~\ref{lmm:convergence}, the Fourier series for the FT partition function in
Remark~\ref{rmk:FT_rewrite} is absolutely convergent, and thus the regrouping in
Equation~\eqref{eq:face-fourier-sum} is justified.
Using Proposition~\ref{prop:angle-shift}, we obtain
\[
\begin{split}
\mathcal{F}^{\mathrm{FT}}_{X,\theta}
&=
\sum_{h\in H^1(M;\BZ)}
\sum_{[x]\in\mathcal{Q}_X}
\prod_{T\in X_3}
B(T,x|_T+\tau_T^h,\theta)=
\sum_{h\in H^1(M;\BZ)}
\sum_{[x]\in\mathcal{Q}_X}
\prod_{T\in X_3}
B(T,x|_T,\theta_h)\\
{}&=
\sum_{h\in H^1(M;\BZ)}
\mathcal{F}^{\mathrm{ET1}}_{X,\theta_h},
\end{split}
\]
where the last equality follows by fixing one global edge label
to zero, which means that we can identify $\mathcal{Q}_X$ with the edge
states used in the definition of the state integral for the ET1 TQFT in Section~\ref{sub:edge-type-1} (see also Remark~\ref{rmk:gauge_state}).

Moreover, the triangle inequality and
Equation~\eqref{eq:face-fourier-sum} give
\[
\begin{aligned}
\sum_{h\in H^1(M;\BZ)}
\left|\mathcal{F}^{\mathrm{ET1}}_{X,\theta_h}\right|
&\leq
\sum_{h\in H^1(M;\BZ)}
\sum_{[x]\in\mathcal{Q}_X}
\left|
\prod_{T\in X_3}
B(T,x|_T+\tau_T^h,\theta)
\right|\\
&=
\sum_{\ell\in\mathcal{L}_X}
\left|
\prod_{T\in X_3}
f^{\epsilon_T}_{a_T,c_T}
\bigl(W_T(\ell|_T)\bigr)
\right|
<\infty,
\end{aligned}
\]
where the final bound is Lemma~\ref{lmm:convergence}.

Under the additional hypotheses, for each strict balanced
angle structure $\theta_h$, Theorem~\ref{thm:3d} identifies the ET TQFT with the 3D-Index
\[
\mathcal{F}^{\mathrm{ET1}}_{X,\theta_h}=
(-q)^{\Omega(\mu_h,\lambda_h)/\pi}I_{3D}(\ddot{\mu}_h,\ddot{\lambda}_h;q^2),
\]
which substituted into Equation~\eqref{eq:ft-et} proves
Equation~\eqref{eq:ft-3d}. 
\end{proof}

We conclude proving that the FT invariant is independent of the chosen triangulation.

\begin{thm}
\label{thm:ft_descent}
Let $\mu,\lambda$ be the meridian and half-longitude holonomies, respectively.\\
Assume $H_2(\overline{M},\BZ/2\BZ)=0$ and that
chosen longitude represents zero in $H_1(M;\BZ/2\BZ)$.
    The partition function $\mathcal{F}^{\mathrm{FT}}$ descends to an invariant $\mathcal{F}^{\mathrm{FT}}_{\overline{M}}(\mu,\lambda;q)$ of a compact, oriented 3-manifold $\overline{M}$ with one torus boundary component.
\end{thm}

\begin{proof}
    Let $(X,\theta)$ and $(X',\theta')$ be two ordered ideal triangulations of $M$ lying in the same connected component of $S_M$ under angled 2--3 Pachner moves, equipped with strict balanced angle structures inducing the same peripheral holonomies $\mu$ and $\lambda$. By Theorem~\ref{thm:ft-et}, we have
\[
\mathcal{F}^{\mathrm{FT}}_{X,\theta}
=\sum_{h\in H^1(M;\BZ)}
  \mathcal{F}^{\mathrm{ET1}}_{X,\theta_h},
\qquad
\mathcal{F}^{\mathrm{FT}}_{X',\theta'}
=\sum_{h\in H^1(M;\BZ)}
  \mathcal{F}^{\mathrm{ET1}}_{X',\theta'_h},
\]
and both sums converge absolutely.

Let $h\in H^1(M;\BZ)$. By Corollary~\ref{cor:peripheral_shift}, the change for the meridian and half-longitude is 
\[
\mu_h=\bigl(\dot{\mu},\ddot{\mu}-\langle h,i_*[\mathfrak{m}]\rangle\bigr),\qquad
\lambda_h=\bigl(\dot{\lambda},\ddot{\lambda}-\tfrac12\langle h,i_*[\ell]\rangle\bigr),
\]
which depends only on the initial peripheral holonomies ($\mu$ and $\lambda$), the class $h$, and the marked curves in \(M\). Hence $\theta_h$ and $\theta'_h$ induce the same $\mu_h$ and $\lambda_h)$.

By Proposition~\ref{prop:angle-shift}, both shifted angle structures are strict and balanced. By Theorem~\ref{thm:et1_tqft}, we have 
\[
\mathcal F^{\mathrm{ET1}}_{X,\theta_h}
=\mathcal F^{\mathrm{ET1}}_M(\mu_h,\lambda_h;q)
=\mathcal F^{\mathrm{ET1}}_{X',\theta'_h},
\]
the result follows.
\end{proof}

\subsection{Examples}
\label{sub:ft-et-examples}
In this Subsection, we follow up on the examples of the figure-eight knot in Subsections~\ref{sub:ft-figure-eight}
and $5_2$ in~\ref{sub:ft-five-two}. This allows us to explain the results derived before and showing how the construction in this Section works in practice. 

Recall that 
$H_1(M;\BZ)$ is generated by a meridian,
so $H^1(M;\BZ)\cong\BZ$. We use Lemma~\ref{lmm:seq} to identify
the class $h$ in the face variables of each computation. Fixing this
class gives the ET1 partition function with angles $\theta_h$.

\subsubsection{The complement of the figure-eight knot}
\label{sub:ft-et-figure-eight}
Label global faces by $f_i=\partial_iT_+$. In the local order of $T_-$ they are $(f_2,f_3,f_0,f_1)$, and the gluings preserve the order of the vertices within each face. For example,  $f_0=\partial_0T_+=\partial_2T_-$.

Using integer variables $s_0,s_2\in\BZ$ to solve the equations characterizing $\mathcal{L}_{T_+}$ and $\mathcal{L}_{T_-}$, we get
\[
\mathcal{L}_X=\{s=(s_0,s_0+s_2,s_2,s_0+s_2), t=(-s_0-s_2,-s_2,-s_0-s_2,-s_0)\mid s_0,s_2\in\BZ\}\subset\BZ^4\times \BZ^4.
\]
The triangulation has 2 global edges, so let $e_0,e_1\in X_1$ and assign integer labels $x_{e_0},x_{e_1}\in \BZ$. Then for $T_+$ we have $23=03=e_0$ and $13=e_1$, which imply $s_0=s_{123}=x_{e_0}-x_{e_1}$ and $s_2=s_{013}=x_{e_1}-x_{e_0}=-s_0$. 
Hence, under $\iota_X$ the two
coordinates of a global edge assignment are
$\iota_X([(x_{e_0},x_{e_1})])=(x_{e_0}-x_{e_1},x_{e_1}-x_{e_0})=(s_0,-s_0)$. 

By Lemma~\ref{lmm:seq}, we have
the quotient $\mathcal{L}_X/\iota_X(\mathcal{Q}_X)\cong H^1(M;\BZ)$ (as $\kappa$ is surjective). In the coordinates $(s_0,s_2)$, the image $\iota_X(\mathcal{Q}_X)$ consists of pairs $(s_0,-s_0)$, whereas in the full face coordinates, we have 
\[
\iota_X(\mathcal{Q}_X)=\{(s_0,0,-s_0,0),(0,s_0,0,-s_0)\mid s_0\in\BZ\}\subset\mathcal{L}_X.
\]
From the quotient above, we get
\[
(s_0,s_2)-\iota_X([s_0,0])=(0,s_0+s_2)\coloneq (0,h).
\]
Let $\eta_\mu$ be the generator of $H^1(M;\BZ)=\BZ$, we can then choose the section $\sigma(h\eta_\mu)=(0,h)$: indeed as $\kappa^{-1}(h\eta_\mu)=\iota_X(\mathcal{Q}_X)+\sigma(h\eta_\mu)$, we have trivially $(s_0,s_2)=(s_0,-s_0)+(0,h)$.

However, the previous computation leaves ambiguous the sign of $h$ with respect to the oriented meridian $\gamma_\mu$, whose homology class generates $H_1(M,\BZ)=\BZ[\gamma_\mu]$. To fix this, pick a loop $\gamma_\mu=f_0^*-f_1^*$, this means we move from the negative tetrahedron to the positive across the face $f_0$ and we go back crossing $f_1$. Given our conventions, at the level of angles, this loop corresponds to the meridian $\mu=a_+-a_-$. Orient $f_0^*$ and $f_1^*$ in the same way, that is $f_0^*,f_1^*:T_-\to T_+$.
Let $x^+_{ij}, x^-_{ij}$ be local edges labels on $T^+,T^-$ and choose lifts such that $x^+_{01}= x^-_{01}=0$. Then, focusing on the face $f_3=[012]$, we can determine 
\[
x^+_{02}=t_3+x^+_{01}=-s_0,\qquad x^+_{12}=s_3+x^+_{02}=s_2.
\]
We can now compute the discrepancy in edge labels acquired by crossing $f_0$ remembering that, due to gluing, $f_0$ on $T_+$ corresponds to $f_2$ on $T_-$, i.e. we have $[013]_-\to [123]_+$. The discrepancy is measured by comparing corresponding edges under the gluing, $c(f^*_0)=x^+_{ij}-x^-_{ij}$, in this case we can compute \[
c(f^*_0)=x^+_{12}-x^-_{01}=s_2. 
\]
Similarly when we cross the face $f_1$ to go back, this corresponds to $[012]_-\to [023]_+$, which gives
\[
c(f^*_1)=x^+_{02}-x^-_{01}=-s_0.
\]
From Lemma~\ref{lmm:seq}, a face state $\ell=(s_0,s_2)$ defines a cohomology class through the map $\kappa$ by $\kappa(\ell)=[c_\ell]$. We can evaluate the cocycle on the full loop $\gamma_\mu$ to get its integer coordinate
\[
\langle [c_\ell],\gamma_\mu\rangle=c_\ell(f_0^*)-c_\ell(f_1^*)=s_0+s_2=h.
\]
Hence $\kappa(\ell)=h\eta_\mu$, where $\eta_\mu$ is such that $\langle \eta_\mu,[\gamma_\mu]\rangle=1$ and $(\kappa\circ \sigma)(h\eta_\mu)=h\eta_\mu$. This proves that our choice of section is consistent

The section $\sigma(h)$ gives us a face assignment representing $h$, choosing $s_0=0,s_2=h$ and substituting in $\mathcal{L}_X$, we get 
\[
s=(0,h,h,h),\qquad  t=(-h,-h,-h,0).
\] 
We can now compute $W(\sigma(h)\mid_T)=(U^h_T,V^h_T)$, which results in 
\[
W(\sigma(h)\mid_{T_+})=(U^h_{T_+},V^h_{T_+})=(0,0),\qquad W(\sigma(h)\mid_{T_-})=(U^h_{T_-},V^h_{T_-})=(h,-h).
\]
By Proposition~\ref{prop:angle-shift}, the changes in the angles are
\begin{alignat*}{3}
        &a^h_{T_+}=a_{T_+},\qquad &&b^h_{T_+}=b_{T_+},\qquad &&c^h_{T_+}=c_{T_+},\\
        &a^h_{T_-}=a_{T_-}+(0,h),\qquad &&b^h_{T_-}=b_{T_-}+(0,h),\qquad &&c^h_{T_-}=c_{T_-}+(0,-2h),\\
\end{alignat*}
and thus we obtain for the meridian and half-longitude:
\[
\ddot{\mu}_h=\ddot{a}^h_+-\ddot{a}^h_-=\ddot{\mu}-h,\qquad \ddot{\lambda}_h=\ddot{b}^h_--\ddot{a}^h_-=\ddot{\lambda}.
\]
The result is 
\[ 
\begin{split}
    \mathcal{F}^{\mathrm{FT}}_{X,\theta}
 &=\sum_{h\in H^1(M;\BZ)}\mathcal{F}^{\mathrm{ET1}}_{X,\theta_h}=
 \sum_{h\in H^1(M;\BZ)}(-q)^{\Omega(\mu_h,\lambda_h)/\pi}I_{3D}(\ddot{\mu}_h,\ddot{\lambda}_h;q^2)\\
 &=(-q)^{\frac{\dot{\mu}\,\ddot{\lambda}}{\pi}}\sum_{h\in\BZ}
 (-q)^{-\frac{\dot{\lambda}}{\pi}(\ddot{\mu}-h)}
 I^{4_1}_{3D}(\ddot{\mu}-h,\ddot{\lambda};q^2),
\end{split}
\]
which recovers the expression in Subsection~\ref{sub:ft-figure-eight} considering
\[
m=s_0-\ddot{a}_+,\qquad n=s_2+\ddot{a}_-,\qquad k=-m-n=\ddot{\mu}-h=\ddot{\mu}_h.
\]

\subsubsection{The complement of the knot $5_2$}
\label{sub:ft-et-five-two}
Here we have 3 positive tetrahedra, we order the global faces as $(x,y,z,w,v,u)$ and the local face orders are
$(z,u,w,x)$ on $T_1$, $(x,y,v,w)$ on $T_2$ and $(y,v,u,z)$ on $T_3$.
As before, the gluings preserve the order of the vertices within each face.
Solving the equations characterizing $\mathcal L_{T_i}$ gives
\[
\begin{aligned}
s&=(s_x,s_x+s_v,-s_x-s_w,s_w,s_v,-s_x),\\
t&=(s_x-s_w+s_v,s_x,-2s_x-s_v+s_w,-s_w,s_x-s_w,-s_x-s_v),
\end{aligned}
\]
such that $(s_x,s_v,s_w)\in\BZ^3$ parametrizes $\mathcal{L}_X$.

Let $e_0,e_1,e_2\in X_1$ be the global edges and assign integer labels $x_{e_0},x_{e_1},x_{e_2}\in \BZ$. In $T_1$, we have
$02=12=e_0$, which imply $s_x=0$. In $T_2$, we have $13=e_0,03=02=e_1,12=e_2$, so $s_v=x_{e_0}-x_{e_1}$ and $s_w=x_{e_2}-x_{e_1}$. Under $\iota_X$ the three coordinates of a global edge assignment are 
\[
\iota_X([(x_{e_0},x_{e_1},x_{e_2})])
=(0,x_{e_0}-x_{e_1},x_{e_2}-x_{e_1})=(0,s_v,s_w).
\]
Hence
$\iota_X(\mathcal{Q}_X)=\ker(s_x)$. By Lemma~\ref{lmm:seq},
the quotient $\mathcal{L}_X/\iota_X(\mathcal{Q}_X)$ has integer
coordinate $s_x$. Let $\eta_\mu$ be the generator of $H^1(M;\BZ)=\BZ$, we can then choose the section $\sigma(h\eta_\mu)=(h,0,0)\coloneqq (s_x,0,0)$: indeed as $\kappa^{-1}(h\eta_\mu)=\iota_X(\mathcal{Q}_X)+\sigma(h\eta_\mu)$, we have trivially $(s_x,s_v,s_w)=(0,s_v,s_w)+(s_x,0,0)$.

To compare this coordinate with the oriented meridian, as before, pick the loop $\gamma_\mu=u^*-z^*$. Given our conventions, at the level of angles, this loop corresponds to the meridian $\mu=a_1-a_3$. Orient both
$u^*$ and $z^*$ and choose local edge lifts $x^{i}_{jk}$ with $x^{i}_{01}=0$.
Focusing on the face $x=[012]_1$, we can determine 
\[
x^{1}_{02}=t_x,\qquad x^{1}_{12}=t_x+s_x.
\]
In the first arc crossing $u$, we have $[023]_1\to [013]_3$ and for the second arc crossing $z$, we have $[123]_1\to [012]_3$. Thus, for a face state $\ell$,
\[
\begin{aligned}
c_\ell(u^*)&=x^{(3)}_{01}-x^{(1)}_{02}=-t_x,\\
c_\ell(z^*)&=x^{(3)}_{01}-x^{(1)}_{12}=-t_x-s_x,
\end{aligned}
\]
Evaluating the cocycle on the full loop $\gamma_\mu$, gives
\[
\langle[c_\ell],[\gamma_\mu]\rangle=c_\ell(u^*)-c_\ell(z^*)=s_x.
\]
If $\eta_\mu$ is such that
$\langle\eta_\mu,[\gamma_\mu]\rangle=1$, we have 
$\kappa(\ell)=h\eta_\mu$ with $h=s_x$.

The section $\sigma(h)$ gives us a face assignment representing $h$, choosing $s_x=h$ and $s_v=s_w=0$ into $\mathcal{L}_X$ gives
\[
s=(h,h,-h,0,0,-h),\qquad t=(h,h,-2h,0,h,-h).
\]
We can now compute $W(\sigma(h)\mid_T)=(U^h_T,V^h_T)$, which results in 
\[
\begin{split}
W(\sigma(h)\mid_{T_1})&=(U^h_{T_1},V^h_{T_1})=(-3h,-h),\\ W(\sigma(h)\mid_{T_2})&=(U^h_{T_2},V^h_{T_2})=(h,0),\\ 
W(\sigma(h)\mid_{T_3})&=(U^h_{T_3},V^h_{T_3})=(3h,0).\\ 
\end{split}
\]
All three tetrahedra are positive, so by
Proposition~\ref{prop:angle-shift} the angles change by
\[
\begin{alignedat}{3}
a_1^h&=a_1+(0,-h),\qquad &b_1^h&=b_1+(0,3h),\qquad &c_1^h&=c_1+(0,-2h),\\
a_2^h&=a_2,             &b_2^h&=b_2+(0,-h),       &c_2^h&=c_2+(0,h),\\
a_3^h&=a_3,             &b_3^h&=b_3+(0,-3h),      &c_3^h&=c_3+(0,3h),
\end{alignedat}
\]
and thus we obtain for the meridian and half-longitude:
\[
\mu_h=a^h_1-a^h_3=\mu+(0,-h),\qquad \lambda_h=a^h_1-a^h_3+b^h_2-c^h_1=\lambda.
\]
The result is
\[
\begin{split}
\mathcal F^{\mathrm{FT}}_{X,\theta}
&=\sum_{h\in\BZ}\mathcal F^{\mathrm{ET1}}_{X,\theta_h}=\sum_{h\in\BZ}(-q)^{\Omega(\mu_h,\lambda_h)/\pi}
I^{5_2}_{3D}(\ddot\mu_h,\ddot\lambda_h;q^2)\\
&=(-q)^{\dot\mu\,\ddot\lambda/\pi}
\sum_{h\in\BZ}(-q)^{-\dot\lambda(\ddot\mu-h)/\pi}
I^{5_2}_{3D}(\ddot\mu-h,\ddot\lambda;q^2),
\end{split}
\]
which recovers the expression in Subsection~\ref{sub:ft-five-two} considering
\[
m'=m-\ddot{a}_1+\ddot{a}_3=h-\ddot{\mu},\qquad k=-m'=\ddot{\mu}-h=\ddot{\mu}_h.
\]

\subsection*{Acknowledgements and AI tool disclosure} 
I would like to thank Rinat Kashaev for constant support and encouragement throughout this work, 
Rea Dalipi for always finding unexpected ways to inspire me and 
Campbell Wheeler for useful comments on the asymptotics of the invariants. 
I would also like to thank David Cimasoni for teaching the course "Théorie de l'homologie" at the University of Geneva, 
which pushed me to develop the homology-related parts of the text.

I acknowledge the use of ChatGPT (Open AI) for assistance with computations, derivations, and text
editing. Among several typos, it found a gap in Lemma \ref{lem:angles}, which I later fixed. 
It also helped to improve the exposition in the proof of Lemma \ref{lmm:angles_part} and Appendix~\ref{app:pent}.
\newpage

\appendix 

\section{Proof of Theorem \ref{thm:pent}}
\label{app:proof}
\begin{proof}
    Recall $\Psi_{a_i,c_i}=\psi_{c_i,b_i}$.
    The Pentagon relation is equivalent to 
    \begin{multline}
    \psi_{c_1,b_1}(x,m)\psi_{c_3,b_3}(y,s)=\\
    \int_{\BTZ} \rd (z,n)\;\psi_{c_4,b_4}\Big(\frac{y}{z},s-n\Big)\psi_{c_2,b_2}(z,n)\psi_{c_0,b_0}\Big(\frac{x}{z},m-n\Big)\bigg(\frac{x}{z}\bigg)^s\bigg(\frac{y}{z}\bigg)^m\bigg(\frac{z^2}{xy}\bigg)^n
\end{multline}

The RHS is
\begin{equation}
\label{eq:RHS_pent}
\begin{split}
\text{RHS}&=\int_{\BTZ}\rd (z,n)\;\psi_{c_4,b_4}\Big(\frac{y}{z},s-n\Big)\psi_{c_2,b_2}(z,n)\psi_{c_0,b_0}\Big(\frac{x}{z},m-n\Big)\bigg(\frac{x}{z}\bigg)^s\bigg(\frac{y}{z}\bigg)^m\bigg(\frac{z^2}{xy}\bigg)^n 
\\
&=\int_{\BTZ} \rd (z,n)\;
        \mathcal{F}_1\;\phi(y^{-1}z(-q)^{\frac{\dot{c}_4+\dot{b}_4}{\pi}};s-n+\ddot{c}_4+\ddot{b}_4)
    \phi(z^{-1}(-q)^{\frac{\dot{c}_2+\dot{b}_2}{\pi}};n+\ddot{c}_2+\ddot{b}_2)\\
    &\hspace{8.5cm}\times
    \phi(x^{-1}z(-q)^{\frac{\dot{c}_0+\dot{b}_0}{\pi}};m-n+\ddot{c}_0+\ddot{b}_0)\\
    &=\int_{\BT} \rd\mu(z)\;
        \sum_{e,g,n,f\in \BZ}\mathcal{F}_1\; \IKD(s-n+\ddot{c}_4+\ddot{b}_4,e)(yz^{-1}(-q)^{-\frac{\dot{c}_4+\dot{b}_4}{\pi}})^e
    \\
    &\hspace{1.75cm}\times\IKD(n+\ddot{c}_2+\ddot{b}_2,f)(z(-q)^{-\frac{\dot{c}_2+\dot{b}_2}{\pi}})^f
    \IKD(m-n+\ddot{c}_0+\ddot{b}_0,g)(xz^{-1}(-q)^{-\frac{\dot{c}_0+\dot{b}_0}{\pi}})^g
    \end{split}
\end{equation}
where
\begin{multline}
    \mathcal{F}_1=(-q)^{-\frac{\dot{c}_4}{\pi}(s-n)-\frac{\dot{c}_2}{\pi}(n)-\frac{\dot{c}_0}{\pi}(m-n)}\bigg(\frac{x}{z}\bigg)^s\bigg(\frac{y}{z}\bigg)^m\bigg(\frac{z^2}{xy}\bigg)^n y^{\ddot{c}_4}z^{-\ddot{c}_4+\ddot{c}_2-\ddot{c}_0}x^{\ddot{c}_0}\\(-q)^{-\frac{1}{\pi}(\dot{c}_4\ddot{c}_4+\dot{c}_4\ddot{b}_4+\dot{c}_2\ddot{c}_2+\dot{c}_2\ddot{b}_2+\dot{c}_0\ddot{c}_0+\dot{c}_0\ddot{b}_0)}.
\end{multline}
The residue integral over $z$ gives the condition
$f=e+g+\ddot{c}_4-\ddot{c}_2+\ddot{c}_0-2n+s+m$. Substituting it into Equation~\eqref{eq:RHS_pent}, shifting $e\rightarrow e+n$ and $g \rightarrow g+n$ and using $\dot{b}_0+\dot{c}_2+\dot{b}_4=2\pi$, we obtain 
\begin{equation}
\label{eq:RHS_pent_2}
    \begin{split}
        \text{RHS}=&(-q)^{-\frac{\dot{c}_4}{\pi}s}(-q)^{-\frac{\dot{c}_0}{\pi}m}x^{s+\ddot{c}_0}y^{m+\ddot{c}_4} (-q)^{-\frac{1}{\pi}(\dot{c}_4\ddot{c}_4+\dot{c}_4\ddot{b}_4+\dot{c}_2\ddot{c}_2+\dot{c}_2\ddot{b}_2+\dot{c}_0\ddot{c}_0+\dot{c}_0\ddot{b}_0)}
    (-q)^{-\frac{\dot{c}_2+\dot{b}_2}{\pi}(\ddot{c}_4-\ddot{c}_2+\ddot{c}_0+s+m)}\\
    &
    \sum_{e,g,n\in \BZ} y^e (-q)^{-\frac{\dot{c}_4+\dot{b}_4}{\pi}e}x^g (-q)^{-\frac{\dot{c}_0+\dot{b}_0}{\pi}g}(-q)^{-\frac{\dot{c}_2+\dot{b}_2}{\pi}(e+g)}(-q)^{-2n}
    \IKD(s-n+\ddot{c}_4+\ddot{b}_4,e+n)\\
    &\hspace{1.75cm}\times\IKD(n+\ddot{c}_2+\ddot{b}_2,e+g+\ddot{c}_4-\ddot{c}_2+\ddot{c}_0+s+m)
    \IKD(m-n+\ddot{c}_0+\ddot{b}_0,g+n).
    \end{split}
\end{equation}
Focus on the tetrahedral indices and use for the first and the third Equation~\eqref{eq:IKDparity} and successively Equation~\eqref{eq:IKD2inv} for all of them, we get
\begin{equation*}
    \begin{split}
        &\IKD(s-n+\ddot{c}_4+\ddot{b}_4,e+n)\IKD(n+\ddot{c}_2+\ddot{b}_2,e+g+\ddot{c}_4-\ddot{c}_2+\ddot{c}_0+s+m)
    \\
    &\times \IKD(m-n+\ddot{c}_0+\ddot{b}_0,g+n)=\IKD(-s+n-\ddot{c}_4-\ddot{b}_4,s+e+\ddot{c}_4+\ddot{b}_4)\\
    &\times\IKD(n+\ddot{c}_2+\ddot{b}_2,e+g+\ddot{c}_4-\ddot{c}_2+\ddot{c}_0+s+m)
    \IKD(-m+n-\ddot{c}_0-\ddot{b}_0,g+m+\ddot{c}_0+\ddot{b}_0)\\
    &=(-q)^{e+n}(-q)^{n+\ddot{c}_2+\ddot{b}_2+e+g+\ddot{c}_4-\ddot{c}_2+\ddot{c}_0+s+m}(-q)^{g+n}\IKD(-s-e-\ddot{c}_4-\ddot{b}_4,s-n+\ddot{c}_4+\ddot{b}_4)\\
    &\times \IKD(-g-e-\ddot{c}_4+\ddot{c}_2-\ddot{c}_0-s-m,-n-\ddot{c}_2-\ddot{b}_2)\IKD(-m-g-\ddot{c}_0-\ddot{b}_0,m-n+\ddot{c}_0+\ddot{b}_0)
    \end{split}
\end{equation*}
Substitute in Equation~\eqref{eq:RHS_pent_2} and shift $n\rightarrow -n-\ddot{c}_2-\ddot{b}_2$ and obtain
\begin{equation}
\label{eq:RHS_pent_3}
    \begin{split}
        \text{RHS}=&(-q)^{-\frac{\dot{c}_4}{\pi}s}(-q)^{-\frac{\dot{c}_0}{\pi}m}x^{s+\ddot{c}_0}y^{m+\ddot{c}_4} (-q)^{-\frac{1}{\pi}(\dot{c}_4\ddot{c}_4+\dot{c}_4\ddot{b}_4+\dot{c}_2\ddot{c}_2+\dot{c}_2\ddot{b}_2+\dot{c}_0\ddot{c}_0+\dot{c}_0\ddot{b}_0)}\\
    &(-q)^{-\frac{\dot{c}_2+\dot{b}_2}{\pi}(\ddot{c}_4-\ddot{c}_2+\ddot{c}_0+s+m)}(-q)^{\ddot{c}_4-\ddot{c}_2+\ddot{c}_0+s+m}\\
    &
    \sum_{e,g,n\in \BZ} y^e (-q)^{-\frac{\dot{c}_4+\dot{b}_4}{\pi}e}x^g (-q)^{-\frac{\dot{c}_0+\dot{b}_0}{\pi}g}(-q)^{-\frac{\dot{c}_2+\dot{b}_2}{\pi}(e+g)}(-q)^{-n+2e+2g}\\
    &\times\IKD(-s-e-\ddot{c}_4-\ddot{b}_4,s+n+\ddot{c}_4+\ddot{b}_4+\ddot{c}_2+\ddot{b}_2)\IKD(-g-e-\ddot{c}_4+\ddot{c}_2-\ddot{c}_0-s-m,n)\\
    &\times \IKD(-m-g-\ddot{c}_0-\ddot{b}_0,m+n+\ddot{c}_0+\ddot{b}_0+\ddot{c}_2+\ddot{b}_2).
    \end{split}
\end{equation}
Recall the pentagon identity for the tetrahedron index $\IKD$ \cite[Theorem~3.7]{G16} and \cite[Eq.~43]{GK18}
\begin{multline}
 \label{eq:pent_ikd}
\IKD(m_1-e_2,e_1) \IKD(m_2-e_1,e_2) \\=\sum_{e_3 \in \BZ}
(-q)^{-e_3} \IKD(m_1,e_1+e_3) \IKD(m_2,e_2+e_3) \IKD(m_1+m_2,e_3) \,.
\end{multline}
and apply it to Equation~\eqref{eq:RHS_pent_3} by setting
\begin{equation}
    \setlength{\arraycolsep}{0pt}
  \renewcommand{\arraystretch}{1.2}
  \left\{\begin{array}{l @{\quad} l}
        e_1=s+\ddot{c}_4+\ddot{b}_4+\ddot{c}_2+\ddot{b}_2\\
        e_2=m+\ddot{c}_0+\ddot{b}_0+\ddot{c}_2+\ddot{b}_2\\
        e_3=n\\
        m_1=-s-e-\ddot{c}_4-\ddot{b}_4\\
        m_2=-m-g-\ddot{c}_0-\ddot{b}_0\\
        m_1+m_2=-s-e-\ddot{c}_4-\ddot{b}_4-m-g-\ddot{c}_0-\ddot{b}_0=-s-e-m-g-\ddot{c}_4-\ddot{c}_0+\ddot{c}_2,
  \end{array}\right.
\end{equation}
where we used $\ddot{b}_4+\ddot{c}_2+\ddot{b}_0=0$ for the last term and obtain
\begin{equation}
\label{eq:RHS_pent_4}
    \begin{split}
        \text{RHS}=&(-q)^{-\frac{\dot{c}_4}{\pi}s}(-q)^{-\frac{\dot{c}_0}{\pi}m}x^{s+\ddot{c}_0}y^{m+\ddot{c}_4} (-q)^{-\frac{1}{\pi}(\dot{c}_4\ddot{c}_4+\dot{c}_4\ddot{b}_4+\dot{c}_2\ddot{c}_2+\dot{c}_2\ddot{b}_2+\dot{c}_0\ddot{c}_0+\dot{c}_0\ddot{b}_0)}\\
    &(-q)^{-\frac{\dot{c}_2+\dot{b}_2}{\pi}(\ddot{c}_4-\ddot{c}_2+\ddot{c}_0+s+m)}(-q)^{\ddot{c}_4-\ddot{c}_2+\ddot{c}_0+s+m}\\
    &
    \sum_{e,g\in \BZ} y^e (-q)^{-\frac{\dot{c}_4+\dot{b}_4}{\pi}e}x^g (-q)^{-\frac{\dot{c}_0+\dot{b}_0}{\pi}g}(-q)^{-\frac{\dot{c}_2+\dot{b}_2}{\pi}(e+g)}(-q)^{2e+2g}\\
    &\hspace{2cm}\times\IKD(-s-e-m-\ddot{c}_4-\ddot{c}_0-\ddot{b}_2, s+\ddot{c}_4+\ddot{b}_4+\ddot{c}_2+\ddot{b}_2)\\
    &\hspace{2cm}\times \IKD(-m-g-s-\ddot{c}_4-\ddot{c}_0-\ddot{b}_2, m+\ddot{c}_0+\ddot{b}_0+\ddot{c}_2+\ddot{b}_2).
    \end{split}
\end{equation}
We shift again $e\rightarrow e-m-s-\ddot{c}_4-\ddot{c}_0-\ddot{b}_2$ and $g\rightarrow g-m-s-\ddot{c}_4-\ddot{c}_0-\ddot{b}_2$ obtaining
\begin{equation}
\label{eq:RHS_pent_5}
    \begin{split}
        \text{RHS}=&(-q)^{-\frac{\dot{c}_4}{\pi}s}(-q)^{-\frac{\dot{c}_0}{\pi}m}x^{-m-\ddot{c}_4-\ddot{b}_2}y^{-s-\ddot{c}_0-\ddot{b}_2} (-q)^{-\frac{1}{\pi}(\dot{c}_4\ddot{c}_4+\dot{c}_4\ddot{b}_4+\dot{c}_2\ddot{c}_2+\dot{c}_2\ddot{b}_2+\dot{c}_0\ddot{c}_0+\dot{c}_0\ddot{b}_0)}\\
    &(-q)^{-\frac{\dot{c}_2+\dot{b}_2}{\pi}(-m-s-\ddot{b}_2-\ddot{c}_2-\ddot{c}_0-\ddot{c}_4-\ddot{b}_2)}
    (-q)^{-\frac{\dot{c}_4+\dot{b}_4}{\pi}(-m-s-\ddot{c}_4-\ddot{c}_0-\ddot{b}_2)}
    (-q)^{-\frac{\dot{c}_0+\dot{b}_0}{\pi}(-m-s-\ddot{c}_4-\ddot{c}_0-\ddot{b}_2)}\\
    &(-q)^{-3m-3s-3\ddot{c}_4-3\ddot{c}_0-\ddot{c}_2-4\ddot{b}_2}\\
    &
    \sum_{e,g\in \BZ}
    (-q)^{-\frac{\dot{c}_2+\dot{b}_2}{\pi}(e+g)-\frac{\dot{c}_4+\dot{b}_4}{\pi}e-\frac{\dot{c}_0+\dot{b}_0}{\pi}g}
    y^e x^g (-q)^{2e+2g}\; \IKD(-e, s+\ddot{c}_4+\ddot{b}_4+\ddot{c}_2+\ddot{b}_2)\\
    &\hspace{8.5cm}\times \IKD(-g, m+\ddot{c}_0+\ddot{b}_0+\ddot{c}_2+\ddot{b}_2).
    \end{split}
\end{equation}

Again, we focus on the tetrahedral indices and use Equation~\eqref{eq:IKD2inv}
\begin{equation*}
    \begin{split}
        \IKD(-e, s+\ddot{c}_4+\ddot{b}_4+\ddot{c}_2+\ddot{b}_2)&\IKD(-g, m+\ddot{c}_0+\ddot{b}_0+\ddot{c}_2+\ddot{b}_2)=
        (-q)^{s+m-e-g+\ddot{c}_4+\ddot{b}_4+2\ddot{c}_2+2\ddot{b}_2+\ddot{c}_0+\ddot{b}_0}\\
    &\times\IKD(-s-\ddot{c}_4-\ddot{b}_4-\ddot{c}_2-\ddot{b}_2,e)\IKD(-m-\ddot{c}_0-\ddot{b}_0-\ddot{c}_2-\ddot{b}_2,g)
    \end{split}
\end{equation*}
and obtain
\begin{equation}
\label{eq:RHS_pent_6}
    \begin{split}
        \text{RHS}=&(-q)^{-\frac{\dot{c}_4}{\pi}s}(-q)^{-\frac{\dot{c}_0}{\pi}m}x^{-m-\ddot{c}_4-\ddot{b}_2}y^{-s-\ddot{c}_0-\ddot{b}_2} (-q)^{-\frac{1}{\pi}(\dot{c}_4\ddot{c}_4+\dot{c}_4\ddot{b}_4+\dot{c}_2\ddot{c}_2+\dot{c}_2\ddot{b}_2+\dot{c}_0\ddot{c}_0+\dot{c}_0\ddot{b}_0)}\\
    &(-q)^{-\frac{\dot{c}_2+\dot{b}_2}{\pi}(-m-s-\ddot{b}_2-\ddot{c}_2-\ddot{c}_0-\ddot{c}_4-\ddot{b}_2)}
    (-q)^{-\frac{\dot{c}_4+\dot{b}_4}{\pi}(-m-s-\ddot{c}_4-\ddot{c}_0-\ddot{b}_2)}
    (-q)^{-\frac{\dot{c}_0+\dot{b}_0}{\pi}(-m-s-\ddot{c}_4-\ddot{c}_0-\ddot{b}_2)}\\
    &(-q)^{-2m-2s-2\ddot{c}_4-2\ddot{c}_0-2\ddot{b}_2}\\
    &
    \sum_{e,g\in \BZ}
    (-q)^{-\frac{\dot{c}_2+\dot{b}_2}{\pi}(e+g)-\frac{\dot{c}_4+\dot{b}_4}{\pi}e-\frac{\dot{c}_0+\dot{b}_0}{\pi}g}
    y^e x^g (-q)^{e+g}\; \IKD(-s-\ddot{c}_4-\ddot{b}_4-\ddot{c}_2-\ddot{b}_2,e)\\
    &\hspace{8.5cm}\times\IKD(-m-\ddot{c}_0-\ddot{b}_0-\ddot{c}_2-\ddot{b}_2,g).
    \end{split}
\end{equation}

Consider the summand, we have the following relations using identities \eqref{eq:pentagon_angle} for the angles
\begin{equation}
\label{Eq:angles_pent}
    \setlength{\arraycolsep}{0pt}
  \renewcommand{\arraystretch}{1.2}
  \left\{\begin{array}{l @{\quad} l}
        \dot{c}_4+\dot{b}_4+\dot{c}_2+\dot{b}_2-\pi=\dot{c}_3+\dot{b}_3\\
         \dot{c}_0+\dot{b}_0+\dot{c}_2+\dot{b}_2-\pi=\dot{c}_1+\dot{b}_1\\
         \ddot{c}_4+\ddot{b}_4+\ddot{c}_2+\ddot{b}_2=\ddot{c}_3+\ddot{b}_3\\
         \ddot{c}_0+\ddot{b}_0+\ddot{c}_2+\ddot{b}_2=\ddot{c}_1+\ddot{b}_1
  \end{array}\right.
\end{equation}
then
\begin{equation}
   \begin{split}
        &\sum_{e,g\in \BZ}
    (-q)^{-\frac{\dot{c}_2+\dot{b}_2}{\pi}(e+g)-\frac{\dot{c}_4+\dot{b}_4}{\pi}e-\frac{\dot{c}_0+\dot{b}_0}{\pi}g}
    y^e x^g (-q)^{e+g}\; \IKD(-s-\ddot{c}_4-\ddot{b}_4-\ddot{c}_2-\ddot{b}_2,e)\\
    &\hspace{8.5cm}\times\IKD(-m-\ddot{c}_0-\ddot{b}_0-\ddot{c}_2-\ddot{b}_2,g)\\
    &\hspace{1cm}=\sum_{e,g\in \BZ}
    (-q)^{-\frac{\dot{c}_3+\dot{b}_3}{\pi}e-\frac{\dot{c}_1+\dot{b}_1}{\pi}g}
    y^e x^g\; \IKD(-s-\ddot{c}_3-\ddot{b}_3,e)\IKD(-m-\ddot{c}_1-\ddot{b}_1,g)\\
    &\hspace{1cm}=
    \phi(x^{-1}(-q)^{\frac{\dot{c}_1+\dot{b}_1}{\pi}};-m-\ddot{c}_1-\ddot{b}_1)\phi(y^{-1}(-q)^{\frac{\dot{c}_3+\dot{b}_3}{\pi}};-s-\ddot{c}_3-\ddot{b}_3)\\
    &\hspace{1cm}=
    \phi(x^{-1}(-q)^{\frac{\dot{c}_1+\dot{b}_1}{\pi}};m+\ddot{c}_1+\ddot{b}_1)
    \phi(y^{-1}(-q)^{\frac{\dot{c}_3+\dot{b}_3}{\pi}};s+\ddot{c}_3+\ddot{b}_3)\\
    &\hspace{5cm}\times x^{m+\ddot{c}_1+\ddot{b}_1}(-q)^{\frac{\dot{c}_1+\dot{b}_1}{\pi}(-m-\ddot{c}_1-\ddot{b}_1)}
     y^{s+\ddot{c}_3+\ddot{b}_3}(-q)^{\frac{\dot{c}_3+\dot{b}_3}{\pi}(-s-\ddot{c}_3-\ddot{b}_3)},\\
   \end{split}
\end{equation}
where we used the sector-reversal identity \eqref{eq:invrel_phi2} of the Woronowicz qdil for the last line.
Putting everything together, we have
\begin{equation}
\label{eq:RHS_pent_7}
    \begin{split}
        \text{RHS}=&(-q)^{-\frac{\dot{c}_4}{\pi}s}(-q)^{-\frac{\dot{c}_0}{\pi}m}(-q)^{-\frac{1}{\pi}(\dot{c}_4\ddot{c}_4+\dot{c}_4\ddot{b}_4+\dot{c}_2\ddot{c}_2+\dot{c}_2\ddot{b}_2+\dot{c}_0\ddot{c}_0+\dot{c}_0\ddot{b}_0)}\\
    &(-q)^{-\frac{\dot{c}_2+\dot{b}_2}{\pi}(-m-s-\ddot{c}_2-\ddot{c}_0-\ddot{c}_4-2\ddot{b}_2)}
    (-q)^{-\frac{\dot{c}_4+\dot{b}_4}{\pi}(-m-s-\ddot{c}_4-\ddot{c}_0-\ddot{b}_2)}
    (-q)^{-\frac{\dot{c}_0+\dot{b}_0}{\pi}(-m-s-\ddot{c}_4-\ddot{c}_0-\ddot{b}_2)}\\
    &(-q)^{-2m-2s-2\ddot{c}_4-2\ddot{c}_0-2\ddot{b}_2}(-q)^{\frac{\dot{b}_1}{\pi}(-m-\ddot{c}_1-\ddot{b}_1)}
     (-q)^{\frac{\dot{b}_3}{\pi}(-s-\ddot{c}_3-\ddot{b}_3)}\\
    &
    \phi(x^{-1}(-q)^{\frac{\dot{c}_1+\dot{b}_1}{\pi}};m+\ddot{c}_1+\ddot{b}_1)
    \phi(y^{-1}(-q)^{\frac{\dot{c}_3+\dot{b}_3}{\pi}};s+\ddot{c}_3+\ddot{b}_3)\\
    &\hspace{0.5cm}\times x^{\ddot{c}_1}(-q)^{-\frac{\dot{c}_1}{\pi}m}
     y^{\ddot{c}_3}(-q)^{-\frac{\dot{c}_3}{\pi}s}
      (-q)^{\frac{1}{\pi}(-\dot{c}_1\ddot{c}_1-\dot{c}_1\ddot{b}_1)}
     (-q)^{\frac{1}{\pi}(-\dot{c}_3\ddot{c}_3-\dot{c}_3\ddot{b}_3)}.
    \end{split}
\end{equation}
Consider the terms
\begin{equation*}
    \begin{split}
    &(-q)^{-\frac{\dot{c}_2+\dot{b}_2}{\pi}(-m-s-\ddot{c}_2-\ddot{c}_0-\ddot{c}_4-2\ddot{b}_2)}
    (-q)^{-\frac{\dot{c}_4+\dot{b}_4}{\pi}(-m-s-\ddot{c}_4-\ddot{c}_0-\ddot{b}_2)}
    (-q)^{-\frac{\dot{c}_0+\dot{b}_0}{\pi}(-m-s-\ddot{c}_4-\ddot{c}_0-\ddot{b}_2)}\\
    &(-q)^{-2m-2s-2\ddot{c}_4-2\ddot{c}_0-2\ddot{b}_2}(-q)^{\frac{\dot{b}_1}{\pi}(-m-\ddot{c}_1-\ddot{b}_1)}
     (-q)^{\frac{\dot{b}_3}{\pi}(-s-\ddot{c}_3-\ddot{b}_3)}(-q)^{-\frac{\dot{c}_4}{\pi}s}(-q)^{-\frac{\dot{c}_0}{\pi}m}.\\
    \end{split}
\end{equation*}
For simplicity we focus on the numerators excluding the $\pi$ denominator, we have
\begin{equation*}
    \begin{split}
        &(-m-s-\ddot{c}_4-\ddot{c}_0-\ddot{b}_2)(-\dot{c}_4-\dot{b}_4-\dot{c}_0-\dot{b}_0-\dot{c}_2-\dot{b}_2)\\
        &-(\dot{c}_2+\dot{b}_2)(-\ddot{c}_2-\ddot{b}_2)-2m-2s-2\ddot{c}_4-2\ddot{c}_0-2\ddot{b}_2+\dot{b}_1(-m-\ddot{c}_1-\ddot{b}_1)+\dot{b}_3(-s-\ddot{c}_3-\ddot{b}_3)\\
        &-\dot{c}_4s-\dot{c}_0m\\
        &=(\ddot{c}_4+\ddot{c}_0+\ddot{b}_2)(\dot{c}_4+\dot{c}_0+\dot{b}_2)+m(\dot{c}_4+\dot{c}_0+\dot{b}_2)+s(\dot{c}_4+\dot{c}_0+\dot{b}_2)\\
        &-(\dot{c}_2+\dot{b}_2)(-\ddot{c}_2-\ddot{b}_2)+\dot{b}_1(-m-\ddot{c}_1-\ddot{b}_1)+\dot{b}_3(-s-\ddot{c}_3-\ddot{b}_3)-\dot{c}_4s-\dot{c}_0m\\
        &=(\ddot{c}_4+\ddot{c}_0+\ddot{b}_2)(\dot{c}_4+\dot{c}_0+\dot{b}_2)+m(\dot{c}_4+\dot{b}_2)+s(\dot{c}_0+\dot{b}_2)\\
        &-(\dot{c}_2+\dot{b}_2)(-\ddot{c}_2-\ddot{b}_2)+\dot{b}_1(-m-\ddot{c}_1-\ddot{b}_1)+\dot{b}_3(-s-\ddot{c}_3-\ddot{b}_3)\\
        &=(\ddot{c}_4+\ddot{c}_0+\ddot{b}_2)(\dot{c}_4+\dot{c}_0+\dot{b}_2)+(\dot{c}_2+\dot{b}_2)(\ddot{c}_2+\ddot{b}_2)+\dot{b}_1(-\ddot{c}_1-\ddot{b}_1)+\dot{b}_3(-\ddot{c}_3-\ddot{b}_3)\\
        &=(\ddot{c}_4+\ddot{c}_0+\ddot{b}_2)(\dot{c}_4+\dot{c}_0+\dot{b}_2)+(\dot{c}_2+\dot{b}_2)(\ddot{c}_2+\ddot{b}_2)-\dot{b}_1(\ddot{c}_1+\ddot{b}_1)-\dot{b}_3(\ddot{c}_3+\ddot{b}_3)\\
    \end{split}
\end{equation*}
where we used that $\dot{b}_3=\dot{c}_0+\dot{b}_2$, $\dot{b}_1=\dot{c}_4+\dot{b}_2$. Finally, we add the last term missing, excluding again the $\pi$ denominator, we have
\begin{equation*}
    \begin{split}
    &-\dot{c}_4\ddot{c}_4-\dot{c}_4\ddot{b}_4-\dot{c}_2\ddot{c}_2-\dot{c}_2\ddot{b}_2-\dot{c}_0\ddot{c}_0-\dot{c}_0\ddot{b}_0+(\ddot{c}_4+\ddot{c}_0+\ddot{b}_2)(\dot{c}_4+\dot{c}_0+\dot{b}_2)+(\dot{c}_2+\dot{b}_2)(\ddot{c}_2+\ddot{b}_2)\\
    &-\dot{b}_1(\ddot{c}_1+\ddot{b}_1)-\dot{b}_3(\ddot{c}_3+\ddot{b}_3)=0
    \end{split}
\end{equation*}
using again $\dot{b}_3=\dot{c}_0+\dot{b}_2$, $\dot{b}_1=\dot{c}_4+\dot{b}_2$ and the relations \eqref{Eq:angles_pent} for the double-dotted angles. We conclude
\begin{equation}
\label{eq:RHS_pent_8}
    \begin{split}
        \text{RHS}&=
    \phi(x^{-1}(-q)^{\frac{\dot{c}_1+\dot{b}_1}{\pi}};m+\ddot{c}_1+\ddot{b}_1)
    \phi(y^{-1}(-q)^{\frac{\dot{c}_3+\dot{b}_3}{\pi}};s+\ddot{c}_3+\ddot{b}_3)\\
    &\hspace{2.5cm}\times x^{\ddot{c}_1}(-q)^{-\frac{\dot{c}_1}{\pi}m}
     y^{\ddot{c}_3}(-q)^{-\frac{\dot{c}_3}{\pi}s}
      (-q)^{\frac{1}{\pi}(-\dot{c}_1\ddot{c}_1-\dot{c}_1\ddot{b}_1)}
     (-q)^{\frac{1}{\pi}(-\dot{c}_3\ddot{c}_3-\dot{c}_3\ddot{b}_3)}\\
     &=\psi_{c_1,b_1}(x,m)\psi_{c_3,b_3}(y,s).
    \end{split}
\end{equation}
The pentagon relation is proved.
\end{proof}

\section{Neumann chain complex}
\label{app:neumann}
For each oriented tetrahedron $T$, let
\[
J_T=
\frac{\BZ e_a\oplus\BZ e_b\oplus\BZ e_c}
     {\BZ(e_a+e_b+e_c)},
\]
where $e_a,e_b,e_c$ correspond to its three pairs of opposite
edges. Equip $J_T$ with the skew-symmetric form determined by
\begin{equation}
    \label{eq:neu_form}
\Omega(e_a,e_b)=\Omega(e_b,e_c)=\Omega(e_c,e_a)=\epsilon_T,
\end{equation}
where $\epsilon_T=1$ if $T$ is positive and $\epsilon_T=-1$ if negative.
Let $J(X)=\bigoplus_T J_T\simeq \BZ^{2N}$ and
extend $\Omega$ orthogonally.
Denote by $e_{a,j}$ the edge corresponding to $e_a$ at the $j$-th tetrahedron. 
In the ordered basis $\mathcal{B}=(e_{a,1},\ldots,e_{a,N},e_{c,1},\ldots,e_{c,N})$, let $\Sigma=\operatorname{diag}(\epsilon_{T_1},\dots,\epsilon_{T_N})$, we have
$\Omega_{\mathcal{B}}=-J_{\Sigma}$, where
\[
J_{\Sigma}=
\begin{pmatrix}
0&\Sigma\\
-\Sigma&0
\end{pmatrix}.
\]

Let $C_0$ and $C_1$ be the free abelian groups generated by the
ideal vertices (cusps) and ideal edges of $X$, respectively. Neumann
\cite{N92} (see also \cite{GZ16} for a nice exposition) associates to $X$ the chain complex $\mathcal{J}_X$:
\[
0\longrightarrow C_0
\xrightarrow{\alpha}C_1
\xrightarrow{\beta}J(X)
\xrightarrow{\beta^*}C_1
\xrightarrow{\alpha^*}C_0
\longrightarrow0,
\]
by convention we assign degree $5$ to $1$ from left to right.
The maps are the following:
\begin{itemize}
    \item $\alpha$ sends a vertex to the sum of its incident edges (for loops count the edge twice),
    \item $\beta$ sends an ideal edge in $X$ to the sum of the edges in all tetrahedra identified with it upon gluing,
    \item $\alpha^*$ sends an ideal edge to the sum of its endpoints,
    \item $\beta^*$ sends each edge in a tetrahedron $T$ to a signed sum of ideal edges.
\end{itemize}
It is instructive to write explicitly these maps with our notation.
Fix an ideal vertex $v$, let $s=\sum_i^N t_ig_i\in C_1$, with $g_i$ ideal edges and $n_i(v)$ the number
of endpoints of $g_i$ at $v$. 
Let $w=\sum_{j=1}^N \left(x_je_{a,j}+y_je_{c,j}\right)\in J(X)$, with $x_j,y_j\in \BZ$.
Note, differently from us, Neumann does not remove the redundant edge equation. 
Let
\[
\overline{E}=\bar{A}-\bar{B},
\qquad
\overline{F}=\bar{C}-\bar{B}
\]
denote the full matrices before deleting the redundant row.
Then
\begin{equation*}
    \begin{split}
        \alpha v&=\sum_{i=1}^N n_i(v)g_i\\
        \beta s &=\sum_{i=1}^Nt_i\left(\sum_{j=1}^N \bar{E}_{ij}e_{a,j}+\bar{F}_{ij}e_{c,j}\right)\\
    \end{split}
\end{equation*}
Notice one can express the dual maps $\alpha^*$ and $\beta^*$ in terms of their natural pairings as
\[
(\alpha^*s,v)=(s,\alpha v),\qquad
(\beta^*w,s)=\Omega(w,\beta s),
\]
We have
\begin{equation*}
   \begin{split}
        \alpha^*s&=\sum_v\left(\sum_{i=1}^N t_i n_i(v)\right)v,\\
        \beta^*w&=\sum_{i=1}^N\left(\sum_{j=1}^N \epsilon_{T_j}\left(-\overline{F}_{ij}x_j+\overline{E}_{ij}y_j\right)\right)g_i,
   \end{split}
\end{equation*}
where, in the first equation, the outer sum runs over all ideal vertices.

When $X$ has one vertex and $N$ edges, then $C_0=\BZ$ and
$C_1=\BZ^N$. 
Consequently, every edge has both endpoints at the vertex, denoting by $\mathbf{n}$ the $N$-dimensional vector with all coordinates $n$, the maps can be written as
\[
\alpha=\mathbf{2},
\qquad
\alpha^*=\mathbf{2}^t,
\qquad
\beta=
\begin{pmatrix}\overline{E}^t\\\overline{F}^t\end{pmatrix},
\qquad
\beta^*=(\overline{E}\ \overline{F})J_{\Sigma}.
\]
In particular, $\beta^*\beta=0$ is the identity
$\overline{E}\Sigma\overline{F}^t-\overline{F}\Sigma\overline{E}^t=0$.

\begin{thm}[{\cite[Theorem~4.2]{N92}}]
The integral homology groups of $\mathcal{J}_X$ are given by
\[
\begin{aligned}
H_5(\mathcal{J}_X)&=0,
&
H_4(\mathcal{J}_X)&\cong\BZ/2\BZ,
&
H_3(\mathcal{J}_X)&\cong
\mathcal{K}\oplus H^1(X;\BZ/2\BZ),
\\
H_2(\mathcal{J}_X)&\cong H_1(X;\BZ/2\BZ),
&
H_1(\mathcal{J}_X)&\cong\BZ/2\BZ,
\end{aligned}
\]
where
\[
\mathcal{K}
=
\ker\left(
H_1(\partial\overline{M};\BZ)
\longrightarrow H_1(\overline{M};\BZ/2\BZ)
\right).
\]
Moreover, Neumann's map induces an isomorphism
\[
\gamma:
H_3(\mathcal{J}_X)/\operatorname{Tor}
\xrightarrow{\;\sim\;}\mathcal{K}.
\]
\end{thm}

In our one-cusp setting, $X\simeq\overline{M}/\partial \overline{M}$ and $\partial\overline{M}$ is a torus. Quotient cohomology and
Poincar\'e--Lefschetz duality give
\[
H^1(X;\BZ/2\BZ)
\cong H^1(\overline{M},\partial\overline{M};\BZ/2\BZ)
\cong H_2(\overline{M};\BZ/2\BZ).
\]
Consequently, Neumann's theorem gives an isomorphism
of abelian groups
\[
H_3(\mathcal{J}_X)
\cong \mathcal{K}\oplus H_2(\overline{M};\BZ/2\BZ).
\]
Since
$\mathcal{K}\subseteq H_1(\partial\overline{M};\BZ)
\cong\BZ^2$
is free abelian, it follows that
\[
\operatorname{Tor}H_3(\mathcal{J}_X)
\cong H_2(\overline{M};\BZ/2\BZ).
\]
In particular, $H_3(\mathcal{J}_X)$ is torsion-free
if and only if $H_2(\overline{M};\BZ/2\BZ)=0$.

In our formulation, we remove the redundant edge equation.
This gives a reduced complex $\mathcal{J}_{\mathrm{red}}$.
There is a map from the full complex $\mathcal{J}_X$ to $\mathcal{J}_{\mathrm{red}}$, given by the following
commutative diagram: 
\[
\begin{array}{ccccccccc}
\BZ
&\xrightarrow{\,\mathbf{2}\,}&
\BZ^N
&\xrightarrow{\,(\overline{E}\ \overline{F})^t\,}&
\BZ^{2N}
&\xrightarrow{\,(\overline{E}\ \overline{F})J_{\Sigma}\,}&
\BZ^N
&\xrightarrow{\,\mathbf{2}^t\,}&
\BZ
\\[6pt]
\Big\downarrow{\scriptstyle 0}
&&\Big\downarrow{\scriptstyle q}
&&\Big\downarrow{\scriptstyle\operatorname{id}}
&&\Big\downarrow{\scriptstyle p}
&&\Big\downarrow{\scriptstyle 0}
\\[6pt]
0
&\longrightarrow&
\BZ^{N-1}
&\xrightarrow{\,(E\ F)^t\,}&
\BZ^{2N}
&\xrightarrow{\,(E\ F)J_{\Sigma}\,}&
\BZ^{N-1}
&\longrightarrow&
0.
\end{array}
\]
The maps $q$ and $p$ are defined by
\begin{equation*}
    \begin{split}
        q\bigl((s_1,\ldots,s_N)^t\bigr)
&=(s_1-s_N,\ldots,s_{N-1}-s_N)^t\\
p\bigl((t_1,\ldots,t_N)^t\bigr)
&=(t_1,\ldots,t_{N-1})^t.
    \end{split}
\end{equation*}
We have
\[
\begin{aligned}
H_4(\mathcal{J}_{\mathrm{red}})&=0,
&
H_3(\mathcal{J}_{\mathrm{red}})&\cong
H_3(\mathcal{J}_{X}),
\\
H_2(\mathcal{J}_{\mathrm{red}})&\cong H_2(\mathcal{J}_{X}),
&
H_1(\mathcal{J}_{\mathrm{red}})&=0,
\end{aligned}
\]
where the isomorphisms are induced by the vertical maps $p$ and $\operatorname{id}$.
We can recover the missing homology groups in degree 4 and 1 from the kernel of the vertical maps.
Let $\mathbf{e}_N=(0,\ldots,0,1)^t\in\BZ^N$ be the $N$-th standard basis vector.
These kernels form the complex $\mathcal{J}_{\ker}$:
\[
\begin{array}{ccccccccc}
\BZ
&\xrightarrow{\,z\mapsto z\mathbf{2}\,}&
\BZ\mathbf{1}
&\longrightarrow&
0
&\longrightarrow&
\BZ\mathbf{e}_N
&\xrightarrow{\,k\mathbf e_N\mapsto2k\,}&
\BZ.
\end{array}
\]
After identifying $\BZ\mathbf{1}$ and $\BZ\mathbf{e}_N$
with $\BZ$, this is the direct sum of two complexes
\[
\BZ\xrightarrow{\,2\,}\BZ,
\]
one in degrees $5,4$ and the other in degrees $2,1$.
Clearly $H_4(\mathcal{J}_{\ker})\cong H_1(\mathcal{J}_{\ker})\cong \BZ/2\BZ$. 

In Section \ref{sec:neumann-zagier}, we chose the half-longitude Equation~to be the second row of $(G\ H)$.
It is not immediately clear that this can be done in such a way that $G$ and $H$ have integer entries. 
We explain this fact below.

\begin{prop}
    \label{app:prop:long_row}
If $H_2(\overline{M};\BZ/2\BZ)=0$ and the
longitude $\mathfrak{l}\in\mathcal{K}$, then there exists a choice of the half-longitude Equation~such that $G$ and $H$ have integer entries.
\end{prop}
\begin{proof}
Assume that $H_2(\overline{M};\BZ/2\BZ)=0$ and that the full
longitude $\mathfrak{l}\in\mathcal{K}$. 
Let $p_{\ell}\in\BZ^{2N}$ be the row corresponding to the full
longitude after eliminating $b$. Consider Neumann's peripheral map\footnote{In short, this map assigns to an oriented peripheral curve the homology class of the signed sum of tetrahedral edge generators selected by the vertices of each $2$-simplex the curve passes through, we refer to \cite{N92} for more details.
}
\[
\delta: H_1(\partial\overline{M};\BZ)\longrightarrow H_3(\mathcal{J}_X),\qquad \delta(\mathfrak{l})=[p^t_{\mathfrak{l}}].
\]
Neumann proved in \cite[Lemma~4.3(i)]{N92} that $\gamma\delta(\mathfrak{l})=2\mathfrak{l}$.
Since $H_2(\overline{M};\BZ/2\BZ)=0$, $H_3(\mathcal{J}_X)$ is torsion-free and $H_3(\mathcal{J}_X)\simeq \mathcal{K}$ through $\gamma$.
As $\mathfrak{l}\in\mathcal{K}$, there exists $h\in H_3(\mathcal{J}_X)$
such that $\gamma(h)=\mathfrak{l}$. Consequently, $\gamma\bigl(\delta(\mathfrak{l})-2h\bigr)=0$,
and injectivity gives $\delta(\mathfrak{l})=2h$.

Using the identification with
$H_3(\mathcal{J}_{\mathrm{red}})$, choose
$z\in\ker((E\ F)J_{\Sigma})$ representing $h$, since $[p^t_{\mathfrak{l}}]=2[z]$,
there exists $s\in\BZ^{N-1}$ such that 
\[
p_{\mathfrak{l}}^t-2z=(E\ F)^t s.
\]
The row
\[
\widetilde{p}_{\mathfrak{l}/2}
\coloneqq\frac12\bigl(p_{\mathfrak{l}}-s^t(E\ F)\bigr)=z^t
\]
has integer coefficients. Moreover, on double-dotted angles
satisfying the balanced edge equations,
\[
(E\ F)
\begin{pmatrix}
\ddot{a}\\
\ddot{c}
\end{pmatrix}=0,
\]
we have
\[
\widetilde{p}_{\mathfrak{l}/2}
\begin{pmatrix}
\ddot{a}\\
\ddot{c}
\end{pmatrix}
=
\frac12p_{\mathfrak{l}}
\begin{pmatrix}
\ddot{a}\\
\ddot{c}
\end{pmatrix}.
\]
We use $\widetilde{p}_{\mathfrak{l}/2}$ as the second row of $(G\ H)$.

\end{proof}
\begin{rmk}
    The assumptions in the proposition above are automatically satisfied for the preferred longitude of a knot exterior in $S^3$.
    Indeed, $H_2(\overline{M};\BZ/2\BZ)=0$ and its preferred longitude bounds a Seifert surface in $\overline{M}$.
\end{rmk}

\begin{prop}
    \label{app:prop:ker}
    Assume $H_2(\overline{M};\BZ/2\BZ)=0$. Let
    \begin{equation*}
        U'=\begin{pmatrix}
            E& F\\
            G& H\\
        \end{pmatrix},\qquad D=\begin{pmatrix}
            \Sigma F^t\\
            -\Sigma E^t\\
        \end{pmatrix}.
    \end{equation*}
    Then 
    \begin{equation*}
        \ker_\BZ U'=D\BZ^{N-1},
    \end{equation*}
    and each element of this kernel can be uniquely written as $Dr$ for $r\in \BZ^{N-1}$.
\end{prop}
\begin{proof}
    Let \begin{equation*}
        R=\begin{pmatrix}
            E& F\\
        \end{pmatrix},\qquad D=J_{\Sigma}R^t=\begin{pmatrix}
            \Sigma F^t\\
            -\Sigma E^t\\
        \end{pmatrix}.
    \end{equation*}
    By \cite[Proposition~2.3]{NZ85} (see also \cite{GZ16}), we have that $\rank(R)=N-1$ and $\rank(U')=N+1$.
    Note that deleting the redundant edge row and renormalizing the longitude row preserve these ranks.
    
    Moreover, by Neumann-Zagier symplectic identity Equation~\eqref{eq:Neumann-Zagier}, $U'D=0$. This with the fact that $\dim_\mathbb{Q}\ker(U')=2N-(N+1)=N-1$, gives
    \begin{equation*}
        \ker_\mathbb{Q}U'=D\mathbb{Q}^{N-1}.
    \end{equation*}
    Let $d\in\ker_\BZ U'$, there exists $r\in \mathbb{Q}^{N-1}$ such that $d=Dr$. Define $z=-J_{\Sigma}d=R^tr$, this is an integral vector because $d$ is as well.
    It is easy to see that $z\in \ker((E\ F)J_{\Sigma})$, and thus determines $[z]\in H_3(\mathcal{J}_{\mathrm{red}})$. 
    Choose $m\in \BZ_{>0}$ such that $mr\in \BZ^{N-1}$.
    Then passing to homology we have $m[z]=0$ because $R^t(mr)\in \Im_\BZ R^t$. 
    From the discussion above and the hypothesis $H_2(\overline{M};\BZ/2\BZ)=0$, $H_3(\mathcal{J}_\mathrm{red})$ is torsion-free.
    Hence $m[z]=0$ implies $[z]=0$, which means $z=R^ts$ for some $s\in\BZ^{N-1}$. Finally, as $R^t$ is injective, we have $s=r\in \BZ^{N-1}$.
    
    Therefore $\ker_\BZ U'\subseteq D\BZ^{N-1}$. 
    The reverse inclusion follows from $U'D=0$.
    Uniqueness of $r$ follows from injectivity of $D$.
\end{proof}

\section{Hypergeometric identities for the Woronowicz quantum dilogarithm}
\label{app:wor_qdil} 
In this appendix, we list several hypergeometric identities satisfied by the Woronowicz qdil. We omit the proofs because for the most part trivial even if cumbersome.

Consider the integral
\begin{equation*}
    I\Big((u,a);(v,b);(w,c)\Big)=\int_{\BTZ}\frac{\phi(xu,s+a)}{\phi(xv,s+b)}\langle w,c;x,s\rangle\; \rd(x,s).
\end{equation*}
The integral can be computed explicitly through the residue method:
\begin{equation*}
   \begin{split}
       I\Big((u,a);(v,b);(w,c)\Big)&=(-qv)^{-c}w^{-b}\frac{\phi(-q^{-1}uv^{-1},a-b)\phi(-qw,c)}{\phi(-q^{-1}v^{-1}wu,a+c-b)}\\
        &=(-qu^{-1})^cw^{-a}\frac{\phi(-qvw^{-1}u^{-1},b-a-c)}{\phi(-qu^{-1}v,b-a)\phi(-q^{-1}w^{-1},-c)}.
   \end{split}
\end{equation*}
We can interpret this identity as an integral analog of Ramanujan's $_1\psi_1$-summation formula for the Woronowicz qdil and we can use it to deduce the Fourier transformation formulae:
\begin{equation}
    \begin{split}
    \label{eq:fourier_1}
        \tilde\phi_+(w,c)=\int_{\BTZ}\phi(x,s)\langle w,c;x,s\rangle \; \rd(x,s)&=I\Big((1,0);(v,b);(w,c)\Big)\bigg|_{b\rightarrow-\infty}\\
        &=(-q)^c\frac{1}{\phi(-q^{-1}w^{-1},-c)}=w^{-c}\phi(-qw,c)
    \end{split}
    \end{equation}
    and
    \begin{equation*}
    \begin{split}
        \tilde\phi_-(w,c)=\int_{\BTZ}\phi^{-1}(x,s)\langle w,c;x,s\rangle\; \rd(x,s) &=I\Big((u,a);(1,0);(w,c)\Big)\bigg|_{a\rightarrow -\infty}\\
        &=(-q)^{-c}\phi(-qw,c)=w^{c}\frac{1}{\phi(-q^{-1}w^{-1},-c)}
    \end{split}
    \end{equation*}
We can now generalize the previous cases. Consider, for any $n\geq 1$,
\begin{multline*}
        I_n\Big((u_1,\dots,u_n,m_{u_1},\dots, m_{u_{n}});(v_1,\dots, v_{n-1},m_{v_1},\dots, m_{v_{n-1}}); (w,m_{w})\Big)\\
        =\int_{\BTZ}\rd(x,s)\; \langle x,s; w(-q)^{-1},m_{w}\rangle \prod_{j=1}^n\frac{\phi(xu_j,s+m_{u_j})}{\phi(xv_j(-q)^{-1},s+m_{v_j})},
\end{multline*}
where, by convention, $v_n=1, m_{v_n}=0$.

The integral analog of $_1\psi_1$-summation formula of Ramanujan can be rewritten as
\begin{equation}
\label{eq:ram_2}
    I\Big((u,m_u);(v,m_v);(w,m_w)\Big)=(-qv)^{-m_w}w^{-m_v}I_1\Big((uv^{-1}(-q)^{-1},m_u-m_v);(w(-q),m_w)\Big).
\end{equation}
Moreover we obtain:
\begin{itemize}
    \item the integral analog of the Heine transformation  for $_2\phi_1$, i.e.
\begin{multline*}
    I_2\Big((u_1,u_2,m_{u_1},m_{u_2});(v,m_v);(w,m_w)\Big)=\frac{\phi(u_1,m_{u_1})}{\phi(v/u_2,m_{v}-m_{u_2})}\\
    I_2\Big((v/u_2,w,m_{v}-m_{u_2},m_w);(u_1w,m_{u_1}+m_w);(u_2,m_{u_2})\Big)
\end{multline*}
using the integral $_1\psi_1$-summation formula of Ramanujan.
\item the integral analog of Euler–Heine transformation
\begin{equation*}
    \begin{split}
        I_2\Big((u_1,&u_2,m_{u_1},m_{u_2});(v,m_v);(w,m_w)\Big)=\frac{\phi(u_1,m_{u_1})}
    {\phi(v/u_2,m_v-m_{u_2})}\\
    &\hspace{4cm}\frac{\phi(w,m_{w})}{\phi(u_1wu_2/v,m_{u_1}+m_w+m_{u_2}-m_v)}\frac{\phi(u_2,m_{u_2})}{\phi(v/u_1,m_v-m_{u_1})}\\
     &I_2\Big((v/u_1,v/u_2,m_v-m_{u_1},m_v-m_{u_2});(v,m_v);(u_1wu_2/v,m_{u_1}+m_w+m_{u_2}-m_v)\Big)
    \end{split}
\end{equation*}
using the symmetry 
\begin{equation*}
    I_2\Big((u_1,u_2,m_{u_1},m_{u_2});(v,m_v);(w,m_w)\Big)=I_2\Big((u_2,u_1,m_{u_2},m_{u_1});(v,m_v);(w,m_w)\Big).
\end{equation*}
\end{itemize}
Finally, performing the Fourier transform of the Euler-Heine transformation in the $(w,m_w)$ variable and using Equation~\eqref{eq:ram_2}, we obtain the integral version of Saalsch\"utz summation formula
\begin{equation*}
\begin{split}
I_3\Big((u_1,u_2,&u_3,m_{u_1},m_{u_2},m_{u_3});(v_1,(-q)^{-1}u_1u_2u_3/v_1,m_{v_1},m_{u_1}+m_{u_2}+m_{u_3}-m_{v_1});(-q^{-1},0)\Big)\\
&=\frac{\phi(u_1,m_{u_1})\phi(u_2,m_{u_2})\phi(u_3,m_{u_3})}{\phi((-q)^{-1}u_1u_2/v_1,m_{u_1}+m_{u_2}-m_{v_1})
\phi((-q)^{-1}u_1u_3/v_1,m_{u_1}+m_{u_3}-m_{v_1})
}\\
&\quad\frac{\phi(u_1/v_1,m_{u_1}-m_{v_1})\phi(u_2/v_1,m_{u_2}-m_{v_1})\phi(u_3/v_1,m_{u_3}-m_{v_1})}{\phi((-q)^{-1}u_2u_3/v_1,m_{u_2}+m_{u_3}-m_{v_1})}\langle (-q)^{-1}v_1;-m_{v_1}\rangle.
\end{split}
\end{equation*}
In the limit $u_3\rightarrow1$ and $m_{u_3}\rightarrow \infty$, we obtain
\begin{equation}
\label{eq:saal_case}
\begin{split}
I_2\Big((u_1,u_2,&m_{u_1},m_{u_2});(v_1,m_{v_1});(-q^{-1},0)\Big)\\
&=\frac{\phi(u_1,m_{u_1})\phi(u_2,m_{u_2})\phi(u_1/v_1,m_{u_1}-m_{v_1})\phi(u_2/v_1,m_{u_2}-m_{v_1})}{\phi((-q)^{-1}u_1u_2/v_1,m_{u_1}+m_{u_2}-m_{v_1})
}\\
&\hspace{8.5cm}\langle (-q)^{-1}v_1;-m_{v_1}\rangle.
\end{split}
\end{equation}

\section{Pentagon identity for the Woronowicz quantum dilogarithm}
\label{app:pent}
We provide an alternative proof of the pentagon identity for the Woronowicz qdil $\phi$. This is also an example of how to compute these integrals with the residue theorem.

Consider the pentagon identity in the form of Equation~\eqref{eq:pent-dist-form}, that is
\begin{equation*}  
    \tilde\varphi(x)\tilde\varphi(u)\langle x;u\rangle
  =\int_{\sA}\tilde\varphi(x-z)\tilde\varphi(z)\tilde\varphi(u-z)
  \langle z\rangle\operatorname{d}\!z.
\end{equation*}
Multiplying by $\langle x, y-u\rangle$ and integrating over $x$ on both sides, we obtain 
\begin{equation*}  
    \varphi(y)\tilde\varphi(u)
  =\int_{\sA^2}\tilde\varphi(x-z)\tilde\varphi(z)\tilde\varphi(u-z)
  \langle z\rangle\langle x;y-u\rangle\operatorname{d}(x,z)
\end{equation*}
Changing variables $x\rightarrow x+z$, and integrating over $x$ on the right-hand side, we obtain
\begin{equation*}  
\frac{\varphi(y)}{\varphi(y-u)}
  =\int_{\sA}\frac{\tilde\varphi(z)\tilde\varphi(u-z)}{\tilde\varphi(u)}
  \langle z\rangle\langle z;y-u\rangle\operatorname{d}\!z.
\end{equation*}
The LHS of the previous Equation~is the Fourier transform with respect to $z$ of the RHS. 
Hence, considering the inverse Fourier transform in $y-u$, we finally obtain
\begin{equation*}  
\int_{\sA}\frac{\varphi(y)}{\varphi(y-u)}\langle -z;y-u\rangle\operatorname{d}\!y
  =\frac{\tilde\varphi(z)\tilde\varphi(u-z)}{\tilde\varphi(u)}\langle z\rangle.
\end{equation*}
For $\sA=\BTZ$, we have the following pentagon identity to verify:
\begin{equation}
\label{pentagon}
    \int_{\BTZ} \frac{\phi(y,a)}{\phi(y/u,a-b)}\langle z^{-1},-c;y/u,a-b\rangle\; \rd(y,a)= \frac{\widetilde{\phi}(u/z,b-c)\widetilde{\phi}(z,c)}{\widetilde{\phi}(u,b)}\langle z, c\rangle,
\end{equation}
with $u,y,z\in\BT$ and $a,b,c\in\BZ$.

Focus on the LHS of the previous equation
\begin{equation*}
    \begin{split}
        \text{LHS}=\int_{\BTZ} &\frac{\phi(y,a)}{\phi(y/u,a-b)}\langle z^{-1},-c;y/u,a-b\rangle \;\rd(y,a)\\
        &=\sum_{a\in\BZ}\int_{\BT} \frac{(-yq^{1-a};q^2)_{\infty}}{(-y^{-1}q^{1-a};q^2)_{\infty}}\frac{(-y^{-1}uq^{1-a+b};q^2)_{\infty}}{(-yu^{-1}q^{1-a+b};q^2)_{\infty}} z^{-a+b}(y/u)^{-c}\;\rd\mu(y).
    \end{split}
\end{equation*}
We can compute the integral explicitly using the residue theorem. 
Note that the contour is already provided by the range of integration $\lvert y\rvert=1$. 
Possible poles are in the two infinite products in the denominator. 
We call the ones coming from the first denominator $\mathcal{F}_1$ and the others $\mathcal{F}_2$.
Consider $\mathcal{F}_2$, that is $(-yu^{-1}q^{1-a+b};q^2)_{\infty}$, the possible poles are at $y=-uq^{-1+a-b-2k}$ for $k\geq 0$. 
For the poles to be inside the contour we need $-1+a-b\geq 2k$, if $-1+a-b\geq0$, else we have no poles. 
However, these poles are only apparent, if we substitute $y=-uq^{-1+a-b-2k}$ in the corresponding numerator $(-y^{-1}uq^{1-a+b};q^2)_{\infty}$, we obtain $(q^{2-2a+2b+2k};q^2)_{\infty}$, which is nonzero only if $k>-b+a-1$. 
Hence the poles are eliminated because they are zeroes of the numerator. 
Thus the surviving poles are $y=-uq^{-1-|a-b|-2k}$, for $k\geq0$, which lie outside the unit circle for $|u|=1$. We have
\begin{equation*}
    \mathcal{F}_2=\{-uq^{-1-|a-b|-2k}\ \mid\ k\geq 0\}.
\end{equation*}
Consider the first infinite product in the denominator. 
The poles are at $y=-q^{1-a+2k}$ with the condition $2k\geq a-1$ if $1-a\leq 0$ and $k\geq 0$ if $1-a\geq 0$. 
The same reason previously applied to the corresponding numerator constrains $k\geq a$. 
The poles lie inside the unit circle, they survive and are located at $y=-q^{1-a+2k}$ with $k\geq\max(0,a)$: 
\begin{equation*}
    \mathcal{F}_1=\{-q^{1-a+2k}\ \mid\ k\geq\max(0,a)\}.
\end{equation*}

To do the residues, fix $b,c\in\BZ$ and initially allow $u,z\in \mathbb{C}^{\times}$ to satisfy
\begin{equation*}
    0<|u|<|z|<1,\qquad |q^{-c}z|<1\qquad |q^{-c+b}uz^{-1}|<1.
\end{equation*}
In particular, we choose $0<|z|<\min(1,|q|^c)$ and $0<|u|<|z|\min(1,|q|^{c-b})$.
Since we restricted the parameters $u$ and $z$, we must verify that the poles comply with this change.
For $\mathcal{F}_1$, nothing changes, the poles remain inside the disk contour.
On the other hand, while before for $\mathcal{F}_2$ the poles were outside, now they could enter the contour:
the condition
\begin{equation*}
    |y|=\frac{|u|}{|q|^{1+|a-b|+2k}}\leq1
\end{equation*}
could indeed be satisfied when $|u|<1$.
To fix this issue, we modify the integration contour. 

\begin{figure}[ht!]
\begin{tikzpicture}[
  x=2.5cm,y=2.5cm,
  axis/.style={black,line width=.45pt,-{Stealth[length=1.7mm]}},
  outer/.style={teal,line width=1.35pt,postaction={decorate},
    decoration={markings,
      mark=at position .12 with {\arrow{Stealth[length=2.4mm]}},
      mark=at position .62 with {\arrow{Stealth[length=2.4mm]}}}},
  inner/.style={teal,line width=1.1pt,postaction={decorate},
    decoration={markings,
      mark=at position .18 with {\arrow{Stealth[length=1.8mm]}}}}
]
  \foreach \panel in {0,1}{
    \begin{scope}[xshift={\panel*9.2cm}]
      \fill[teal!5] (0,0) circle (1);
      \ifnum\panel=1
        \foreach \x/\y/\r in {-.66/-.18/.135,.40/.43/.135,.05/-.66/.135,0/0/.165}{
          \fill[white] (\x,\y) circle (\r);
        }
      \fi
      \draw[axis] (-1.47,0)--(1.47,0);
      \draw[axis] (0,-1.45)--(0,1.45);
      \node[font=\small,fill=white,inner sep=2pt] at (-.80,.89) {$|y|=1$};
      \draw[outer] (0,0) circle (1);
      \ifnum\panel=0
        \foreach \x/\y in {-1.28/.52,-.55/1.28,.80/1.08}{
          \fill[red] (\x,\y) circle (2.2pt);
        }
      \else
        \foreach \x/\y/\r in {-.66/-.18/.135,.40/.43/.135,.05/-.66/.135,0/0/.165}{
          \draw[inner] ({\x+\r},\y) arc (0:-360:\r);
        }
        \foreach \x/\y in {-.66/-.18,.40/.43,.05/-.66}{
          \fill[red] (\x,\y) circle (2.2pt);
        }
        \node[font=\small,inner sep=1pt] at (.255,-.205) { $-\gamma_{a,N}$};
      \fi
      \foreach \x/\y in {-.60/.25,.12/.64,.62/.15,-.34/-.58,.36/-.42,-.22/.33,.18/.20,-.15/-.16}{
        \fill[blue] (\x,\y) circle (2.15pt);
      }
      \foreach \x/\y/\r in {.09/-.08/1.8pt,-.055/.06/1.5pt,.025/.022/1.1pt,-.010/-.015/.7pt,.003/-.004/.45pt}{
        \fill[blue] (\x,\y) circle (\r);
      }
      \foreach \x/\y in {1.32/-.40,.30/-1.30,-1.08/-1.05,-1.43/-.23,1.42/.65}{
        \fill[red] (\x,\y) circle (2.2pt);
      }
    \end{scope}
  }
  \draw[black,line width=1pt,-{Stealth[length=2.8mm]}] (1.65,0)--(2.03,0);
\end{tikzpicture}
\caption{We show how the poles from $\mathcal{F}_2$ (in red) enter the integration contour and how the new integration cycle is formed $\mathcal{C}_a(u)-\gamma_{a,N}$.  We denote the poles from $\mathcal{F}_1$ in blue.}
\label{app:fig2}
\end{figure}
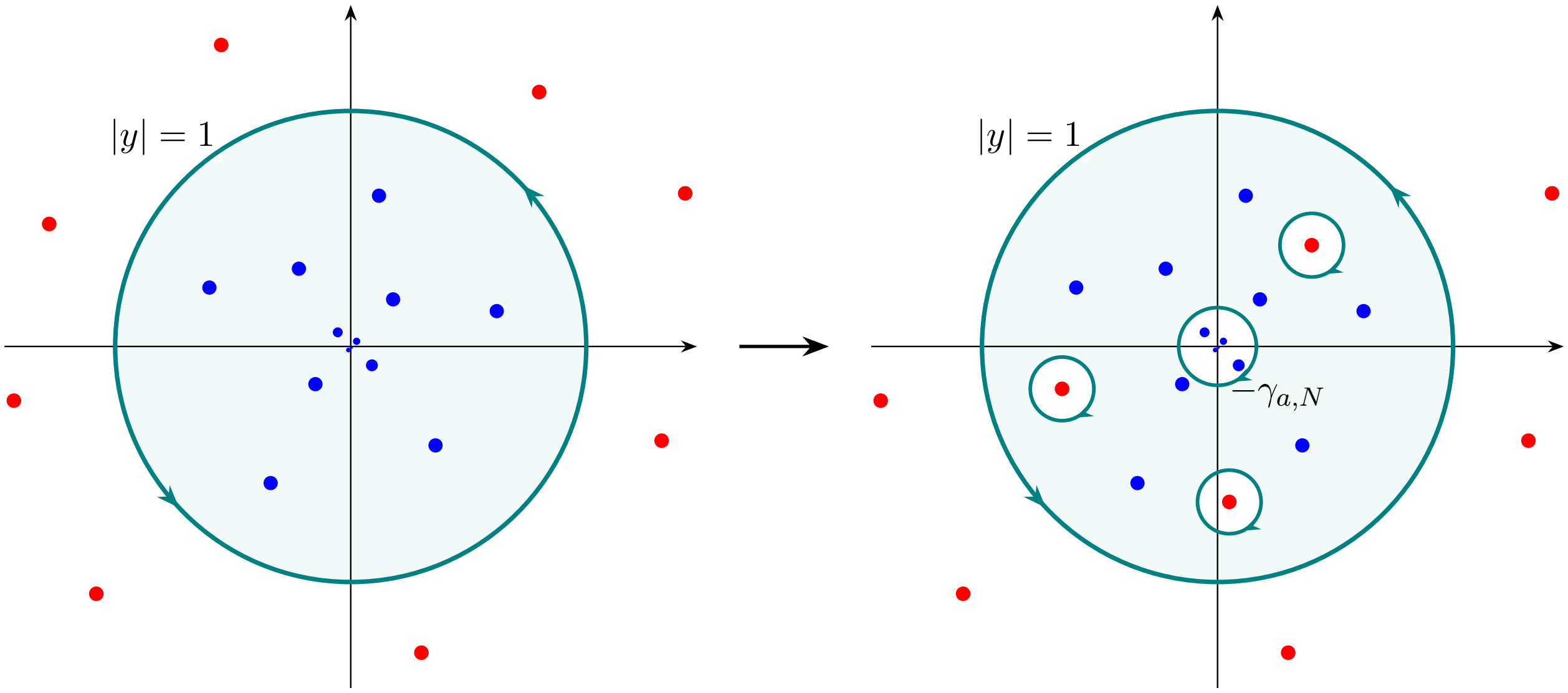

Define the integration cycle $\mathcal{C}_a(u)$ (see Fig. \ref{app:fig2}) such that we have the following configuration of winding numbers $w(\mathcal{C},p)=\frac{1}{2\pi i}\int_{\mathcal{C}}\frac{dy}{y-p}$:
\begin{equation*}
        w(\mathcal{C}_a(u),0)=1,\quad w(\mathcal{C}_a(u),\mathcal{F}_1)=1,\quad w(\mathcal{C}_a(u),\mathcal{F}_2)=0.
\end{equation*}
This means we keep the poles of the first family enclosed by the counterclockwise $|y|=1$ loop while we are circling poles in the second family (inside the outer contour) by small clockwise loops.
There are finitely many of them (because their moduli tend to infinity as $k\to\infty$). 
We consider them small enough such that they are disjoint and avoid catching $0$ or any pole of $\mathcal{F}_1$.
If a pole of $\mathcal{F}_2$ hits $|y|=1$, we slightly deform $C_a(u)$ to avoid it.
Finally, to avoid pinching (collision between poles from $\mathcal{F}_1$ and $\mathcal{F}_2$), we consider 
\begin{equation*}
    u\neq q^{2+|b|+2m},\quad m\geq 0.
\end{equation*}

Notice that we have infinitely many poles accumulating at $0$ (it is not an isolated singularity), so we remove a small disk around $0$ and estimate the integral on its boundary as its radius goes to zero.
Let 
\begin{equation*}
    F_a(y)=y^{-c}\frac{\phi(y,a)}{\phi(y/u,a-b)},
\end{equation*}
using $(x;q^2)_{\infty}=(1-x)(q^2x;q^2)_{\infty}$ we have $F_a(q^2y)=R_a(y)F_a(y)$ with
\begin{equation*}
    R_a(y)=q^{-2c}\frac{(1+q^{1-a+b}y/u)(1+uq^{-1-a+b}/y)}{(1+q^{1-a}y)(1+q^{-1-a}/y)}.
\end{equation*}
At $y=0$, $R_a(0)=uq^{b-2c}$ and due to our convergence conditions, we have
\[
|R_a(0)|=|uq^{b-2c}|=|q^{-c}z||uz^{-1}q^{b-c}|<1.
\]
By continuity, when $y$ is small enough $R_a(y)$ remains close to $R_a(0)$. 
Let $\eta\in\mathbb{R}$ such that $|R_a(0)|< \eta <1$ and thus $|F_a(q^2y)|\leq \eta |F_a(y)|$. 
Choose a sequence of disks with radius $\rho_a|q|^{2N}$ for $N\geq 0$, the starting radius $\rho_a$ must be small enough to preserve the bound $|R_a(y)|\leq \eta$ throughout the disk and avoid all poles of the second family.
We can not avoid poles from $\mathcal{F}_1$ since they accumulate at $0$, but we can assume $\rho_a=|q|^{|a|+2M}$ to ensure that none of them lies on any of the circles, $M$ is big enough to satisfy the previous requirements.

On $|t|=\rho_a$, the function is continuous without poles and the circle is compact, we can define
\begin{equation*}
    K_a=\sup_{|t|=\rho_a}\lvert F_a(t)\rvert<\infty.
\end{equation*}
Due to the shift inequalities above, we obtain $\lvert F_a(q^{2N}t)\rvert\leq K_a\eta^N$.
Finally, choosing counterclockwise circles
\begin{equation*}
    \gamma_{a,N}=\{|y|=\rho_a|q|^{2N},\ N\geq 0\},
\end{equation*}
the radii do not encounter poles and shrink to zero
\begin{equation*}
    0\leq \sup_{y\in \gamma_{a,N}}\lvert F_a(y)\rvert\leq K_a\eta^N\to 0.
\end{equation*}
Let $r_{a,N}=\rho_a|q|^{2N}$, $y=r_{a,N}e^{i\theta}$ with $\theta\in [0,2\pi]$, then we can estimate the integral by
\begin{equation*}
    \left|\int_{\gamma_{a,N}}F_a(y)\;\frac{\rd y}{2\pi i y}\right| \leq K_a\eta^N\to 0.
\end{equation*}

Now we can apply the residue theorem after removing the small disk $|y|<r_{a,N}$, the boundary of the remaining region is $\mathcal{C}_a(u)-\gamma_{a,N}$:
\begin{equation*}
    \int_{\mathcal{C}_a(u)}F_a(y)\;\frac{\rd y}{2\pi i y}-\int_{\gamma_{a,N}}F_a(y)\;\frac{\rd y}{2\pi i y}=\sum_{\substack{k \geq \max\{0,a\} \\|q|^{1-a+2k} > r_{a,N}}}\operatorname{Res}_{y=-q^{1-a+2k}}\frac{F_a(y)}{y}.
\end{equation*}
The result follows by taking the limit $N\to \infty$:
\begin{equation*}
    \int_{\mathcal{C}_a(u)}F_a(y)\;\frac{\rd y}{2\pi i y}=\lim_{N\to \infty}\sum_{\substack{k \geq \max\{0,a\} \\|q|^{1-a+2k} > r_{a,N}}}\operatorname{Res}_{y=-q^{1-a+2k}}\frac{F_a(y)}{y}.
\end{equation*}
Explicitly
\begin{equation*}
    \begin{split}
        &\sum_{a\in\BZ}\int_{\mathcal{C}_a(u)} \frac{(-yq^{1-a};q^2)_{\infty}}{(-y^{-1}q^{1-a};q^2)_{\infty}}\frac{(-y^{-1}uq^{1-a+b};q^2)_{\infty}}{(-yu^{-1}q^{1-a+b};q^2)_{\infty}} z^{-a+b}(y/u)^{-c}\;\frac{\rd y}{2\pi i y}\\
        &=\sum_{a\in\BZ}\sum_{k\geq\max{(0,a)}}2\pi i \lim_{y\rightarrow -q^{1-a+2k}} (y+q^{1-a+2k})\frac{(-yq^{1-a};q^2)_{\infty}}{(-y^{-1}q^{1-a};q^2)_{\infty}}\frac{(-y^{-1}uq^{1-a+b};q^2)_{\infty}}{(-yu^{-1}q^{1-a+b};q^2)_{\infty}}  \frac{z^{-a+b}(y/u)^{-c}}{2\pi i y}.
    \end{split}
\end{equation*}
Since 
\begin{equation*}
    \frac{(y+q^{1-a+2k})}{(-y^{-1}q^{1-a};q^2)_{\infty}}=\frac{1}{y^{-1}(-y^{-1}q^{1-a};q^2)_{k}(-y^{-1}q^{1-a+2k+2};q^2)_{\infty}},
\end{equation*}
we have 
\begin{equation*}
    \begin{split}
    &\sum_{a\in\BZ}\sum_{k\geq\max{(0,a)}}2\pi i \lim_{y\rightarrow -q^{1-a+2k}} (y+q^{1-a+2k})\frac{(-yq^{1-a};q^2)_{\infty}}{(-y^{-1}q^{1-a};q^2)_{\infty}}\frac{(-y^{-1}uq^{1-a+b};q^2)_{\infty}}{(-yu^{-1}q^{1-a+b};q^2)_{\infty}} \frac{z^{-a+b}(y/u)^{-c}}{2\pi i y} \\
    &=\sum_{a\in\BZ}\sum_{k\geq\max{(0,a)}}\frac{(q^{2-2a+2k};q^2)_{\infty}(uq^{-2k+b};q^2)_{\infty}}{(q^{-2k};q^2)_{k}(q^{2};q^2)_{\infty}(u^{-1}q^{2k-2a+2+b};q^2)_{\infty}}z^{-a+b}\bigg(\frac{-q^{1-a+2k}}{u}\bigg)^{-c}.
    \end{split}
\end{equation*}
In the following we will use the following known $q$-Pochhammer identities:
\begin{align}
\label{1_rel}
    (aq^{2n};q^2)_{\infty}=\frac{(a;q^2)_{\infty}}{(a;q^2)_{n}}\\
    \label{2_rel}
    (q^{-2k};q^2)_{k}=(q^2;q^2)_k(-q^2)^{-k}q^{-2\binom{k}{2}}\\
    \label{3_rel}
    (a;q^2)_{-k}=\frac{(-q^2/a)^k}{(q^2/a;q^2)_{k}}q^{2\binom{k}{2}}
\end{align}
and the q-binomial theorem:
\begin{equation}
\label{bin_t}
    \sum^{\infty}_{k=0}\frac{(a;q^2)_k}{(q^2;q^2)_k}z^{k}=\frac{(az;q^2)_{\infty}}{(z;q^2)_{\infty}}\qquad \lvert z\rvert <1.
\end{equation}
By applying Equation~\eqref{1_rel}, we obtain
\begin{equation*}
    \begin{split}
&\sum_{a\in\BZ}\sum_{k\geq\max{(0,a)}}\frac{(q^{2-2a+2k};q^2)_{\infty}(uq^{-2k+b};q^2)_{\infty}}{(q^{-2k};q^2)_{k}(q^{2};q^2)_{\infty}(u^{-1}q^{2k-2a+2+b};q^2)_{\infty}}z^{-a+b}\bigg(\frac{-q^{1-a+2k}}{u}\bigg)^{-c}\\
&=\frac{z^{+b}(-qu^{-1})^{-c}}{(u^{-1}q^{2+b};q^2)_{\infty}}\sum_{a\in\BZ}\sum_{k\geq\max{(0,a)}}\frac{(uq^{-2k+b};q^2)_{\infty}}{(q^{-2k};q^2)_{k}}\frac{(u^{-1}q^{2+b};q^2)_{k-a}}{(q^2;q^2)_{k-a}}z^{-a}(q^{-c})^{2k-a}.
    \end{split}
\end{equation*}
Change variables $k-a=s$
\begin{equation*}
    \begin{split}
    &\frac{z^{+b}(-qu^{-1})^{-c}}{(u^{-1}q^{2+b};q^2)_{\infty}}\sum_{a\in\BZ}\sum_{k\geq\max{(0,a)}}\frac{(uq^{-2k+b};q^2)_{\infty}}{(q^{-2k};q^2)_{k}}\frac{(u^{-1}q^{2+b};q^2)_{k-a}}{(q^2;q^2)_{k-a}}z^{-a}(q^{-c})^{2k-a}\\
&=\frac{z^{b}(-qu^{-1})^{-c}}{(u^{-1}q^{2+b};q^2)_{\infty}}\sum^{\infty}_{s=0}\frac{(u^{-1}q^{2+b};q^2)_{s}}{(q^2;q^2)_{s}}(q^{-c}z)^{s}\sum^{\infty}_{k=0}\frac{(uq^{-2k+b};q^2)_{\infty}}{(q^{-2k};q^2)_{k}}(q^{-c}z^{-1})^k.
    \end{split}
\end{equation*}
For the second sum we use Equation~\eqref{2_rel} and \eqref{3_rel} to obtain 
\begin{equation*}
\begin{split}
&\frac{z^{b}(-qu^{-1})^{-c}}{(u^{-1}q^{2+b};q^2)_{\infty}}\sum^{\infty}_{s=0}\frac{(u^{-1}q^{2+b};q^2)_{s}}{(q^2;q^2)_{s}}(q^{-c}z)^{s}\sum^{\infty}_{k=0}\frac{(uq^{-2k+b};q^2)_{\infty}}{(q^{-2k};q^2)_{k}}(q^{-c}z^{-1})^k\\
&=\frac{z^{b}(-qu^{-1})^{-c}(uq^b;q^2)_{\infty}}{(u^{-1}q^{2+b};q^2)_{\infty}}\sum^{\infty}_{s=0}\frac{(u^{-1}q^{2+b};q^2)_{s}}{(q^2;q^2)_{s}}(q^{-c}z)^{s}\sum^{\infty}_{k=0}\frac{(u^{-1}q^{-b+2};q^2)_{k}}{(q^{2};q^2)_{k}}(uz^{-1}q^{-c+b})^k.
    \end{split}
\end{equation*}
Since $\lvert q^{-c}z\rvert <1$ and $\lvert uz^{-1}q^{-c+b}\rvert <1$, the sums can be evaluated with the $q$-binomial theorem (see Equation~\eqref{bin_t}). The final result is:
\begin{equation*}
    \begin{split}
        \sum_{a\in\BZ}\int_{\mathcal{C}_a(u)} \frac{(-yq^{1-a};q^2)_{\infty}}{(-y^{-1}q^{1-a};q^2)_{\infty}}&\frac{(-y^{-1}uq^{1-a+b};q^2)_{\infty}}{(-yu^{-1}q^{1-a+b};q^2)_{\infty}} z^{-a+b}(y/u)^{-c} \;\frac{\rd y}{2\pi i y}\\
        &=z^{b}(-qu^{-1})^{-c}\frac{(uq^b;q^2)_{\infty}}{(u^{-1}q^{2+b};q^2)_{\infty}}\frac{(z^{-1}q^{2-c};q^2)_{\infty}}{(zq^{-c};q^2)_{\infty}}\frac{(zu^{-1}q^{2+b-c};q^2)_{\infty}}{(z^{-1}uq^{b-c};q^2)_{\infty}}.
    \end{split}
\end{equation*}

Let us consider the RHS, we need to compute the inverse Fourier transform of the qdil. By Equation
\eqref{eq:fourier_1}, we have
\begin{equation*}
    \begin{split}
        \widetilde{\phi}(x,a)&=\sum_{b\in\BZ}\int_{\BT}\phi(z,b)\langle x,a;z^{-1},-b\rangle \;\frac{\rd z}{2\pi i z}\\
        &=(-q)^{-a}\phi^{-1}(-q^{-1}x,a)=(-q)^{-a}\frac{(x^{-1}q^{2-a};q^2)_{\infty}}{(xq^{-a};q^2)_{\infty}}.
    \end{split}
\end{equation*}
The RHS of Equation~\eqref{pentagon} becomes
\begin{equation*}
    \text{RHS}=\frac{\widetilde{\phi}(u/z,b-c)\widetilde{\phi}(z,c)}{\widetilde{\phi}(u,b)}\langle z, c\rangle=\frac{(uq^{-b};q^2)_{\infty}}{(u^{-1}q^{2-b};q^2)_{\infty}}\frac{(z^{-1}q^{2-c};q^2)_{\infty}}{(zq^{-c};q^2)_{\infty}}\frac{(zu^{-1}q^{2-b+c};q^2)_{\infty}}{(z^{-1}uq^{c-b};q^2)_{\infty}}z^c.
\end{equation*}
Thus, the pentagon identity reduces to
\begin{equation*}
\begin{split}
        z^{b}(-qu^{-1})^{-c}&\frac{(uq^b;q^2)_{\infty}}{(u^{-1}q^{2+b};q^2)_{\infty}}\frac{(z^{-1}q^{2-c};q^2)_{\infty}}{(zq^{-c};q^2)_{\infty}}\frac{(zu^{-1}q^{2+b-c};q^2)_{\infty}}{(z^{-1}uq^{b-c};q^2)_{\infty}}\\
        &=\frac{(uq^{-b};q^2)_{\infty}}{(u^{-1}q^{2-b};q^2)_{\infty}}\frac{(z^{-1}q^{2-c};q^2)_{\infty}}{(zq^{-c};q^2)_{\infty}}\frac{(zu^{-1}q^{2-b+c};q^2)_{\infty}}{(z^{-1}uq^{c-b};q^2)_{\infty}}z^c.
\end{split}
\end{equation*}
Let $u\rightarrow -uq$, we get 
\begin{equation*}
    z^{b}(u^{-1})^{-c}\phi(u,-b)\frac{(z^{-1}q^{2-c};q^2)_{\infty}}{(zq^{-c};q^2)_{\infty}}\phi(zu^{-1},c-b)=z^c\phi(u,b)\frac{(z^{-1}q^{2-c};q^2)_{\infty}}{(zq^{-c};q^2)_{\infty}}\phi(zu^{-1},b-c).
\end{equation*}
The two sides are the same noting that
\begin{align*}
    \phi(u,-b)=\frac{u^{-b}}{\phi(u^{-1},b)}=u^{-b}\phi(u,b)\\
    \phi(zu^{-1},c-b)=\frac{(zu^{-1})^{c-b}}{\phi(z^{-1}u,b-c)}=(zu^{-1})^{c-b}\phi(zu^{-1},b-c)
\end{align*}
due to the inversion relation of the qdil.

Let 
\begin{equation*}
    I_a(u)\coloneqq \int_{\mathcal{C}_a(u)}F_a(y)\ \frac{\mathrm{d}y}{2\pi i y},\qquad \mathcal{L}(u,z)=u^cz^b\sum_{a\in\BZ}z^{-a}I_a(u),
\end{equation*}
where $\mathcal{L}(u,z)$ be the contour sum and let $\mathcal{P}(u,z)$ be the explicit product we have just found, that is
\[
\mathcal P(u,z)\coloneqq
z^c\,\frac{\widetilde\phi(u/z,b-c)\,\widetilde\phi(z,c)}
{\widetilde\phi(u,b)}.
\]
Above, we have effectively proved 
\begin{equation*}
    \mathcal{L}(u,z)=\mathcal{P}(u,z)
\end{equation*}
is valid in the domain
\begin{equation*}
    \mathcal{D}=\left\{0<|z|<\min(1,|q|^c),\ 0<|u|<|z|\min(1,|q|^{c-b}),\ u\notin\{q^{2+|b|+2m}\ \mid\ m\geq 0 \}\right\}.
\end{equation*}
In this last part, we want to upgrade this equality to $|z|=|u|=1$.

First of all, we consider the larger domain
\begin{equation*}
    \mathcal{D}'=\left\{0<|u|<|z|<1,\ u\notin\{q^{2+|b|+2m}\ \mid\ m\geq 0 \}\right\}.
\end{equation*}
The contour sum $\mathcal{L}(u,z)$ is holomorphic on $\mathcal{D}'$. 
We briefly elucidate this. 
The sum over $a\in\BZ$ requires a deformation contour only for finitely many values: indeed, $\mathcal{F}_1$ always lie inside the contour, while the moduli of the poles in $\mathcal{F}_2$ grows to infinity as $a$ grows.
Moreover, we have the estimates
\begin{equation*}
    \begin{split}
        &\frac{\phi(y,a)}{\phi(y/u,a-b)}=1+O(|q|^{-a}),\quad a\to -\infty\\
        &\frac{\phi(y,a)}{\phi(y/u,a-b)}=y^bu^{a-b}\left( 1+O(|q|^{a})\right),\quad a\to +\infty.\\
    \end{split}
\end{equation*}
We want to prove 
\begin{equation*}
    \sum_{a\in \BZ}\lvert z^{-a}I_a(u)\rvert<\infty,
\end{equation*}
the estimates above imply
\begin{equation}
    \label{app:eq:estimates}
    \begin{split}
        &\lvert z^{-a}I_a(u)\rvert\leq C|z|^{-a},\quad a\to-\infty\\
        &\lvert z^{-a}I_a(u)\rvert\leq C|u/z|^{a},\quad a\to\infty\\
    \end{split}
\end{equation}
where we absorbed into $C$ each factor independent on $a$.
For $(u,z)\in K\subset\mathcal{D}'$, with $K$ compact, there exists $s=\max_K|z|<1$ and $r=\max_K|u/z|<1$, such that
\begin{equation*}
    \sup_{(u,z)\in K}\sum_{|a|>N}|z^{-a}I_a(u)|\leq C\frac{r^{N+1}}{1-r}+C\frac{s^{N+1}}{1-s}\to 0,
\end{equation*}
so we have local uniform absolute convergence for the sum over $a$.
Each $I_a$ is holomorphic, by Weierstrass Theorem, $\mathcal{L}(u,z)$ is holomorphic on $\mathcal{D}'$.
Notice that $\mathcal{P}(u,z)$ is meromorphic on $\mathcal{D}'$. 
Since we have proved $\mathcal{L}(u,z)=\mathcal{P}(u,z)$ on $\mathcal{D}$, 
the Identity Theorem for meromorphic functions extends the equality throughout $\mathcal{D}'$.

Finally we need to recover the pentagon identity on $|u|=|z|=1$ in the form
\[
\widetilde{\phi}(u,b)\,\mathcal{L}(u,z)
=
z^c\,\widetilde{\phi}(u/z,b-c)\,\widetilde{\phi}(z,c),
\]
which we call undivided pentagon identity.
On $\mathcal{D}'$, this follows by multiplying
$\mathcal{L}(u,z)=\mathcal{P}(u,z)$ by $\widetilde{\phi}(u,b)$.
If $b\neq 0$, the factor $\widetilde{\phi}(\,\cdot\,,b)\in\mathcal{C}^\infty(\BT)$, so we can multiply by it after taking the radial limit.
If $b=0$, this factor has a simple pole at $u=1$, so we proceed in the opposite way: we multiply then we take the radial limit.

Let $b\neq 0$. To approach the desired result $|u|=|z|=1$, fix $u_0,z_0\in\BT$, set $u=r^2u_0$, $z=rz_0$ such that as $r\to 1$, then $u\to u_0$ and $z\to z_0$, and,
in particular we retain $|u|<|z|<1$. For $r_0\leq r<1$, with $r_0^2>|q|$, define the function on $\BT^2$, $L_r(u_0,z_0)\coloneqq\mathcal{L}(r^2u_0,rz_0)$.
Due to the estimates in \eqref{app:eq:estimates}, the limit $r\to 1$ is not trivial. 
We can take the limit in the sense of distributions.
Fix $\chi(u_0,z_0)\in \mathcal{C}^\infty(\BT^2)$ a test function, consider
\begin{equation*}
    \langle L_r,\chi\rangle=\int_{\BT^2}L_r(u_0,z_0)\chi(u_0,z_0)\ \mathrm{d}\mu(u_0)\mathrm{d}\mu(z_0).
\end{equation*}
Collect in $A_{a,r}(u_0)$ all terms such that $L_r(u_0,z_0)=\sum_{a\in \BZ}A_{a,r}(u_0) z_0^{b-a}$, again by the estimates above $|A_{a,r}(u_0)|\leq Cr^{|a|}$.
Consider the Fourier transform of the test function
\begin{equation*}
    \hat{\chi}_k(u_0)=\int_\BT\chi(u_0,z_0)z_0^{-k}\ \mathrm{d}\mu(z_0),
\end{equation*}
fix $u_0\in\BT$ and let $z_0=e^{i\theta}$, for $k\neq 0$, consider double integration by parts, we get
\begin{equation*}
    \hat{\chi}_k(u_0)=\frac{1}{(ik)^2}\frac{1}{2\pi}\int_0^{2\pi}\chi''(u_0,e^{i\theta})e^{-ik\theta}\ \mathrm{d}\theta,
\end{equation*}
Define
\begin{equation*}
    M_1=\sup_{\substack{u_0\in\BT\\0\leq\theta\leq2\pi}} \left\lvert \frac{\partial^2}{\partial\theta^2}\chi(u_0,e^{i\theta})\right\rvert,
\end{equation*}
which is finite because of continuity of the derivative on a compact set, then
\begin{equation*}
    \lvert\hat{\chi}_k(u_0)\rvert\leq \frac{M_1}{k^2}
\end{equation*}
for $k\neq0$.
In the case, $k=0$ we have $M_0=\sup_{\BT^2} \lvert\chi\rvert$ and $\lvert\hat{\chi}_0(u_0)\rvert\leq M_0$.
We can combine the estimates by defining $M_\chi=\max\{M_0,4M_1\}$ for which
\begin{equation*}
     \lvert\hat{\chi}_k(u_0)\rvert\leq \frac{M_\chi}{(1+|k|)^2},\quad k\in \BZ.
\end{equation*}
Going back, 
\begin{equation*}
    \lvert\langle L_r,\chi\rangle\rvert=\bigg|\sum_{a\in\BZ}\int_{\BT}A_{a,r}(u_0)\hat{\chi}_{a-b}(u_0)\ \mathrm{d}\mu(u_0)\bigg|\leq CM_{\chi}\sum_{a\in\BZ}\frac{1}{(1+|a-b|)^2}<\infty
\end{equation*}
in the first equality the exchange of sum and integral is justified as the integrand is absolutely integrable.
Define 
\[
B_a(r)
=
\int_{\BT}
A_{a,r}(u_0)\hat\chi_{a-b}(u_0)\ \mathrm{d}\mu(u_0).
\]
We proved $|B_a(r)|\leq CM_{\chi}\frac{1}{(1+|a-b|)^2}$. Note $A_{a,r}(u_0)\to u_0^c I_a(u_0)$ uniformly in $u_0$, for each fixed $a$.
Using dominated convergence, for every $\epsilon>0$ and for all $r$ near $1$, we have
\begin{equation*}
    \bigg|\sum_{a\in\BZ}B_a(r)-\sum_{a\in\BZ}B_a(1)\bigg|<\epsilon,
\end{equation*}
which means
\begin{equation*}
    \lim_{r\to 1}\langle L_r,\chi\rangle=\sum_{a\in\BZ}\int_{\BT}u_0^cI_a(u_0)\hat{\chi}_{a-b}(u_0)\ \mathrm{d}\mu(u_0)\eqqcolon \langle L,\chi\rangle,\quad \forall\chi\in\mathcal{C}^\infty(\BT^2)
\end{equation*}
where $L$ is the distribution on $\BT^2$ given by the series at $r=1$.

Before taking the limits, we have $\langle L_r,\chi\rangle=\langle P_r,\chi\rangle$, nevertheless the limit for $r\to 1$ of the RHS is well-defined as $P_r=\mathcal{P}(r^2u_0,rz_0)$ involves a product of factors depending on separate variables in the numerator and $1/\tilde{\phi}(u,b)$ is smooth on $\BT$.
We have $\langle L,\chi\rangle=\langle P,\chi\rangle$, for all $\chi$ and thus the equality $\mathcal{L}(u,z)=\mathcal{P}(u,z)$ is extended on $|u|=|z|=1$.
For $b\neq0$, $\widetilde{\phi}(\,\cdot\,,b)\in\mathcal{\BT}$.
Multiplying by $\widetilde{\phi}(u_0,b)$
therefore gives the undivided identity
\[
  \widetilde{\phi}(u_0,b)L(u_0,z_0)
   =z_0^c\, \widetilde{\phi}(u_0/z_0,b-c)\widetilde{\phi}(z_0,c)
\]
in the sense of distributions on $\BT^2$.

To recover the undivided pentagon identity when $b=0$, we put back
the factor $\widetilde{\phi}(r^2u_0,0)$ before taking the limit.
For $r<1$ sufficiently close to $1$, we have
\[
  \widetilde{\phi}(r^2u_0,0)L_r(u_0,z_0)
  =(rz_0)^c\,
    \widetilde{\phi}(ru_0/z_0,-c)\,
    \widetilde{\phi}(rz_0,c).
\]
Fix $a,m\in\BZ$. We integrate both sides against
$u_0^{-m}z_0^a$ over $\BT^2$. On the left, integration in $z_0$
picks out $A_{a,r}(u_0)$, since
\[
  L_r(u_0,z_0)=\sum_{j\in\BZ}A_{j,r}(u_0)z_0^{-j}.
\]
On the right, we put $v=u_0/z_0$ and $w=z_0$.
Thus the equality for $r<1$ gives
\[
\begin{split}
  \int_{\BT}\widetilde{\phi}(r^2u_0,0)
    A_{a,r}(u_0)u_0^{-m}\,\mathrm{d}\mu(u_0)=
  r^c
  \left(\int_{\BT}\widetilde{\phi}(rv,-c)
    v^{-m}\,\mathrm{d}\mu(v)\right)
  \left(\int_{\BT}\widetilde{\phi}(rw,c)
    w^{a+c-m}\,\mathrm{d}\mu(w)\right).
\end{split}
\]

Now take the limit $r\to1^-$. 
On the left, as $I_a$ is holomorphic near the unit circle for this fixed $a$, we get
\[
  A_{a,r}(u_0)=(r^2u_0)^c r^{-a}I_a(r^2u_0)
  \longrightarrow u_0^c I_a(u_0)\in\mathcal{C}^\infty(\BT)
\]
Then we can pair this limit with the distribution $\widetilde{\phi}(\,\cdot\,,0)$.
On the right, we get
\[
  \lim_{r\to1^-}\int_{\BT}\widetilde{\phi}(rv,k)
    v^{-n}\,\mathrm{d}\mu(v)
  =\int_{\BT}\phi(y,-n)y^{-k}\,\mathrm{d}\mu(y).
\]
Putting all together, the result is
\[
  \big\langle\widetilde{\phi}(\,\cdot\,,0),
    u_0^{c-m}I_a(u_0)\big\rangle
  =
  \left(\int_{\BT}\phi(y,-m)y^c\,\mathrm{d}\mu(y)\right)
  \left(\int_{\BT}\phi(w,a+c-m)w^{-c}\,\mathrm{d}\mu(w)\right).
\]
This is an equality between the $u_0^m z_0^{-a}$ Fourier coefficients of the two sides of the undivided identity. 
As this holds for all $a,m\in\BZ$, the two sides agree as distributions on $\BT^2$ by uniqueness of Fourier coefficients. 
The undivided pentagon identity is proven for $b=0$.


\printbibliography
\end{document}